\documentclass[12pt]{article}
\usepackage{amssymb, amsmath, amsthm, amscd}
\usepackage[dvips]{graphics}
\usepackage[utf8]{inputenc}
\usepackage[all,cmtip]{xy}
\usepackage{enumitem}
\usepackage{setspace}
\usepackage[colorlinks=true]{hyperref}
\hypersetup{colorlinks   = true}
\hypersetup{linkcolor=blue}
\newtheorem{The}{Theorem}[section]
\newtheorem{Lem}[The]{Lemma}
\newtheorem{Prop}[The]{Proposition}
\newtheorem{Cor}[The]{Corollary}
\newtheorem{Rem}[The]{Remark}
\newtheorem{Question}[The]{Question}
\newtheorem{Def}[The]{Definition}
\newtheorem{Ex}[The]{Example}
\newtheorem{Fact}[The]{Fact}
\newcommand{\C}{\mathbb{C}}
\newcommand{\R}{\mathbb{R}}
\newcommand{\N}{\mathbb{N}}
\newcommand{\Z}{\mathbb{Z}}

\newcommand{\Oc}{\mathcal{O}}
\newcommand{\rk}{\operatorname{rank}}
\begin{document}
\begin{center}

{\Large\bf Divisorial Hyperbolicity of Complements\\[0.5ex] of Hyperplanes in General Position}

\end{center}
\vspace{4ex}
\begin{center}

  {\large  Samir Marouani$^{1,5}$, Fathi Haggui$^{2,5}$, Abdessami Jalled$^{3,5}$, Mohamed Mhamdi$^{4,5}$}

\end{center}
\vspace{4ex}
\begin{abstract}
We determine for which numbers $q$ the complement $Y_q$ of $q$ hyperplanes in general position in $\mathbb P^n$ is divisorially hyperbolic, that is, carries no non-degenerate holomorphic map from $\mathbb C^{n-1}$ of subexponential growth. For $n\geq3$, $Y_q$ carries no non-degenerate map from $\mathbb C^{n-1}$ if and only if $q\geq n+2$; it is then divisorially hyperbolic for every Hermitian metric, although it is not Brody hyperbolic when $q\leq2n$. For $n=2$ the threshold is $q\geq5$. More generally we determine for which $p$ the complement of $q$ hyperplanes is $p$-Brody hyperbolic, namely exactly when $q\geq n+\lfloor n/p\rfloor+1$. For the Fubini--Study metric, $Y_q$ is divisorially hyperbolic exactly when it carries no non-degenerate map. For $n=2$ and $q\leq4$ the notion depends on the metric: $Y_q$ is not divisorially hyperbolic for Fubini--Study but is for a suitable complete Hermitian metric. For divisors made of the coordinate hyperplanes and arbitrary hypersurfaces, we characterise $p$-Brody hyperbolicity of the complement by the absence of translates of $p$-dimensional subtori, using Noguchi's theorem; this extends the thresholds to hypersurfaces of arbitrary degree, and for $n\geq3$ the complement of the coordinate hyperplanes and one general hypersurface of any degree is $(n-1)$-Brody hyperbolic. Finally, for $n\geq3$ and $q\leq n+1$ we construct a complete Hermitian metric on $Y_q$ for which no non-degenerate map $\mathbb C^{n-1}\to Y_q$ of finite order has subexponential growth. At the level of entire curves, the dependence on the metric holds in every dimension $n\geq2$: for $q\leq2n$, $Y_q$ has no non-constant entire curve of subexponential growth for a suitable complete metric, but has such curves for the Fubini--Study metric.
\end{abstract}



\vspace{3ex}
\section{Introduction}

In [MP22], a hyperbolicity theory was proposed for compact complex manifolds that need not be K\"ahler, in which curves are replaced by divisors and the bidegree $(1,1)$ is replaced by the bidegree $(n-1,n-1)$ on $n$-dimensional manifolds. It was extended in [Mar26b] to Hermitian manifolds that are not compact. The aim of the present paper is to test the resulting notion of {\it divisorial hyperbolicity} on the most classical non-compact examples, namely the complements
$$Y_q=\mathbb P^n\setminus\bigcup_{j=1}^qH_j$$
of $q$ hyperplanes $H_1,\dots,H_q$ in general position, which means that any $\min(q,n+1)$ of their defining linear forms are linearly independent, and then on complements of divisors of torus type that contain hypersurfaces of arbitrary degree. These complements are the standard examples showing that Kobayashi and Brody hyperbolicity differ when the manifold is not compact. We shall see that they also show that, in the non-compact setting, divisorial hyperbolicity may depend on the choice of the Hermitian metric.

\medskip

\subsection*{Hyperbolicity notions}
Let $X$ be a complex manifold of dimension $n\geq2$, not necessarily compact. We recall the notions involved; precise definitions are given in Section~\ref{sec:prelim}.

\smallskip

\noindent (a) $X$ is said to be {\it Kobayashi hyperbolic} (see [Kob98]) if its Kobayashi pseudo-distance is actually a distance, and {\it Brody hyperbolic} if every holomorphic map $f:\C\to X$ is constant. The first property implies the second. When $X$ is compact the two are equivalent, by Brody's reparametrisation lemma [Bro78]; this equivalence is known to fail when $X$ is non-compact. For the complements of hyperplanes, the classical result of Dufresnoy [Duf44] and Green [Gre72] says that $Y_q$ is Brody hyperbolic if and only if $q\geq2n+1$.

\smallskip

\noindent (b) Following [MP22] and [Mar26b], a holomorphic map $f:\C^{n-1}\to X$ is said to be {\it non-degenerate} if $\rk df_x=n-1$ at some point $x$, and we say that $X$ is {\bf $(n-1)$-Brody hyperbolic} if there is no non-degenerate map $\C^{n-1}\to X$. This is the $(n-1)$-dimensional analogue of Brody hyperbolicity; it involves only the complex structure of $X$ and no metric. For $n=2$ it is exactly Brody hyperbolicity. On the other hand, since Brody's reparametrisation lemma has no higher-dimensional analogue, the notion that is implied by balanced hyperbolicity [MP22] is obtained by excluding only the non-degenerate maps $\C^{n-1}\to X$ that have {\it subexponential growth} with respect to a Hermitian metric $\omega$ on $X$ (Definition~\ref{def:growth}). We call $(X,\omega)$ {\bf divisorially hyperbolic} if no such map exists. Since the growth is measured through the pull-back $f^\star\omega$, this notion does depend on $\omega$ as soon as $X$ is not compact.

\smallskip

To put these notions into perspective, we sum up their relations. The implications below are proved or recalled in Section~\ref{sec:prelim}; see also [Mar26b, Prop.~5.4, Prop.~7.3].

\begin{The}\label{thm:impl}
Let $X$ be a complex manifold of dimension $n\geq2$. The following implications hold:
$$\begin{array}{ccc}
X\ \text{is Kobayashi hyperbolic} & \Longrightarrow & X\ \text{is Brody hyperbolic}\\
 & & \Downarrow\\
X\ \text{is divisorially hyperbolic for every Hermitian metric} & \Longleftarrow & X\ \text{is $(n-1)$-Brody hyperbolic.}
\end{array}$$
The first implication is an equivalence if $X$ is compact, and the vertical one is an equivalence if $n=2$.
\end{The}

\begin{proof}
Each implication is proved in Section~\ref{sec:prelim}: Kobayashi $\Rightarrow$ Brody and its converse for compact manifolds in \S\ref{subsec:kob}, Brody $\Rightarrow$ $(n-1)$-Brody in \S\ref{subsec:pbrody}, and $(n-1)$-Brody $\Rightarrow$ divisorially hyperbolic in \S\ref{subsec:strong}.
\end{proof}

The last two implications are strict in general [Mar26b, Prop.~7.3]. Our main results exhibit non-compact examples of this kind in which the position of $Y_q$ in this chain is completely determined by $q$.

\medskip

\subsection*{Main results}
Our first result replaces the threshold $q\geq2n+1$ of Dufresnoy and Green by a much lower one when divisors are used instead of curves, and it describes what happens below this threshold for the Fubini--Study metric $\omega_{FS}$ of $\mathbb P^n$.

\begin{The}\label{thm:main1}
Let $Y_q\subset\mathbb P^n$ be the complement of $q$ hyperplanes in general position.
\begin{enumerate}[label=(\roman*)]
\item $Y_q$ is $(n-1)$-Brody hyperbolic, hence divisorially hyperbolic for every Hermitian metric, if and only if $q\geq n+2$ when $n\geq3$, and $q\geq5$ when $n=2$. In particular, for $n\geq3$ and $n+2\leq q\leq2n$, $Y_q$ is divisorially hyperbolic for every metric but not Brody hyperbolic (Theorem~\ref{thm:A}).
\item $(Y_q,\omega_{FS})$ is divisorially hyperbolic if and only if $Y_q$ is $(n-1)$-Brody hyperbolic. For instance, the torus $Y_{n+1}\simeq(\C^*)^n$ is not divisorially hyperbolic for $\omega_{FS}$ (Theorem~\ref{thm:B}).
\item More generally, $Y_q$ is $p$-Brody hyperbolic if and only if $q\geq n+\lfloor n/p\rfloor+1$ (Theorems~\ref{thm:profile} and~\ref{thm:sharp}); in particular $Y_{n+2}$ is $p$-Brody hyperbolic if and only if $p\geq\lfloor n/2\rfloor+1$. For the Fubini--Study metric, $p$-divisorial hyperbolicity is equivalent to it (Theorem~\ref{thm:FSall}).
\end{enumerate}
\end{The}

The second result shows that for surfaces the dependence on the metric is real. When $n=2$ and $q\leq4$, $Y_q$ is not divisorially hyperbolic for $\omega_{FS}$, but it is for a suitable complete Hermitian metric.

\begin{The}\label{thm:main2}
Let $n=2$ and $1\leq q\leq4$. Then $Y_q$ carries a complete Hermitian metric $\omega$ such that $(Y_q,\omega)$ is divisorially hyperbolic. Moreover every non-constant holomorphic map $\C^m\to Y_4$ takes values in one of the three diagonals of the complete quadrilateral, each isomorphic to $\C^*$ (Theorem~\ref{thm:C}).
\end{The}

Our third group of results leaves the linear setting. For divisors made of the $n+1$ coordinate hyperplanes and of arbitrary hypersurfaces, we reduce $p$-Brody hyperbolicity of the complement to a question about subtori, by means of a theorem of Noguchi on entire curves in semi-abelian varieties [Nog81].

\begin{The}\label{thm:main3}
Let $Y\subset\mathbb P^n$ be the complement of the coordinate hyperplanes and of hypersurfaces $\{F_j=0\}$, $1\leq j\leq k$, with $F_j$ not a monomial. Then $Y$ is $p$-Brody hyperbolic if and only if it contains no translate of a $p$-dimensional subtorus of $(\C^*)^n$ (Theorem~\ref{thm:tori}). As a consequence, for $n\geq3$ the complement of the coordinate hyperplanes and of one general hypersurface of {\it any} degree is $(n-1)$-Brody hyperbolic (Corollary~\ref{cor:dim3}).
\end{The}

The last statement is the part of Theorem~\ref{thm:main3} that we find most striking: no restriction on the degree is needed, in contrast with Kobayashi's conjecture for general hypersurfaces, which predicts hyperbolicity only from degree $2n+1$ on. The same method recovers the sufficiency in Theorem~\ref{thm:main1}(i) for $q=n+2$ without Borel's lemma, and it covers the arrangements of Fermat type obtained from hyperplanes by a Kummer covering (Theorem~\ref{thm:D}).

\medskip

\subsection*{Context}
The statements above belong to a long line of results on holomorphic maps omitting hyperplanes. Borel [Bor97] gave a proof of Picard's theorem based on the lemma on sums of nowhere vanishing entire functions that we use in the Appendix. Cartan [Car33] showed that an entire curve in $\mathbb P^n$ omitting $n+2$ hyperplanes in general position lies in a hyperplane; Dufresnoy [Duf44], Fujimoto [Fuj72] and Green [Gre72] showed that it is constant as soon as $2n+1$ hyperplanes are omitted, and Green's theorem (Theorem~\ref{thm:green}) is the complete statement in terms of the dimension of the image (see also [Gre75] for Picard-type theorems for maps into algebraic varieties). The second main theorem for hyperplanes in general position, with Nochka's weights [Noc83], gives the corresponding defect relations; see [NW14] for a modern account, which also covers Noguchi's theorem used in Section~\ref{sec:deg}. Beyond hyperplanes, the Kobayashi conjecture on the hyperbolicity of the complement of a general hypersurface of degree $d\geq2n+1$ [Kob70] is known for $d$ large enough [BD19]; see [SY96] for the plane case and [Dem97], [Bro17] for the methods based on jet differentials and for the case of compact hypersurfaces. Finally there is an arithmetic counterpart, in the spirit of the Lang--Vojta conjectures [Lan86], [Voj87]: the value $q=n+2$ of Theorem~\ref{thm:A} is also the one from which Schmidt's subspace theorem forces the $S$-integral points of $Y_q$ into finitely many proper linear subspaces, and the analogue of Borel's lemma is the finiteness of non-degenerate solutions of the $S$-unit equation [ESS02] (Remark~\ref{rem:arith}). For $q$ hyperplanes in general position, the vanishing of the logarithmic pseudo-volume form of Dedieu [Ded08], built from log-$K$-correspondences after Voisin [Voi04], is equivalent to the failure of $n$-Brody hyperbolicity, with the same threshold $q=n+2$ (Proposition~\ref{prop:logK}). Holomorphic maps and the Kobayashi distance in infinite-dimensional spaces have been studied (see [FV80], [Muj86], [Din99]), but we are not aware of work on the hyperbolicity of complements of hyperplane arrangements in infinite-dimensional projective spaces, nor of Gromov-type notions on Hilbert manifolds; Section~\ref{sec:inf} is a first step in this direction.

\subsection*{A common thread}
The sections of this paper answer one question: {\it what remains of hyperbolicity when divisors are removed, and how does the answer depend on the dimension $p$ of the holomorphic images that are excluded, on the Hermitian metric, and on the ambient space?} The notions of Theorem~\ref{thm:impl} form a single chain, and each part of the paper tests a different link of it on the same family of examples, the complements of hyperplanes and their torus-type generalisations.

\smallskip
$\bullet$ {\it Metric-free side} (Sections~\ref{sec:threshold} and~\ref{sec:deg}, Appendix). Here the question is which maps $\C^p\to Y$ exist. For hyperplanes the answer is the exact hierarchy of Theorem~\ref{thm:sharp}, based on Green's theorem and Borel's lemma; for divisors containing the coordinate hyperplanes it is the description by translates of subtori of Theorem~\ref{thm:tori}, through Noguchi's theorem. The two descriptions agree: the images of non-degenerate maps lie in translates of subtori (Proposition~\ref{prop:classif} for $n+2$ hyperplanes), and the maps are exponentials of holomorphic maps into the Lie algebra of the subtorus.

\smallskip
$\bullet$ {\it Metric side} (Section~\ref{sec:metric}). Divisorial hyperbolicity only excludes the maps of subexponential growth, and growth is measured by a metric. The maps found on the metric-free side are the ones that have to be tested: the standard ones have subexponential growth for the Fubini--Study metric (Theorems~\ref{thm:FSall} and~\ref{thm:level1}), but exponential growth for metrics adapted to the torus structure that they live in. So the metric-free classification is what makes the dependence on the metric computable.

\smallskip
$\bullet$ {\it Gromov-type metrics} (Section~\ref{sec:other}). The same chain also contains the notions defined by the existence of a special metric (K\"ahler, balanced, SKT, Gauduchon hyperbolic), which imply divisorial hyperbolicity. For $Y_q$ with $q\geq2n+1$, which is Kobayashi hyperbolic, we show that no such metric of finite volume exists. The obstruction comes from the same toric topology: the fundamental group of $Y_q$ is abelian, hence amenable.

\smallskip
$\bullet$ {\it Infinite dimension} (Section~\ref{sec:inf}). Replacing $\mathbb P^n$ by $\mathbb P(E)$ removes the two ingredients of the finite-dimensional picture, compactness and a top degree, but keeps the same notions, with the dimension $p$ as a free parameter. The contrast with the metric-free side is sharp: in $\mathbb P^n$, $n+\lfloor n/p\rfloor+1$ hyperplanes make the complement $p$-Brody hyperbolic (Theorem~\ref{thm:sharp}), whereas in $\mathbb P(E)$ no finite family does for any $p$, and one needs a total countable family. On the Gromov side, volume and amenability are replaced by compact projective subspaces as obstructions.

\smallskip
In short, Sections~\ref{sec:threshold} and~\ref{sec:deg} say which holomorphic images exist, Section~\ref{sec:metric} says when the metric can see them, and the remaining sections ask whether a metric of Gromov type can rule them out, in $\mathbb P^n$ and in $\mathbb P(E)$.

\subsection*{Organisation of the paper}
The proofs of Theorems~\ref{thm:main1} and~\ref{thm:main2} rest on Green's bound for the rank of holomorphic maps omitting hyperplanes [Gre72]; for $n+2$ hyperplanes we reprove it in the Appendix, through a structure theorem based on Borel's lemma. Section~\ref{sec:prelim} recalls the hyperbolicity notions and the growth conditions, with two lemmas on entire curves. Section~\ref{sec:threshold} contains the threshold results (metric-free $(n-1)$-Brody hyperbolicity), and Section~\ref{sec:metric} the dependence on the Hermitian metric: the Fubini--Study metric, and complete metrics on surfaces. Section~\ref{sec:deg} treats hypersurfaces of arbitrary degree through Noguchi's theorem. Section~\ref{sec:other} shows that, whatever $q$, $Y_q$ has no K\"ahler metric (Fubini--Study, or complete of finite volume) which is K\"ahler, SKT, balanced or Gauduchon hyperbolic in the sense of [Mar26b]. Section~\ref{sec:inf} treats the projective space $\mathbb P(E)$ of an infinite-dimensional Banach space: finitely many hyperplanes never give a $p$-Brody hyperbolic complement, there is an explicit countable arrangement in $\ell^2$ with a Kobayashi hyperbolic complement, and Gromov-type notions are introduced for Hilbert manifolds, with $\mathbb P(\ell^2)$ never hyperbolic in any of these senses. Sections~\ref{sec:metric} and~\ref{sec:deg} end with open questions: whether divisorial hyperbolicity for a suitable metric persists below the threshold when $n\geq3$, and what happens for hypersurfaces in general position. The distinction between the metric-free $(n-1)$-Brody hyperbolicity (Sections~\ref{sec:threshold} and~\ref{sec:deg}) and the metric-dependent divisorial hyperbolicity (Section~\ref{sec:metric}) is the main conceptual point of the paper.

\medskip
\subsection*{Summary of results}

For $Y_q$ the complement of $q$ hyperplanes in general position in $\mathbb P^n$, the results are as follows.

\begin{table}[h]
\centering
\footnotesize
\setlength{\tabcolsep}{3pt}
\begin{tabular}{|p{0.15\linewidth}|p{0.40\linewidth}|p{0.40\linewidth}|}
\hline
 & $n=2$ & $n\geq3$\\
\hline
$q\leq n+1$ & not $(n-1)$-Brody; not divisorially hyperbolic for $\omega_{FS}$; divisorially hyperbolic for a suitable complete $\omega$ & not $(n-1)$-Brody; not divisorially hyperbolic for $\omega_{FS}$; other metrics: open (answered for maps of finite order, Theorem~\ref{thm:finiteorder})\\
\hline
$q=4$, $n=2$ & not Brody; not divisorially hyperbolic for $\omega_{FS}$; divisorially hyperbolic for a suitable complete $\omega$ & \\
\hline
$n+2\leq q\leq2n$ & (empty for $n=2$) & $(n-1)$-Brody, hence divisorially hyperbolic for every metric; not Brody\\
\hline
$q\geq2n+1$ & Brody, hence divisorially hyperbolic for every metric & Brody, hence divisorially hyperbolic for every metric\\
\hline
\end{tabular}
\caption{Hyperbolicity properties of the complement $Y_q$ of $q$ hyperplanes in general position in $\mathbb P^n$.}\label{tab:summary}
\end{table}

For the Fermat-type arrangements $D_d$ of Theorem~\ref{thm:D}, the table holds for the $(n-1)$-Brody and Brody columns, with $q=n+1+k$; for general torus-type arrangements the criterion is Theorem~\ref{thm:tori}. Theorem~\ref{thm:sharp} gives the full hierarchy for every $q$: for $q=n+k$ with $k\geq2$, non-degenerate maps $\C^p\to Y_q$ exist exactly for $p\leq\lfloor n/k\rfloor$ (for $q=n+2$, exactly for $p\leq\lfloor n/2\rfloor$), and for $q\leq n+1$ for every $p\leq n$. By Green's theorem, a non-degenerate map $\C^{n-1}\to Y_q$ exists exactly when $q\leq n+1$, or $n=2$ and $q=4$, and this is the dividing line in all cases.

The conceptual point of the paper is the distinction between the two notions. $(n-1)$-Brody hyperbolicity is independent of the metric and is decided by the structure of maps from $\C^{n-1}$ (Theorems~\ref{thm:A}, \ref{thm:tori} and~\ref{thm:D}); divisorial hyperbolicity depends on the Hermitian metric of a non-compact manifold. Below the threshold the two disagree for the Fubini--Study metric (Theorem~\ref{thm:B}), while for surfaces a complete metric adapted to the growth of the maps into $Y_q$ restores divisorial hyperbolicity (Theorem~\ref{thm:C}); whether this persists for $n\geq3$ is open.

In infinite dimension (Section~\ref{sec:inf}) the picture changes: the complement of finitely many hyperplanes in $\mathbb P(E)$ is never $p$-Brody hyperbolic, whatever $p$, while $U_{a,b}\subset\ell^2$, the complement of a countable total family, is Kobayashi hyperbolic and $p$-Brody hyperbolic for every $p$; and $\mathbb P(\ell^2)$ is not $p$-Gauduchon hyperbolic for any $p\geq1$ and any Hermitian metric, hence neither K\"ahler, SKT nor $p$-balanced hyperbolic.

\section{Preliminaries and definitions}\label{sec:prelim}

The notions used in this paper form a chain, from the strongest, Kobayashi hyperbolicity, to the weakest, divisorial hyperbolicity. We recall them in this order, with the intuition behind each one, the relations between them and the examples that we need. Throughout, $X$ is a complex manifold of dimension $n\geq2$, not necessarily compact.

\subsection{Guide to the notions}\label{subsec:guide}

Many notions are used in this paper. The table recalls each one, with the condition that defines it, whether it depends on a Hermitian metric $\omega$, and where it is defined. A tilde denotes the lift to the universal cover; ``bounded'' means bounded for $\omega$; $n=\dim X$.

\begin{center}
\footnotesize
\begin{tabular}{|p{0.19\linewidth}|p{0.47\linewidth}|p{0.09\linewidth}|p{0.14\linewidth}|}
\hline
Notion & Condition & Metric? & Defined in\\
\hline
Kobayashi hyperbolic & $d_X$ is a distance & no & \S\ref{sec:prelim}\\
\hline
Brody hyperbolic & every holomorphic $\C\to X$ is constant & no & \S\ref{sec:prelim}\\
\hline
$p$-Brody hyperbolic & no non-degenerate holomorphic $\C^p\to X$ ($p=n-1$ below) & no & \S\ref{sec:prelim}\\
\hline
divisorially hyperbolic & no non-degenerate $\C^{n-1}\to X$ with subexponential growth for $\omega$ & yes & Def.~\ref{def:growth}\\
\hline
K\"ahler hyperbolic & $d\omega=0$, $\tilde\omega=d\tilde\eta$, $\tilde\eta$ bounded & yes & \S\ref{sec:other}\\
\hline
SKT hyperbolic & $\partial\bar\partial\omega=0$, $\tilde\omega=\partial\tilde\alpha+\bar\partial\tilde\beta$, bounded & yes & \S\ref{sec:other}\\
\hline
balanced hyperbolic & $d\omega^{n-1}=0$, $\tilde\omega^{n-1}=d\tilde\gamma$, $\tilde\gamma$ bounded & yes & \S\ref{sec:other}\\
\hline
Gauduchon hyperbolic & $\partial\bar\partial\omega^{n-1}=0$, $\tilde\omega^{n-1}=\partial\tilde a+\bar\partial\tilde b$, bounded & yes & \S\ref{sec:other}\\
\hline
$p$-versions (infinite dimension) & the same with $\omega^p$ in place of $\omega^{n-1}$, and $\C^p$ in place of $\C^{n-1}$ & yes & \S\ref{subsec:gromovinf}\\
\hline
\end{tabular}
\end{center}

The implications used in the paper are the following.
\begin{itemize}
\item Kobayashi $\Rightarrow$ Brody $\Rightarrow$ $(n-1)$-Brody $\Rightarrow$ divisorially hyperbolic for every metric (Theorem~\ref{thm:impl}); for compact $X$, Brody $\Rightarrow$ Kobayashi.
\item K\"ahler $\Rightarrow$ balanced $\Rightarrow$ Gauduchon $\Rightarrow$ divisorially hyperbolic, and K\"ahler $\Rightarrow$ SKT (Lemma~\ref{lem:infhier} and Proposition~\ref{prop:infdiv}); for compact $X$, K\"ahler hyperbolic $\Rightarrow$ Kobayashi hyperbolic [Gro91].
\item The Kobayashi, Brody and $p$-Brody notions do not depend on a metric; all the others do.
\end{itemize}

\subsection{Notation and general position}

Hyperplanes $H_1,\dots,H_q\subset\mathbb P^n$ with defining linear forms $\ell_1,\dots,\ell_q$ are in {\bf general position} if any $\min(q,n+1)$ of the forms are linearly independent; in particular any $n+1$ of the hyperplanes have empty intersection. We write $Y_q=\mathbb P^n\setminus\bigcup_{j=1}^qH_j$. If $q'\leq q$ hyperplanes in general position are given, then $Y_q\subset Y_{q'}$ for any subfamily, and any family of at most $n+1$ hyperplanes in general position can be completed to a family of $n+1$ hyperplanes in general position. For $q=n+1$, the forms $x_0,\dots,x_n$ are coordinates, so after a projective change of coordinates $Y_{n+1}=\{x_0\cdots x_n\neq0\}\simeq(\C^*)^n$. Similarly $Y_1\simeq\C^n$, $Y_2\simeq\C^{n-1}\times\C^*$, and for $n=2$, $Y_3\simeq(\C^*)^2$.

\subsection{Kobayashi and Brody hyperbolicity}\label{subsec:kob}

Let $\mathbb D$ be the unit disc and $\rho$ its Poincar\'e distance. The {\bf Kobayashi pseudo-distance} of $X$ is
\begin{eqnarray*}
d_X(x,y) & = & \inf\sum_{i=1}^k\rho(a_i,b_i),
\end{eqnarray*}
the infimum being taken over all chains of holomorphic maps $f_i:\mathbb D\to X$ and points $a_i,b_i\in\mathbb D$ with $f_1(a_1)=x$, $f_i(b_i)=f_{i+1}(a_{i+1})$ and $f_k(b_k)=y$ [Kob98], [Lan87]. By construction, holomorphic maps do not increase $d_X$. $X$ is {\bf Kobayashi hyperbolic} if $d_X$ is a distance. Since the affine maps of $\C$ show that $d_\C\equiv0$, a Kobayashi hyperbolic manifold contains no non-constant entire curve.

$X$ is {\bf Brody hyperbolic} if every holomorphic map $\C\to X$ is constant. So Kobayashi hyperbolic implies Brody hyperbolic: if $f:\C\to X$ is holomorphic, then $d_X(f(a),f(b))\leq d_{\C}(a,b)=0$ for all $a,b$, because holomorphic maps do not increase $d_X$, and therefore $f(a)=f(b)$ as soon as $d_X$ is a distance.

For {\it compact} $X$ the converse holds, by Brody's reparametrisation lemma [Bro78]. Sketch: if $X$ is compact with a Hermitian metric $\omega$ and is Brody hyperbolic, Brody's lemma (a sequence of discs with $|f_k'(0)|_\omega\to\infty$ yields, after reparametrisation, a non-constant entire curve) gives a constant $C>0$ with $|f'(0)|_\omega\leq C$ for every holomorphic $f:\mathbb D\to X$. Hence the Kobayashi--Royden metric satisfies $\kappa_X(x,\xi)\geq|\xi|_\omega/C$, and since $d_X$ is the integrated form of $\kappa_X$ [Roy71], [Kob98], $d_X\geq C^{-1}\mathrm{dist}_\omega$ is a distance. Compactness is used only to extract the convergent subsequence in Brody's lemma, and for non-compact $X$ Brody hyperbolicity does not imply Kobayashi hyperbolicity [Mar26b].

\subsection{Non-degenerate maps and $p$-Brody hyperbolicity}\label{subsec:pbrody}

For a holomorphic map $f:\C^p\to X$ one has $\rk df_x\leq p$ at every point. The map $f$ is {\bf non-degenerate at $x$} if $\rk df_x=p$, i.e.\ $f$ is an immersion near $x$, and {\bf non-degenerate} if it is so at some point; its image then contains an immersed $p$-dimensional piece. $X$ is {\bf $p$-Brody hyperbolic} if there is no non-degenerate map $\C^p\to X$. Examples:
\begin{itemize}
\item the injective affine maps $\C^p\to\C^n$ and the lines of $\mathbb P^n$ are non-degenerate;
\item in the torus $(\C^*)^n$, the map $z\mapsto(e^{\ell_1(z)},\dots,e^{\ell_n(z)})$, with $\ell=(\ell_1,\dots,\ell_n):\C^p\to\C^n$ linear and injective, is non-degenerate (Section~\ref{sec:FS});
\item a map $\C^p\to X$ whose image lies in a complex submanifold of dimension $<p$ is degenerate.
\end{itemize}
For $p=1$ a non-degenerate map is a non-constant entire curve, so $1$-Brody hyperbolicity is Brody hyperbolicity. If $f:\C^{p+1}\to X$ is non-degenerate at $x$, then $df_x$ is injective and the restriction of $f$ to any $p$-dimensional affine subspace through $x$ is non-degenerate. Hence $p$-Brody hyperbolic implies $(p+1)$-Brody hyperbolic, and
\begin{eqnarray*}
\text{Brody}\;=\;1\text{-Brody} & \Rightarrow & 2\text{-Brody}\;\Rightarrow\;\cdots\;\Rightarrow\;(n-1)\text{-Brody}.
\end{eqnarray*}
Moreover $p$-Brody hyperbolicity involves only the complex structure, no metric and no growth condition, and it passes to complex submanifolds with the same $p$, since a map into a submanifold is a map into $X$ of the same rank. The case that matters for us is $p=n-1$: a non-degenerate map $\C^{n-1}\to X$ is an entire image of {\it divisor} dimension, i.e.\ of codimension one.

\subsection{Divisorial hyperbolicity}

Divisorial hyperbolicity was introduced in [MP22] for compact $X$ and extended in [Mar26b] to Hermitian manifolds that need not be compact. It weakens $(n-1)$-Brody hyperbolicity: instead of excluding {\it all} non-degenerate maps $\C^{n-1}\to X$, it excludes only those that do not grow too fast, where growth is measured by the metric pulled back by $f$.

Let $(X,\omega)$ be a Hermitian manifold and $f:\C^{n-1}\to X$ holomorphic. The Hermitian form $g=f^\star\omega$ on $\C^{n-1}$ is positive definite exactly where $f$ is an immersion, so, if $f$ is non-degenerate, it is a Riemannian metric off a proper analytic subset. Put $\omega_{n-1}=\omega^{n-1}/(n-1)!$, $\tau(z)=|z|^2$, $B_t=\{|z|<t\}$, $S_t=\{|z|=t\}$, and
\begin{eqnarray*}
V(t) & = & \int_{B_t}f^\star\omega_{n-1},\qquad F(b)\;=\;\int_0^bV(t)\,dt .
\end{eqnarray*}
By Wirtinger's identity $f^\star\omega_{n-1}$ is the volume form of $g$, so $V(t)$ is the volume of $B_t$ for $g$ and $F$ is its integral. The exponent $n-1$ is the one for which $\omega^{n-1}$ can be integrated on $(n-1)$-dimensional complex pieces. Here $\omega$ is the fundamental form of the Hermitian metric, $\omega=g_\omega(J\cdot,\cdot)$; with this normalisation Wirtinger's identity holds with the factor $1/(n-1)!$, that is, $\omega^{n-1}/(n-1)!$ restricts to the Riemannian volume form on every complex submanifold of dimension $n-1$ (and $f^\star\omega_{n-1}$ is the volume form of $g$ where $f$ is an immersion). This is the normalisation in which the definition below is stated. Let $\|d\tau\|_g$ be the $g$-norm of $d\tau$ and $d\sigma_{\omega,f,t}$ the $(2n-3)$-dimensional area measure of $g$ on $S_t$.

\begin{Def}[{[MP22, Def.~2.3, Def.~2.7], [Mar26b, Def.~5.3]}]\label{def:growth}
\begin{enumerate}[label=(\arabic*)]
\item $f$ has {\bf subexponential growth} with respect to $\omega$ if
\begin{enumerate}[label=(\roman*)]
\item there are $C_1,r_0>0$ with
\begin{eqnarray}
\int_{S_t}\|d\tau\|_{g}\,d\sigma_{\omega,f,t} & \leq & C_1\,t\,V(t)\qquad(t>r_0);\label{eq:i}
\end{eqnarray}
\item for every $C>0$,
\begin{eqnarray}
\limsup_{b\to+\infty}\Big(\frac bC-\log F(b)\Big) & = & +\infty .\label{eq:ii}
\end{eqnarray}
\end{enumerate}
\item $(X,\omega)$ is {\bf divisorially hyperbolic with respect to $\omega$} if no holomorphic map $\C^{n-1}\to X$ which is non-degenerate at some point has subexponential growth with respect to $\omega$.
\end{enumerate}
\end{Def}

Condition (ii) is the growth condition proper: it implies $\liminf_{b\to\infty}\frac1b\log F(b)=0$, that is, $F$ does not grow exponentially along some sequence. Condition (i) is a regularity condition which compares the boundary term on the spheres with the volume; both are explained in the next subsection.

\begin{Def}[$p$-divisorial hyperbolicity]\label{def:pdiv}
Let $1\leq p\leq n$ and let $f:\C^p\to X$ be holomorphic. Put $\omega_p=\omega^p/p!$, $V(t)=\int_{B_t}f^\star\omega_p$ and $F(b)=\int_0^bV$, with $B_t\subset\C^p$. Then $f$ has {\bf subexponential growth} with respect to $\omega$ if conditions (i) and (ii) of Definition~\ref{def:growth} hold for these $V$ and $F$, where $g=f^\star\omega$ and $d\sigma$ is the $(2p-1)$-dimensional area of $g$ on $S_t$. We say that $(X,\omega)$ is {\bf $p$-divisorially hyperbolic} if no holomorphic map $\C^p\to X$ which is non-degenerate at some point has subexponential growth. For $p=n-1$ this is Definition~\ref{def:growth}; $p$-Brody hyperbolic implies $p$-divisorially hyperbolic for every $\omega$, as in the case $p=n-1$.
\end{Def}

For $p=1$ the computation of the case $n=2$ in Section~\ref{subsec:strong} uses only the source $\C$: conditions (i) and (ii) read $A_f(t)\geq ct$ and ``$F(b)=\int_0^bA_f$ does not grow exponentially along some sequence'', where $A_f(t)$ is the area of the disc $D_t$ for $f^\star\omega$, whatever the dimension of $X$. In particular Lemma~\ref{lem:finitearea} and its proof hold verbatim for a Hermitian manifold $X$ of any dimension, with growth understood at level $p=1$.

\subsection{Where the growth conditions come from}

The conditions (i) and (ii) are exactly what is needed to run the following argument of [MP22, Thm.~2.8], [Mar26b, Thm.~1.2], which we now detail.

\smallskip\noindent{\it Setting.} Suppose that $\omega^{n-1}=d\gamma$ on the universal cover $\tilde X$ with $\gamma$ bounded, $|\gamma|_\omega\leq C_0$ (balanced hyperbolicity). Let $f:\C^{n-1}\to X$ be non-degenerate and assume, to reach a contradiction, that $f$ has subexponential growth. Since $\C^{n-1}$ is simply connected, $f$ lifts to $\tilde X$; the lift has the same pull-back $g=f^\star\omega$, so we may and do assume that $f$ takes values in $\tilde X$. Write $A(t)$ for the $g$-area of $S_t$ and $d\sigma$ for the area measure.

\smallskip\noindent{\it Step 1 (Stokes).} Since $\omega_{n-1}=d\gamma/(n-1)!$,
\begin{eqnarray*}
V(t) & = & \int_{B_t}f^\star\omega_{n-1}\;=\;\frac1{(n-1)!}\int_{S_t}f^\star\gamma .
\end{eqnarray*}
If $e_1,\dots,e_{2n-3}$ is a $g$-orthonormal frame of $TS_t$, then $|df(e_i)|_\omega=|e_i|_g=1$, so $|f^\star\gamma(e_1,\dots,e_{2n-3})|\leq|\gamma|_\omega\leq C_0$ up to a dimensional constant. Hence $V(t)\leq C\,A(t)$ with $C=C(n)\,C_0$.

\smallskip\noindent{\it Step 2 (Cauchy--Schwarz).} Writing $1=\|d\tau\|_g^{1/2}\cdot\|d\tau\|_g^{-1/2}$ in the integral defining $A(t)$,
\begin{eqnarray*}
A(t)^2 & = & \Big(\int_{S_t}\|d\tau\|_g^{1/2}\,\|d\tau\|_g^{-1/2}\,d\sigma\Big)^2\;\leq\;\int_{S_t}\|d\tau\|_g\,d\sigma\cdot\int_{S_t}\frac{d\sigma}{\|d\tau\|_g}.
\end{eqnarray*}
Using Step~1 for the lower bound $A(t)\geq V(t)/C$ and condition~(i) for the first factor on the right, we get for $t>r_0$
\begin{eqnarray*}
\int_{S_t}\frac{d\sigma}{\|d\tau\|_g} & \geq & \frac{A(t)^2}{\int_{S_t}\|d\tau\|_g\,d\sigma}\;\geq\;\frac{V(t)^2/C^2}{C_1\,t\,V(t)}\;=\;\frac{V(t)}{C^2C_1\,t}.
\end{eqnarray*}

\smallskip\noindent{\it Step 3 (coarea).} The function $\tau=|z|^2$ has level sets $\{\tau=t^2\}=S_t$, so the coarea formula gives, with $ds=2t\,dt$,
\begin{eqnarray*}
V(r) & = & \int_0^r\Big(\int_{S_t}\frac{d\sigma}{\|d\tau\|_g}\Big)2t\,dt .
\end{eqnarray*}
Restricting to $[r_0,r]$ and using Step~2, we obtain $V(r)\geq\int_{r_0}^r\frac{2}{C^2C_1}V(t)\,dt=c_0\,G(r)$, where $c_0=2/(C^2C_1)$ and $G(r)=\int_{r_0}^rV(t)\,dt$.

\smallskip\noindent{\it Step 4 (exponential growth).} Now $G'=V\geq c_0G$, so $(e^{-c_0r}G)'\geq0$. Since $f$ is non-degenerate at some point, $V(t)>0$ for $t$ large, so $G(r_1)>0$ for some $r_1>r_0$, and $G(r)\geq G(r_1)e^{c_0(r-r_1)}$ for $r\geq r_1$. As $F(b)\geq G(b)$, we get $F(b)\geq c\,e^{c_0b}$ for $b$ large, with $c>0$.

\smallskip\noindent{\it Step 5 (contradiction with (ii)).} Take $C=1/c_0$ in (\ref{eq:ii}): $\frac bC-\log F(b)\leq c_0b-\log c-c_0b=-\log c$ for large $b$, so the $\limsup$ is not $+\infty$. This contradicts (ii).

\smallskip So in a balanced hyperbolic manifold a non-degenerate map cannot satisfy (i) and (ii): (i) lets the boundary term be compared with the volume (Step~2), and (ii) says that the volume does not grow exponentially, which is what Steps 1 to 4 contradict. In this way the growth conditions play, for maps from $\C^{n-1}$, the role that Brody's reparametrisation lemma plays for maps from $\C$.

\smallskip\noindent{\it Gauduchon case.} Only the following consequence of the hypothesis was used: the form $f^\star\omega^{n-1}$ has a bounded primitive on $\C^{n-1}$. This still holds if $\tilde\omega^{n-1}=\partial\tilde a+\bar\partial\tilde b$ with $\tilde a,\tilde b$ bounded (Gauduchon hyperbolicity), because the terms of bidegree $(n-2,n)$ and $(n,n-2)$ vanish on $\C^{n-1}$; see Step~1 in the proof of Proposition~\ref{prop:infdiv} with $p=n-1$.

\subsection{Basic properties and examples}\label{subsec:strong}

{\it The strong form.} If $X$ is $(n-1)$-Brody hyperbolic, no non-degenerate map exists, so $X$ is divisorially hyperbolic with respect to every Hermitian metric. This is how we prove divisorial hyperbolicity: we prove the stronger property. For $n=2$ one has $n-1=1$, so Brody and $(n-1)$-Brody hyperbolicity coincide, and the chain is
\begin{eqnarray*}
\text{Kobayashi} & \Rightarrow & \text{Brody}\;\Rightarrow\;(n-1)\text{-Brody}\;\Rightarrow\;\text{divisorial}.
\end{eqnarray*}
By [Mar26b, Prop.~7.3] the last two implications are strict: $X_1\times\mathbb P^m$, with $X_1$ compact Brody hyperbolic of dimension $\geq2$ and $m\geq1$, is $(n-1)$-Brody hyperbolic but not Brody hyperbolic, and $\mathrm{SL}(2,\C)/\Gamma$, with $\Gamma$ a cocompact lattice, is divisorially hyperbolic [MP22] but not $(n-1)$-Brody hyperbolic. Theorems~\ref{thm:A} and~\ref{thm:C} add non-compact examples of the same kind.

{\it Where the notion comes from.} Recall that a Hermitian metric $\omega$ on $X$ is {\it balanced} if $d\omega^{n-1}=0$ [Mic82] and {\it Gauduchon} if $\partial\bar\partial\omega^{n-1}=0$; on a compact manifold every Hermitian metric is conformal to a Gauduchon metric [Gau77], whereas balanced metrics need not exist. Gromov's K\"ahler hyperbolicity [Gro91] implies Kobayashi hyperbolicity for compact manifolds; balanced hyperbolic manifolds are divisorially hyperbolic [MP22], and so are Gauduchon hyperbolic manifolds [Mar24]. These implications hold without compactness [Mar26b].

{\it Dependence on the metric.} Let $\omega_1,\omega_2$ be uniformly equivalent, $c^{-1}\omega_1\leq\omega_2\leq c\,\omega_1$. Then $f^\star\omega_1$ and $f^\star\omega_2$ are uniformly equivalent, so $V$ and $F$ change by bounded factors, $\|d\tau\|$ and $d\sigma$ also, and $\log F$ changes by $O(1)$. Hence (i) and (ii) hold for $\omega_1$ if and only if they hold for $\omega_2$ [Mar26b, \S5]. On a compact manifold all Hermitian metrics are uniformly equivalent, so divisorial hyperbolicity does not depend on $\omega$. On a non-compact manifold it may: $\C\times\mathbb D$ is divisorially hyperbolic for $e^{2|z|^2}|dz|^2+\omega_{\mathbb D}$, because every non-constant map from $\C$ has area growing like $e^{ct^2}$, but it is not for $|dz|^2+\omega_{\mathbb D}$, for which $z\mapsto(z,0)$ has area $\pi t^2$ [Mar26b, Thm.~1.4]. This is why, for the complements $Y_q$, we consider both the metric induced by the ambient projective space and other Hermitian metrics.

{\it The case $n=2$.} Then $\C^{n-1}=\C$ and $f$ is an entire curve. Write $f^\star\omega=\psi\,dx\,dy$ with $\psi=|f'|^2_\omega\geq0$ (up to a normalising constant), so that $g=\psi\,|dz|^2$ is conformal to the Euclidean metric where $\psi>0$, and $V(t)=A_f(t)=\int_{D_t}\psi\,dx\,dy$ is the area of the disc of radius $t$.

\smallskip\noindent{\it Condition (i).} On the circle $S_t$, with Euclidean arc length $ds$, one has $d\sigma=\sqrt\psi\,ds$ and, since $\tau=|z|^2$ has Euclidean differential of norm $2t$, $\|d\tau\|_g=2t/\sqrt\psi$. Hence $\|d\tau\|_g\,d\sigma=2t\,ds$ and
\begin{eqnarray*}
\int_{S_t}\|d\tau\|_g\,d\sigma & = & 2t\cdot2\pi t\;=\;4\pi t^2 .
\end{eqnarray*}
So condition (i) reads $4\pi t^2\leq C_1\,t\,A_f(t)$, that is,
\begin{eqnarray}
A_f(t) & \geq & c\,t\quad\text{for some }c>0\text{ and large }t\qquad[\text{Mar26b, Lemma 6.1}],\label{eq:crit}
\end{eqnarray}
with $c=4\pi/C_1$. Condition (ii) says that $F(b)=\int_0^bA_f$ does not grow exponentially along some sequence.

\smallskip\noindent{\it An example.} Consider the entire curve $f(z)=[-1:1:e^z]$ of the complement $Y_4$ of the four lines $\{x_0=0\},\{x_1=0\},\{x_2=0\},\{x_0+x_1+x_2=0\}$ of $\mathbb P^2$.
\begin{enumerate}[label=(\arabic*), itemsep=1pt]
\item $f$ takes values in $Y_4$: its coordinates are $-1,1,e^z$, none vanishes, and $x_0+x_1+x_2=e^z\neq0$.
\item $f$ factors through the projective line $L=\{x_0+x_1=0\}$, parametrised by $w\mapsto[-1:1:w]$, $w=e^z$. On $L$ one has $|x|^2=2+|w|^2$, so $\omega_{FS}|_L=i\partial\bar\partial\log(2+|w|^2)=\frac{2\,i\,dw\wedge d\bar w}{(2+|w|^2)^2}$, and the pull-back by $w=e^z$, $|w'|^2=e^{2x}$, is $\frac{4e^{2x}}{(2+e^{2x})^2}\,dx\,dy$. Since $1+e^{2x}\leq2+e^{2x}\leq2(1+e^{2x})$, this is, up to a bounded factor, $\rho(x)\,dx\,dy$ with $\rho(x)=e^{2x}/(1+e^{2x})^2$.
\item $\int_{\R}\rho\,dx=\frac12$ (substitute $s=e^{2x}$, $ds=2s\,dx$: $\int_0^\infty\frac{ds}{2(1+s)^2}=\frac12$).
\item The disc $D_t$ contains the rectangle $\{|x|<t/2,\ |y|<\sqrt3\,t/2\}$ and is contained in $\{|x|<t,\ |y|<t\}$, so $\sqrt3\,t\int_{-t/2}^{t/2}\rho\,dx\lesssim A_f(t)\lesssim2t\int_\R\rho\,dx$, i.e.\ $A_f(t)\approx t$, and $F(b)\approx b^2/2$.
\end{enumerate}
So (i) and (ii) hold: $f$ has subexponential growth, and $Y_4$ is not divisorially hyperbolic for the Fubini--Study metric. (This is the case $g(w)=[-1:1:w]$ of Lemma~\ref{lem:finitearea} below.) By contrast, a curve whose area grows like $e^{ct^2}$ violates (ii). For compact surfaces divisorial and Brody hyperbolicity coincide [Mar26a, Prop.~3.1]; Theorem~\ref{thm:C} shows that this fails for non-compact surfaces.

\subsection{Two lemmas on entire curves}

\begin{Lem}\label{lem:finitearea}
Let $(X,\omega)$ be a Hermitian surface and $g:\C^*\to X$ a non-constant holomorphic map of finite area, $\int_{\C^*}g^\star\omega<\infty$. Then $h=g\circ\exp:\C\to X$ has subexponential growth with respect to $\omega$.
\end{Lem}

\begin{proof}
Write $D_t=\{|z|<t\}$, $A_h(t)=\int_{D_t}h^\star\omega$ and $\alpha=g^\star\omega$. Since $\omega$ is positive and $g$ is holomorphic, $\alpha$ is a semi-positive $(1,1)$-form on $\C^*$, with $\int_{\C^*}\alpha<\infty$ by hypothesis. We must show conditions (i) and (ii) of Definition~\ref{def:growth} for $h$; as $n=2$, by (\ref{eq:crit}) condition (i) is equivalent to $A_h(t)\geq c\,t$ for large $t$, so it suffices to show the two-sided bound $c\,t\leq A_h(t)\leq C\,t$ for large $t$.

\medskip\noindent{\it Step 1 (change of variables).} We have $h^\star\omega=\exp^\star\alpha$. The map $\exp:\C\to\C^*$ is a local biholomorphism whose fibre over $w$ is a discrete set, so the change of variables formula gives
\begin{eqnarray*}
A_h(t) & = & \int_{D_t}\exp^\star\alpha\;=\;\int_{\C^*}N_t(w)\,\alpha(w),\qquad N_t(w)=\#\{z\in D_t:\ e^z=w\}.
\end{eqnarray*}

\medskip\noindent{\it Step 2 (counting the preimages).} Write $w=e^{a+ib}$ with $a=\log|w|$ and $b\in\R$. The solutions of $e^z=w$ are $z_k=a+i(b+2\pi k)$, $k\in\Z$, and
\begin{eqnarray*}
z_k\in D_t & \Longleftrightarrow & a^2+(b+2\pi k)^2<t^2\;\Longleftrightarrow\;|b+2\pi k|<\sqrt{t^2-a^2},
\end{eqnarray*}
which requires $|a|<t$. Thus $N_t(w)$ is the number of points of the progression $\{b+2\pi k\}_{k\in\Z}$, of step $2\pi$, lying in the open interval of length $L=2\sqrt{t^2-a^2}$ centred at $0$. An open interval of length $L$ contains at most $L/2\pi+1$ and at least $L/2\pi-1$ points of such a progression.

\medskip\noindent{\it Step 3 (upper bound).} Since $L\leq2t$, we get $N_t(w)\leq t/\pi+1$ for every $w\in\C^*$, and
\begin{eqnarray*}
A_h(t) & \leq & \Big(\frac t\pi+1\Big)\int_{\C^*}\alpha .
\end{eqnarray*}

\medskip\noindent{\it Step 4 (lower bound).} Let $\mathcal A_t=\{e^{-t/2}<|w|<e^{t/2}\}$, i.e.\ $|a|<t/2$. For $w\in\mathcal A_t$ one has $t^2-a^2>\frac34t^2$, hence $L>\sqrt3\,t$ and
\begin{eqnarray*}
N_t(w) & \geq & \frac{\sqrt3}{2\pi}t-1\;\geq\;\frac t4\qquad\text{as soon as }t\geq40,
\end{eqnarray*}
because $\frac{\sqrt3}{2\pi}>0.2757$, so that $\big(\frac{\sqrt3}{2\pi}-\frac14\big)t>0.0257\,t\geq1$ for $t\geq40$. Therefore, since $N_t\geq0$ outside $\mathcal A_t$,
\begin{eqnarray*}
A_h(t) & \geq & \frac t4\int_{\mathcal A_t}\alpha\qquad(t\geq40).
\end{eqnarray*}
Since $g$ is non-constant, $dg\neq0$ on a non-empty open set, where $\alpha=g^\star\omega$ is positive. So there is $t_0\geq40$ with $a_0:=\int_{\mathcal A_{t_0}}\alpha>0$. The annuli $\mathcal A_t$ increase with $t$, so $\int_{\mathcal A_t}\alpha\geq a_0$ for all $t\geq t_0$, and $A_h(t)\geq\frac{a_0}4\,t$.

\medskip\noindent{\it Step 5 (condition (i)).} For $t\geq t_0$ we have shown $c\,t\leq A_h(t)\leq C\,t$, with $c=a_0/4$ and $C=\big(\frac1\pi+\frac1{t_0}\big)\int_{\C^*}\alpha$ (use $t/\pi+1\leq t(1/\pi+1/t_0)$ for $t\geq t_0$). The lower bound is (\ref{eq:crit}), hence (i) holds.

\medskip\noindent{\it Step 6 (condition (ii)).} Since $A_h$ is bounded on $[0,t_0]$ and $A_h(t)\leq Ct$ afterwards, $F(b)=\int_0^bA_h\leq C'b^2$ for $b$ large. Hence for every $C''>0$
\begin{eqnarray*}
\frac b{C''}-\log F(b) & \geq & \frac b{C''}-2\log b-\log C'\;\longrightarrow\;+\infty,
\end{eqnarray*}
which is (ii).
\end{proof}

\begin{Lem}\label{lem:bloch}
Let $h:\C\to\C$ be a non-constant entire function and $\nu(\zeta)=e^{2(\mathrm{Re}\,\zeta)^2}$. There are constants $c,c'>0$ and $t_1$ such that, for $t\geq t_1$,
\begin{eqnarray*}
\int_{D_t}\nu(h(z))\,|h'(z)|^2\,dx\,dy & \geq & c\,e^{c't^2}.
\end{eqnarray*}
\end{Lem}

\begin{proof}
We recall Bloch's theorem [Blo25]: {\it there is an absolute constant $b>0$ such that, if $\phi$ is holomorphic on the unit disc $\mathbb D$ with $|\phi'(0)|=1$, then $\phi(\mathbb D)$ contains a Euclidean disc of radius $b$.}

\medskip\noindent{\it Step 1 (a point where $h$ is a local diffeomorphism).} Since $h$ is non-constant, there is $z_0$ with $s:=|h'(z_0)|>0$.

\medskip\noindent{\it Step 2 (a large disc in the image).} For $r>0$ put $\phi(\zeta)=h(z_0+r\zeta)/(rs)$, holomorphic on $\mathbb D$ if we restrict $\zeta$ to $\mathbb D$. Then $\phi'(0)=h'(z_0)/s$ has modulus $1$, so $\phi(\mathbb D)$ contains a disc of radius $b$, i.e.\ $h(D_r(z_0))$ contains a Euclidean disc of radius $b\,s\,r$. Take $r=t/2$. For $t>2|z_0|$ we have $D_{t/2}(z_0)\subset D_t$ (if $|z-z_0|<t/2$ then $|z|<|z_0|+t/2<t$). Hence $h(D_t)$ contains a disc $\Delta$ of radius $R:=bst/2$.

\medskip\noindent{\it Step 3 (area formula).} By the area formula, $\int_{D_t}\nu(h)|h'|^2\,dx\,dy=\int_{\C}\#\big(h^{-1}(\zeta)\cap D_t\big)\,\nu(\zeta)\,dA(\zeta)$. The multiplicity is $\geq1$ on $h(D_t)\supset\Delta$ and $\nu\geq0$, so the integral is at least $\int_\Delta\nu\,dA$.

\medskip\noindent{\it Step 4 (estimate of $\int_\Delta\nu$).} The strip $\{|\mathrm{Re}\,\zeta|<R/4\}$ has width $R/2$, while every chord of $\Delta$ has length at most $2R$; so, wherever the centre of $\Delta$ is, the strip meets $\Delta$ in an area at most $R/2\cdot2R=R^2$. The rest of $\Delta$ has area at least $\pi R^2-R^2=(\pi-1)R^2$, and there $|\mathrm{Re}\,\zeta|\geq R/4$, hence $\nu(\zeta)=e^{2(\mathrm{Re}\,\zeta)^2}\geq e^{2R^2/16}=e^{R^2/8}$. Thus
\begin{eqnarray*}
\int_\Delta\nu\,dA & \geq & (\pi-1)\,R^2\,e^{R^2/8}.
\end{eqnarray*}

\medskip\noindent{\it Step 5 (conclusion).} Choose $t_1\geq\max(2|z_0|+1,\,2/(bs))$, so that $t>2|z_0|$ and $R=bst/2\geq1$ for $t\geq t_1$. Then $(\pi-1)R^2e^{R^2/8}\geq(\pi-1)\,e^{R^2/8}=c\,e^{c't^2}$ with $c=\pi-1$ and $c'=b^2s^2/32$.
\end{proof}

\subsection{Green's theorem}

We use the following result, in the form needed here.

\begin{The}[Green {[Gre72]}]\label{thm:green}
Let $f:\C^m\to\mathbb P^n$ be a holomorphic map omitting $n+k$ hyperplanes in general position, $k\geq1$. Then $f(\C^m)$ lies in a linear subspace of dimension at most $\lfloor n/k\rfloor$. Moreover, for any $n+k$ hyperplanes in general position with $k\leq n$ there is a non-constant entire curve in $\mathbb P^n$ omitting them.
\end{The}

The case $m=1$ was obtained earlier by Dufresnoy [Duf44]. In particular $Y_q$ is Brody hyperbolic if and only if $q\geq2n+1$. For $q=n+2$ the first assertion is reproved in the Appendix.

\begin{Rem}\label{rem:greenhist}
Theorem~\ref{thm:green} contains several classical statements, according to the number $q=n+k$ of omitted hyperplanes. For $n=1$ and $k=2$ it is Picard's theorem (a map $\C^m\to\mathbb P^1$ omitting three points is constant, as $\lfloor1/2\rfloor=0$), for which Borel [Bor97] gave a proof based on his lemma (Lemma~\ref{lem:borel}). For $k=2$ it says that a map omitting $n+2$ hyperplanes in general position is linearly degenerate, which for $m=1$ is Cartan's theorem [Car33]. For $k=n+1$ the bound is $\lfloor n/(n+1)\rfloor=0$: a map omitting $2n+1$ hyperplanes is constant [Duf44], [Fuj72], [Gre72]. In between, the bound $\lfloor n/k\rfloor$ decreases with $k$, and the second assertion shows that $2n+1$ cannot be lowered for entire curves. The sufficiency part of Theorem~\ref{thm:A} for $n\geq3$ uses only the case $k=2$, which is reproved in the Appendix. For $n=2$ and $q\geq5$ one can also argue directly: by Theorem~\ref{thm:C}(b), a non-constant entire curve in $Y_4$ lies in a diagonal $\Delta\simeq\mathbb P^1$, which meets the four lines only at its two vertices; a fifth line in general position meets $\Delta$ in a third point (it contains neither vertex, and is not $\Delta$), so the curve maps into $\mathbb P^1$ minus three points and is constant by Picard's theorem.
\end{Rem}

\section{The threshold for complements of hyperplanes}\label{sec:threshold}

\begin{The}\label{thm:A}
Let $n\geq2$ and let $q\geq1$ hyperplanes of $\mathbb P^n$ be in general position. Then $Y_q$ is $(n-1)$-Brody hyperbolic, hence divisorially hyperbolic for every Hermitian metric on $Y_q$, if and only if
\begin{eqnarray*}
q\;\geq\;n+2\ \text{ when } n\geq3,&&q\;\geq\;5\ \text{ when } n=2 .
\end{eqnarray*}
For $n\geq3$ and $n+2\leq q\leq2n$, $Y_q$ is divisorially hyperbolic for every metric but not Brody hyperbolic.
\end{The}

So the threshold $q\geq2n+1$ for Brody hyperbolicity is replaced by $q\geq n+2$ as soon as $n\geq3$.

\begin{proof}
We first record two elementary facts used throughout.

\smallskip\noindent{\it (F1) Subfamilies.} If $q\geq n+2$ and we choose $n+2$ of the hyperplanes, then any $n+1$ of their defining forms are independent, so they are in general position; moreover $Y_q\subset Y_{n+2}$. A holomorphic map into $Y_q$ is a holomorphic map into $Y_{n+2}$, with the same rank at every point.

\smallskip\noindent{\it (F2) Rank and linear subspaces.} If a holomorphic map $f:\C^m\to\mathbb P^n$ has its image in a linear subspace $\Lambda$ of dimension $d$, then $df_x(\C^m)\subset T_{f(x)}\Lambda$, so $\rk df_x\leq d$ for every $x$.

\medskip\noindent{\it Sufficiency for $n\geq3$.} Let $q\geq n+2$ and $f:\C^{n-1}\to Y_q$ holomorphic. By (F1) we may consider $f$ as a map into $Y_{n+2}$. Theorem~\ref{thm:green} with $k=2$ says that $f(\C^{n-1})$ lies in a linear subspace of dimension at most $\lfloor n/2\rfloor$, so by (F2) $\rk df_x\leq\lfloor n/2\rfloor$ for all $x$. Now $\lfloor n/2\rfloor\leq n-2$ for $n\geq3$, because $n-\lfloor n/2\rfloor=\lceil n/2\rceil\geq2$. Hence $\rk df_x<n-1$ at every point, i.e.\ $f$ is degenerate at every point. So $Y_q$ is $(n-1)$-Brody hyperbolic.

\medskip\noindent{\it Sufficiency for $n=2$.} Let $q\geq5$ and $f:\C\to Y_q$ holomorphic. Theorem~\ref{thm:green} applies with $k=q-2\geq3$ (we are omitting $q=n+k$ hyperplanes), and $\lfloor2/k\rfloor=0$: the image of $f$ lies in a linear subspace of dimension $0$, i.e.\ a point. So every holomorphic map $\C\to Y_q$ is constant, and $Y_q$ is $1$-Brody hyperbolic.

\medskip\noindent{\it Necessity.} The remaining cases are $q\leq n+1$, and $n=2$ with $q=4$. We show that $Y_q$ is not $(n-1)$-Brody hyperbolic there.

\smallskip\noindent{\it Case $q\leq n+1$.}
\begin{enumerate}[label=(\arabic*), itemsep=1pt]
\item Complete the family to $n+1$ hyperplanes in general position (Section~\ref{sec:prelim}), in coordinates $\{x_i=0\}$, $0\leq i\leq n$. Then $Y_q\supset Y_{n+1}=\{x_0\cdots x_n\neq0\}$.
\item In the chart $u_i=x_i/x_0$ put $f(z)=(e^{z_1},\dots,e^{z_{n-1}},1)$, i.e.\ $f=[1:e^{z_1}:\dots:e^{z_{n-1}}:1]$. All coordinates are non-zero, so $f:\C^{n-1}\to Y_{n+1}\subset Y_q$.
\item The Jacobian of $f$ has the block $\mathrm{diag}(e^{z_1},\dots,e^{z_{n-1}})$ and a zero last row: rank $n-1$ everywhere. So $f$ is non-degenerate.
\end{enumerate}

\smallskip\noindent{\it Case $n=2$, $q=4$.}
\begin{enumerate}[label=(\arabic*), itemsep=1pt]
\item In the normal form of Lemma~\ref{lem:normal} the lines are $x_0=0$, $x_1=0$, $x_2=0$ and $x_3:=-(x_0+x_1+x_2)=0$.
\item The map $z\mapsto[-1:1:e^z]$ has coordinates $-1,1,e^z$ and $x_3=-e^z$, none of which vanishes. It is a non-constant entire curve in $Y_4$.
\end{enumerate}

\smallskip So $Y_q$ is not $(n-1)$-Brody hyperbolic in these cases.

\medskip\noindent{\it The second assertion.} Let $n\geq3$ and $n+2\leq q\leq2n$. By sufficiency $Y_q$ is $(n-1)$-Brody hyperbolic, hence divisorially hyperbolic for every Hermitian metric. By (F1) choose $n+2$ of the hyperplanes; the second assertion of Theorem~\ref{thm:green} applies to the $q=n+k$ hyperplanes themselves, with $k=q-n\leq n$, and gives a non-constant entire curve in $\mathbb P^n$ omitting them, i.e.\ in $Y_q$. So $Y_q$ is not Brody hyperbolic.
\end{proof}

The threshold of Theorem~\ref{thm:A} is the case $p=n-1$ of a finer statement, which gives the whole hierarchy of $p$-Brody hyperbolicity for these complements.

\begin{The}\label{thm:profile}
Let $n\geq2$ and let $H_1,\dots,H_q$ be hyperplanes of $\mathbb P^n$ in general position, $q=n+k$ with $k\geq1$.
\begin{enumerate}[label=(\alph*)]
\item If $p>\lfloor n/k\rfloor$, then $Y_q$ is $p$-Brody hyperbolic.
\item If $q\leq n+1$, then $Y_q$ is not $p$-Brody hyperbolic for any $1\leq p\leq n$.
\item If $q=n+2$, then $Y_{n+2}$ is $p$-Brody hyperbolic if and only if $p\geq\lfloor n/2\rfloor+1$. In other words, the maximal dimension of a non-degenerate holomorphic image of $\C^p$ in $Y_{n+2}$ is exactly $\lfloor n/2\rfloor$.
\end{enumerate}
\end{The}

\begin{proof}
We use (F2) of the proof of Theorem~\ref{thm:A}: if the image of $f:\C^p\to\mathbb P^n$ lies in a linear subspace of dimension $d$, then $\rk df_x\leq d$ for all $x$.

\medskip\noindent{\it (a)} Let $f:\C^p\to Y_q$ be holomorphic. By Theorem~\ref{thm:green} (with $m=p$ and $q=n+k$), $f(\C^p)$ lies in a linear subspace of dimension at most $\lfloor n/k\rfloor<p$. By (F2), $\rk df_x\leq\lfloor n/k\rfloor<p$ for all $x$, so $f$ is degenerate at every point. As $f$ was arbitrary, $Y_q$ is $p$-Brody hyperbolic.

\medskip\noindent{\it (b)} Complete the family to $n+1$ hyperplanes in general position, so that $Y_q\supset Y_{n+1}\simeq(\C^*)^n$ with coordinates $u_1,\dots,u_n$. For $1\leq p\leq n$ define $f(z)=(e^{z_1},\dots,e^{z_p},1,\dots,1)\in(\C^*)^n\subset Y_q$. In the coordinates $u$, the Jacobian matrix of $f$ has the block $\mathrm{diag}(e^{z_1},\dots,e^{z_p})$ on top and zeros below, so $\rk df_z=p$ for every $z$: $f$ is a non-degenerate map $\C^p\to Y_q$.

\medskip\noindent{\it (c)} If $p\geq\lfloor n/2\rfloor+1$, then $p>\lfloor n/2\rfloor$ and (a) with $k=2$ gives that $Y_{n+2}$ is $p$-Brody hyperbolic. Conversely, let $1\leq p\leq\lfloor n/2\rfloor$; we construct a non-degenerate map $\C^p\to Y_{n+2}$ in five steps.

\smallskip\noindent{\it Step 1 (setting).} Use the normal form of Lemma~\ref{lem:normal}: $Y_{n+2}=\{[x]:\ x_i\neq0,\ 0\leq i\leq n+1\}$ where $x_{n+1}:=-\sum_{i\leq n}x_i$. Put $r=\lfloor(n+2)/2\rfloor=\lfloor n/2\rfloor+1\geq2$.

\smallskip\noindent{\it Step 2 (classes and constants).} Split $\{0,\dots,n+1\}$ into $r$ classes $C_1,\dots,C_r$, all of size $2$ except one of size $3$ if $n$ is odd. (If $n$ is even, $n+2=2r$; if $n$ is odd, $n+2=2(r-1)+3$.) On each class choose non-zero constants $c_i$ with $\sum_{i\in C_k}c_i=0$: for instance $(1,-1)$ on a class of size $2$ and $(1,1,-2)$ on a class of size $3$.

\smallskip\noindent{\it Step 3 (the functions).} Put $u_k=e^{z_k}$ for $k<r$ and $u_r=1$ (so $z=(z_1,\dots,z_{r-1})\in\C^{r-1}$), and $g_i=c_iu_k$ for $i\in C_k$. Each $g_i$ never vanishes, and
\begin{eqnarray*}
\sum_{i=0}^{n+1}g_i & = & \sum_{k=1}^ru_k\sum_{i\in C_k}c_i\;=\;0 .
\end{eqnarray*}
Hence $g_{n+1}=-\sum_{i\leq n}g_i$, and $f=[g_0:\dots:g_n]:\C^{r-1}\to\mathbb P^n$ takes values in $Y_{n+2}$.

\smallskip\noindent{\it Example.} For $n=3$ one has $r=2$, $C_1=\{0,1\}$, $C_2=\{2,3,4\}$ and $f(z)=[e^z:-e^z:1:1]$; here $x_4=-(e^z-e^z+1+1)=-2\neq0$.

\smallskip\noindent{\it Step 4 (the rank).} Each class has at least two elements, so it contains an index $\leq n$ (only the index $n+1$ is excluded), and the classes are disjoint. Let $A:\C^r\to\C^{n+1}$ be the linear map whose $k$-th column has the entries $c_i$ for $i\in C_k$, $i\leq n$, and $0$ elsewhere: its columns have disjoint non-empty supports, so $A$ is injective, and $f=[A]\circ\varphi$ where $[A]:\mathbb P^{r-1}\to\mathbb P^n$ is the induced linear embedding and $\varphi(z)=[e^{z_1}:\dots:e^{z_{r-1}}:1]$. In the affine chart $u_r\neq0$ of $\mathbb P^{r-1}$, $\varphi(z)=(e^{z_1},\dots,e^{z_{r-1}})$ has the invertible Jacobian $\mathrm{diag}(e^{z_i})$; so $\varphi$ is a local biholomorphism, and $f$ is an immersion of rank $r-1=\lfloor n/2\rfloor$ at every point.

\smallskip\noindent{\it Step 5 (restriction).} Restricting $f$ to a coordinate subspace $\C^p\subset\C^{r-1}$, with $p\leq r-1=\lfloor n/2\rfloor$, gives a map $\C^p\to Y_{n+2}$ whose differential is still injective. This is a non-degenerate map $\C^p\to Y_{n+2}$.
\end{proof}

For $p=n-1$, (c) says that $Y_{n+2}$ is $(n-1)$-Brody hyperbolic if and only if $n-1>\lfloor n/2\rfloor$, that is $n\geq3$: this recovers the case $q=n+2$ of Theorem~\ref{thm:A}, and shows that the failure for $n=2$ is the first instance of a pattern. Part~(a) is sharp for $p=1$ by the second assertion of Theorem~\ref{thm:green}, and for every $p$ when $q=n+2$ by~(c).

\begin{The}[Complete hierarchy for hyperplane complements]\label{thm:sharp}
Let $n\geq2$, $1\leq p\leq n$, and let $Y_q$ be the complement of $q\geq1$ hyperplanes in general position in $\mathbb P^n$. Then $Y_q$ is $p$-Brody hyperbolic if and only if
$$q\ \geq\ n+\Big\lfloor\frac np\Big\rfloor+1 .$$
Equivalently, for $q=n+k$ with $k\geq2$ there is a non-degenerate holomorphic map $\C^p\to Y_q$ if and only if $p\leq\lfloor n/k\rfloor$, and for $q\leq n+1$ there is one for every $p\leq n$.
\end{The}

In particular, the number of hyperplanes to be removed to get $p$-Brody hyperbolicity is $n+\lfloor n/p\rfloor+1$: it is $2n+1$ for $p=1$ (Dufresnoy, Green), $n+2$ for $p=n-1\geq2$ and for $p=n$, and $5$ for $n=2$, $p=1$. In general it decreases from $2n+1$ to $n+2$ as $p$ increases from $1$ to $n$.

\begin{proof}
($\Leftarrow$) If $q\geq n+\lfloor n/p\rfloor+1$, put $k=q-n\geq\lfloor n/p\rfloor+1>n/p$. Then $\lfloor n/k\rfloor\leq n/k<p$, and Theorem~\ref{thm:profile}(a) applies.

($\Rightarrow$) We show that if $q\leq n+\lfloor n/p\rfloor$, there is a non-degenerate map $\C^p\to Y_q$. If $q\leq n+1$, this is Theorem~\ref{thm:profile}(b). So let $k=q-n\geq2$ with $k\leq\lfloor n/p\rfloor$, so that $N:=\lfloor n/k\rfloor\geq p$ and $Nk\leq n$.

\smallskip\noindent{\it Step 1 (coordinates).} Since any $n+1$ of the $q$ forms are independent, we may take $n+1$ of them as coordinates $x_0,\dots,x_n$; the others are $L_j=\sum_{i=0}^na_{ji}x_i$, $1\leq j\leq k-1$. For $T\subset\{0,\dots,n\}$ with $|T|=k-1$, the $n+1$ forms $x_i$ ($i\notin T$) and $L_1,\dots,L_{k-1}$ are independent, which means $\det(a_{ji})_{1\leq j\leq k-1,\,i\in T}\neq0$. More generally, for $J'\subset\{1,\dots,k-1\}$ and $T'\subset\{0,\dots,n\}$ with $|T'|=|J'|$, the $n+1$ forms $x_i$ ($i\notin T'$) and $L_j$ ($j\in J'$) are independent, so every square minor of $a=(a_{ji})$ is non-zero; in particular every $a_{ji}\neq0$, and every $(k-1)\times(k-1)$ minor is non-zero.

\smallskip\noindent{\it Step 2 (an algebraic fact).} Let $K\subset\{1,\dots,n\}$ with $|K|\geq k$. Then the kernel of $a_K=(a_{ji})_{j\leq k-1,\,i\in K}$ contains a vector $c$ with all coordinates non-zero. Indeed, if every vector of the kernel had $c_i=0$ for some $i$, then, since the kernel is not covered by finitely many proper subspaces, there would be $i$ with $\ker a_K\subset\{c_i=0\}$, i.e.\ the coordinate form $c\mapsto c_i$ would lie in the row space of $a_K$: $\sum_j\lambda_ja_{j\,\cdot}=e_i^*$ on $K$, with $\lambda\neq0$. This combination vanishes on the $|K|-1\geq k-1$ columns different from $i$; choosing $k-1$ of them, we get a vanishing $(k-1)\times(k-1)$ minor, a contradiction.

\smallskip\noindent{\it Step 3 (the map).} Split $\{1,\dots,n\}$ into $N$ consecutive blocks $K_1,\dots,K_N$ of size at least $k$ (possible since $Nk\leq n$). For each $m$, choose by Step~2 constants $c_i\neq0$, $i\in K_m$, with $\sum_{i\in K_m}a_{ji}c_i=0$ for all $j\leq k-1$. Put $c_0=1$ and, for $z\in\C^N$,
$$f(z)=[x_0:\dots:x_n],\qquad x_0=1,\quad x_i=c_ie^{z_m}\ \ (i\in K_m).$$
All $x_i$ are non-zero, and for each $j\leq k-1$,
$$L_j(f(z))=a_{j0}+\sum_{m=1}^Ne^{z_m}\sum_{i\in K_m}a_{ji}c_i=a_{j0}\neq0 .$$
So $f:\C^N\to Y_q$. In the chart $x_0\neq0$, choosing $i_m\in K_m$, the coordinate $c_{i_m}e^{z_m}$ depends only on $z_m$ and has non-zero derivative, so $df$ has rank $N$ everywhere and $f$ is non-degenerate. Restricting $f$ to a coordinate subspace $\C^p\subset\C^N$ ($p\leq N$) gives a non-degenerate map $\C^p\to Y_q$.
\end{proof}

\begin{Prop}[Comparison with the logarithmic pseudo-volume form]\label{prop:logK}
Let $n\geq2$ and let $H_1,\dots,H_q$ be hyperplanes of $\mathbb P^n$ in general position, $D=H_1+\dots+H_q$; it is a reduced simple normal crossing divisor. Let $\Phi_{\mathbb P^n,D}$ be the intrinsic logarithmic pseudo-volume form of the pair $(\mathbb P^n,D)$ constructed in [Ded08, Chap.~6] with log-$K$-correspondences, following Voisin [Voi04]. The following conditions are equivalent:
\begin{enumerate}[label=(\roman*)]
\item $q\geq n+2$;
\item $K_{\mathbb P^n}+D=\mathcal O(q-n-1)$ is ample, i.e.\ $Y_q$ is of log general type;
\item $\Phi_{\mathbb P^n,D}\not\equiv0$, and it is then positive outside a proper algebraic subset;
\item $Y_q$ is $n$-Brody hyperbolic, i.e.\ there is no non-degenerate holomorphic map $\C^n\to Y_q$.
\end{enumerate}
If $q\leq n+1$, then $\Phi_{\mathbb P^n,D}\equiv0$.
\end{Prop}

\begin{proof}
(i)$\Leftrightarrow$(ii) is the computation $K_{\mathbb P^n}=\mathcal O(-n-1)$, $D\in|\mathcal O(q)|$. (ii)$\Rightarrow$(iii) is Theorem~B of [Ded08, Chap.~6], whose hypotheses hold: $D$ is reduced with smooth components, hence globally normal crossing. (i)$\Leftrightarrow$(iv) is Theorem~\ref{thm:profile} with $p=n$: for $q\geq n+2$ we have $n>\lfloor n/(q-n)\rfloor$, so (a) applies, and for $q\leq n+1$, (b) gives a non-degenerate map $\C^n\to Y_q$. It remains to show that $\Phi_{\mathbb P^n,D}\equiv0$ if $q\leq n+1$, which gives (iii)$\Rightarrow$(i).

Complete the family to $n+1$ hyperplanes in general position (Section~\ref{sec:prelim}) and put $D'=H_1+\dots+H_{n+1}\geq D$. After a projective change of coordinates, $D'$ is the union of the coordinate hyperplanes $\{x_i=0\}$, $0\leq i\leq n$. Let $Y=\mathbb P^{n+1}$, which is rationally connected, $X=\{x_{n+1}=0\}\simeq\mathbb P^n$, and $X'=\bigcup_{i=0}^n\{x_i=0\}\subset Y$, a reduced hypersurface of degree $n+1$. Then $X+X'\in|\mathcal O(n+2)|=|-K_Y|$ and $X\cap X'=D'$ under the identification $X\simeq\mathbb P^n$. By Theorem~C of [Ded08, Chap.~6], $\Phi_{\mathbb P^n,D'}\equiv0$. Projective transformations act by isomorphisms, for which the functoriality formula (6.1) of [Ded08] holds with no ramification, so this vanishing is independent of the coordinates. Finally, $D\leq D'$ implies $\Phi_{\mathbb P^n,D}\leq\Phi_{\mathbb P^n,D'}$ by Theorem~A(ii) of [Ded08, Chap.~6], hence $\Phi_{\mathbb P^n,D}\equiv0$.
\end{proof}

\begin{Rem}\label{rem:logK}
(a) Proposition~\ref{prop:logK} says that, for hyperplane complements, the dichotomy of the logarithmic Kobayashi--Eisenman volume form [Ded08], [Voi04] is exactly the dichotomy $q\leq n+1$ / $q\geq n+2$ of Theorem~\ref{thm:A}. The volume form only sees maps from $\C^n$ (the case $p=n$). Theorem~\ref{thm:A} gives the same threshold for maps from $\C^{n-1}$ when $n\geq3$, and Theorems~\ref{thm:profile} and~\ref{thm:sharp} give the whole hierarchy $1\leq p\leq n$, with the sharp threshold $q\geq n+\lfloor n/p\rfloor+1$. We do not know whether log-$K$-correspondences can be used for the intermediate levels $p<n$.

(b) The Kummer coverings of Section~\ref{sec:deg} fit the same framework. Let $A=H_0+\dots+H_n+L_1+\dots+L_k$ and let $\pi_d$ be the finite morphism of Theorem~\ref{thm:D}, with ramification divisor $R=(d-1)(H_0+\dots+H_n)$. Then $\pi_d^*A-R=D_d$, so, whenever $D_d$ has normal crossings, formula (6.1) of [Ded08] reads $\pi_d^*\Phi_{\mathbb P^n,A}=\Phi_{\mathbb P^n,D_d}$. This is the volume-form counterpart of Lemma~\ref{lem:kummer}, which says that maps into $\mathbb P^n\setminus D_d$ and into $Y_q$ correspond through $\pi_d$ with the same rank. We state this as a consistency check.
\end{Rem}

\section{Dependence on the metric}\label{sec:metric}

Divisorial hyperbolicity depends on the Hermitian metric as soon as the manifold is not compact. We show this on the complements $Y_q$: for the Fubini--Study metric there is no dependence (Subsection~\ref{sec:FS}), whereas for surfaces a complete metric adapted to the growth of the maps restores hyperbolicity (Subsection~\ref{sec:surf}).

\subsection{The Fubini--Study metric}\label{sec:FS}

Below the threshold, divisorial hyperbolicity depends on the metric through the growth condition. For the metric induced by the ambient projective space there is no dependence.

\begin{The}\label{thm:B}
Let $n\geq2$, $q\geq1$, and let $\omega_{FS}$ be the Fubini--Study metric of $\mathbb P^n$. Then $(Y_q,\omega_{FS}|_{Y_q})$ is divisorially hyperbolic if and only if $Y_q$ is $(n-1)$-Brody hyperbolic, that is, under the condition of Theorem~\ref{thm:A}.
\end{The}

\noindent{\bf Proof of Theorem~\ref{thm:B}: reduction.} {\it The easy direction.} If $Y_q$ is $(n-1)$-Brody hyperbolic, then it is divisorially hyperbolic for every Hermitian metric, in particular for $\omega_{FS}$ (Theorem~\ref{thm:A}).

\smallskip\noindent{\it The other direction.} We must show that in all other cases, namely $q\leq n+1$ or $(n,q)=(2,4)$ (Theorem~\ref{thm:A}), $Y_q$ is not divisorially hyperbolic for $\omega_{FS}$; that is, we must exhibit a non-degenerate map $\C^{n-1}\to Y_q$ of subexponential growth for $\omega_{FS}$.

\smallskip\noindent{\it Change of coordinates.} Let $\Phi\in PGL_{n+1}(\C)$. It is a diffeomorphism of the compact manifold $\mathbb P^n$, so $\Phi^\star\omega_{FS}$ and $\omega_{FS}$ are uniformly equivalent ($c^{-1}\omega_{FS}\leq\Phi^\star\omega_{FS}\leq c\,\omega_{FS}$, since $d\Phi$ and $d\Phi^{-1}$ are bounded by compactness). If $f$ is a map into $\Phi(Y_q)$, then $f^\star\omega_{FS}$ and $(\Phi^{-1}\circ f)^\star\omega_{FS}$ are uniformly equivalent, and, as recalled in the paragraph on the dependence on the metric in Section~\ref{sec:prelim}, conditions (i) and (ii) hold for one if and only if they hold for the other; the rank is unchanged. So subexponential growth for $\omega_{FS}$ does not depend on the coordinates, and we may work in coordinates in which the hyperplanes are in normal form.

\subsubsection{The case $q\leq n+1$}

Complete the family to $n+1$ hyperplanes, so that $Y_q\supset Y_{n+1}\simeq(\C^*)^n$. The conditions of subexponential growth involve only $f^\star\omega_{FS}$, so it suffices to exhibit a non-degenerate map into $Y_{n+1}$ of subexponential growth for $\omega_{FS}$.

\begin{Prop}\label{prop:torus}
Let $n\geq2$ and $m=n-1$. The map $f(z)=[1:e^{z_1}:\dots:e^{z_m}:1]$ from $\C^m$ to $\mathbb P^n$ is non-degenerate and has subexponential growth with respect to $\omega_{FS}$.
\end{Prop}

\begin{proof}
\noindent{\it Step 1 (reduction to $\mathbb P^m$).} The image of $f$ lies in the hyperplane $\Lambda=\{x_0=x_n\}\simeq\mathbb P^m$, and $f=\iota\circ g$, where
\begin{eqnarray*}
g(z)=[1:e^{z_1}:\dots:e^{z_m}]:\C^m\to\mathbb P^m,\qquad\iota:\mathbb P^m\to\mathbb P^n,\ [x_0:\dots:x_m]\mapsto[x_0:\dots:x_m:x_0],
\end{eqnarray*}
and $\iota$ is a linear embedding.

\smallskip\noindent{\it Step 2 (the pulled-back metric).} We have
\begin{eqnarray*}
\iota^\star\omega_{FS} & = & i\partial\bar\partial\log\Big(2|x_0|^2+\sum_{j\geq1}|x_j|^2\Big),
\end{eqnarray*}
since $|x_0|^2+|x_n|^2=2|x_0|^2$ on $\Lambda$. This is the Fubini--Study form of the Hermitian scalar product $H_1(x,y)=2x_0\bar y_0+\sum_{j\geq1}x_j\bar y_j$ on $\C^{m+1}$. Let $A=\mathrm{diag}(\sqrt2,1,\dots,1)\in GL_{m+1}(\C)$, so that $H_1(x,y)=\langle Ax,Ay\rangle$ with $\langle\ ,\ \rangle$ the standard product. Then $\iota^\star\omega_{FS}=\phi_A^\star\omega_{FS}^{(m)}$, where $\phi_A$ is the projective automorphism of $\mathbb P^m$ induced by $A$ and $\omega_{FS}^{(m)}$ is the standard Fubini--Study form of $\mathbb P^m$.

\smallskip\noindent{\it Step 3 (uniform equivalence).} The map $\phi_A$ is a diffeomorphism of the compact manifold $\mathbb P^m$, so $d\phi_A$ and $d\phi_A^{-1}$ are bounded, and therefore $\iota^\star\omega_{FS}$ and $\omega_{FS}^{(m)}$ are uniformly equivalent. (The same argument shows that the Fubini--Study metrics of any two Hermitian scalar products are uniformly equivalent.) Since $f^\star\omega_{FS}=g^\star(\iota^\star\omega_{FS})$ is then uniformly equivalent to $g^\star\omega^{(m)}_{FS}$, conditions (i) and (ii) for $f$ with respect to $\omega_{FS}$ are equivalent to those for $g$ with respect to $\omega_{FS}^{(m)}$ [Mar26b, \S5] (see the paragraph on the dependence on the metric in Section~\ref{sec:prelim}).

\smallskip\noindent{\it Step 4 (conclusion).} The map $g$ is non-degenerate: in the chart $x_0\neq0$ it is $(e^{z_1},\dots,e^{z_m})$, with Jacobian $\mathrm{diag}(e^{z_j})$ of rank $m$; hence so is $f=\iota\circ g$, $\iota$ being an embedding. Finally $g$ has subexponential growth with respect to $\omega_{FS}^{(m)}$ by [Mar26a, Prop.~6.4], which is stated there for the map $[1:e^{z_1}:\dots:e^{z_m}:0]$ into $\mathbb P^{m+1}$, that is, $g$ composed with the isometric inclusion of $\mathbb P^m$ as the hyperplane $\{x_{m+1}=0\}$.
\end{proof}

\begin{Rem}
One can also verify the growth conditions directly. For $f$ itself, with $z_j=x_j+iy_j$, $u_j=e^{2x_j}$, $S=2+\sum_ju_j$ (this is $|x_0|^2+|x_n|^2+\sum_j|x_j|^2$ on the image of $f$) and $p_j=u_j/S$, $p_0=2/S$, the pull-back is $f^\star\omega_{FS}=i\partial\bar\partial\log S$. Since $S$ depends only on $x_j=\mathrm{Re}\,z_j$, $\partial_{z_j}\partial_{\bar z_k}=\frac14\partial_{x_j}\partial_{x_k}$, and $\partial_{x_j}\log S=2p_j$, $\partial_{x_k}p_j=2(p_j\delta_{jk}-p_jp_k)$. So its Hermitian matrix is
\begin{eqnarray*}
h & = & D-pp^T,\qquad D=\mathrm{diag}(p_j)_{j\geq1},
\end{eqnarray*}
and, since $\sum_{j\geq1}p_j=1-p_0$,
\begin{eqnarray*}
\det h & = & \det D\,\big(1-p^TD^{-1}p\big)\;=\;\Big(\prod_{j\geq1}p_j\Big)\Big(1-\sum_{j\geq1}p_j\Big)\;=\;p_0p_1\cdots p_m .
\end{eqnarray*}
The volume form is $2^m\det h\,dV$, and $0<p_j\leq1$ gives $V(t)\leq2^m\mathrm{vol}(B_t)=O(t^{2m})$, so $F$ grows polynomially and (ii) holds. This is the computation of [Mar26a, Prop.~6.4] with $S=2+\sum u_j$ in place of $1+\sum u_j$; the lower bound needed for (i) is the part that we take from there.
\end{Rem}

\subsubsection{The case $(n,q)=(2,4)$}

We work in the normal form of Lemma~\ref{lem:normal}, with the fourth line $x_3=-(x_0+x_1+x_2)=0$.

\smallskip\noindent{\it Step 1.} The map $g(w)=[-1:1:w]$ sends $\C^*$ into $Y_4$: its coordinates are $-1,1,w$ and $x_3=-w$, none of which vanishes for $w\in\C^*$.

\smallskip\noindent{\it Step 2 (finite area).} The map $g$ is the restriction to $\C^*$ of the linear embedding $\hat g:\mathbb P^1\to\mathbb P^2$, $[s:t]\mapsto[-s:s:t]$, of $\mathbb P^1$ onto the line $\{x_0+x_1=0\}$ (with $w=t/s$). The form $\hat g^\star\omega_{FS}$ is smooth on the compact manifold $\mathbb P^1$, so $\int_{\C^*}g^\star\omega_{FS}\leq\int_{\mathbb P^1}\hat g^\star\omega_{FS}<\infty$; and $g$ is non-constant.

\smallskip\noindent{\it Step 3.} By Lemma~\ref{lem:finitearea}, $g\circ\exp:\C\to Y_4$ is a non-constant entire curve of subexponential growth. As $n=2$, non-constant means non-degenerate. So $Y_4$ is not divisorially hyperbolic for $\omega_{FS}$.

\smallskip Combining the two cases proves Theorem~\ref{thm:B}.

\begin{The}[The Fubini--Study metric at every level]\label{thm:FSall}
Let $n\geq2$, $1\leq p\leq n$ and $q\geq1$. The following are equivalent: (i) $(Y_q,\omega_{FS})$ is $p$-divisorially hyperbolic; (ii) $Y_q$ is $p$-Brody hyperbolic; (iii) $q\geq n+\lfloor n/p\rfloor+1$. For $p=n-1$ this is Theorem~\ref{thm:B}, and for $p=1$ it says that $(Y_q,\omega_{FS})$ is $1$-divisorially hyperbolic if and only if $Y_q$ is Brody hyperbolic (Theorem~\ref{thm:level1}).
\end{The}

\begin{proof}
(ii)$\Leftrightarrow$(iii) is Theorem~\ref{thm:sharp}, and (ii)$\Rightarrow$(i) holds for every metric (Definition~\ref{def:pdiv}). Suppose (iii) fails: $q\leq n+\lfloor n/p\rfloor$. The non-degenerate maps $f:\C^p\to Y_q$ constructed in Theorem~\ref{thm:profile}(b) and Theorem~\ref{thm:sharp} have the form $f=[A]\circ G_p$ with $G_p(z)=[1:e^{z_1}:\dots:e^{z_p}]:\C^p\to\mathbb P^p$ and $A:\C^{p+1}\to\C^{n+1}$ an injective linear map: for the first, $x=(1,e^{z_1},\dots,e^{z_p},1,\dots,1)$, and for the second $x_0=1$, $x_i=c_ie^{z_m}$ restricted to $z_{p+1}=\dots=z_N=0$, whose columns have disjoint supports. As in Steps 2 and~3 of the proof of Proposition~\ref{prop:torus}, $f^\star\omega_{FS}$ is uniformly equivalent to $G_p^\star\omega_{FS}^{(p)}$, since $A$ induces a projective embedding $\mathbb P^p\to\mathbb P^n$ and $\mathbb P^p$ is compact. The growth conditions at level $p$ only involve the pull-back metric on $\C^p$, so they are equivalent for $f$ and $G_p$, and $G_p$ has subexponential growth by [Mar26a, Prop.~6.4], as in Step~4 of that proof. Hence (i) fails.
\end{proof}

\subsection{Complete metrics on surfaces}\label{sec:surf}

For $n=2$ the dependence on the metric is real.

\begin{The}\label{thm:C}
Let $n=2$.
\begin{enumerate}[label=(\alph*)]
\item (Metric.) For $1\leq q\leq4$, $Y_q$ carries a complete Hermitian metric $\omega$ such that no non-constant holomorphic map $\C\to Y_q$ has subexponential growth with respect to $\omega$. Since for $n=2$ one has $\C^{n-1}=\C$ and non-degenerate means non-constant, $(Y_q,\omega)$ is divisorially hyperbolic.
\item (Classification.) For every $m\geq1$, every non-constant holomorphic map $\C^m\to Y_4$ takes values in one of three curves isomorphic to $\C^*$, the diagonals of the complete quadrilateral.
\end{enumerate}
\end{The}

Thus for $n=2$ and $q\leq4$, $Y_q$ is not divisorially hyperbolic for $\omega_{FS}$ (Theorem~\ref{thm:B}) and is divisorially hyperbolic for a suitable complete metric. Part~(b) is a genuinely several-variable statement and is of independent interest; part~(a) only uses maps from $\C$, which is all that divisorial hyperbolicity of a surface requires, and the growth argument in its proof (Lemma~\ref{lem:bloch}) is a one-variable argument.

\begin{proof}
\noindent{\bf Proof of (b).} We use the normal form of Lemma~\ref{lem:normal} for $n=2$: $Y_4=\{[x_0:x_1:x_2]:\ x_0,x_1,x_2,x_3\neq0\}$ with $x_3=-(x_0+x_1+x_2)$. Let $f:\C^m\to Y_4$ be non-constant, and $g_i=x_i\circ f$ for a lift of $f$ to $\C^3\setminus\{0\}$.

\smallskip\noindent{\it Step 1 (structure).} By Theorem~\ref{thm:struct} with $n=2$, there is a partition of $\{0,1,2,3\}$ into classes with at least two elements, and non-zero constants $c_i$ with $g_i=c_iu_k$ for $i\in C_k$, where the $u_k$ are nowhere vanishing entire functions on $\C^m$. A single class of four elements would give $f=[c_0:c_1:c_2]$ constant, which is excluded. So there are $r=2$ classes, say $\{i,j\}$ and $\{k,l\}$, with
\begin{eqnarray*}
g_i=c_iu_1,\quad g_j=c_ju_1,\quad g_k=c_ku_2,\quad g_l=c_lu_2 .
\end{eqnarray*}

\smallskip\noindent{\it Step 2 (the coefficients).} The relation $g_0+\dots+g_3=0$ reads $(c_i+c_j)u_1+(c_k+c_l)u_2=0$. The functions $u_1,u_2$ are linearly independent over $\C$: if $\alpha u_1+\beta u_2=0$ with $(\alpha,\beta)\neq(0,0)$, then, as neither $u_1$ nor $u_2$ vanishes, both $\alpha,\beta\neq0$ and $u_1/u_2=-\beta/\alpha$ is constant; but then all four $g_i$ would be constant multiples of one entire function and $f$ would be constant. Hence $c_i+c_j=0=c_k+c_l$.

\smallskip\noindent{\it Step 3 (a diagonal).} It follows that $g_i+g_j=0$, i.e.\ $f$ takes values in $\Delta_{ij|kl}=\{x_i+x_j=0\}$. As $x_0+\dots+x_3=0$ this is the same line as $\{x_k+x_l=0\}$; it is the line joining the opposite vertices $H_i\cap H_j$ and $H_k\cap H_l$ of the complete quadrilateral. There are three such lines, one for each way of splitting $\{0,1,2,3\}$ into two pairs: the diagonals.

\smallskip\noindent{\it Step 4 ($\Delta\cap Y_4\simeq\C^*$).} A diagonal $\Delta$ meets $H_i$ only at $H_i\cap H_j$, since $x_i=0$ and $x_i+x_j=0$ force $x_j=0$; similarly for $H_j$, $H_k$, $H_l$. So $C_s=\Delta_s\cap Y_4$ is the projective line $\Delta_s\simeq\mathbb P^1$ minus the two vertices, which is isomorphic to $\C^*$.

\smallskip\noindent{\it Step 5 (the lift).} Since $f:\C^m\to C_s\simeq\C^*$ and $\C^m$ is simply connected, $f=\iota_s\circ e^h$ with $\iota_s:\C^*\to C_s$ an isomorphism and $h:\C^m\to\C$ holomorphic. As $f$ is non-constant, so is $h$. This proves (b).

\medskip\noindent{\bf Proof of (a), case $q\leq3$.} Here $Y_1\simeq\C^2$, $Y_2\simeq\C\times\C^*$ and $Y_3\simeq(\C^*)^2$.

\smallskip\noindent{\it Step 1 (the metric).} On $\C$ let $\omega_{\C}=e^{2(\mathrm{Re}\,w)^2}|dw|^2$, and on $\C^*$ let $\omega_{\C^*}=e^{2(\log|w|)^2}|dw|^2/|w|^2$, which reads $e^{2(\mathrm{Re}\,\zeta)^2}|d\zeta|^2$ in the coordinate $\zeta=\log w$. Let $\omega$ be the sum of the pull-backs of two such metrics by the two projections of $Y_q$ to its factors; it is a Hermitian metric.

\smallskip\noindent{\it Step 2 (completeness).} The metric $\omega_{\C}$ dominates the flat metric $|dw|^2$ of $\C$, which is complete; $\omega_{\C^*}$ dominates the flat cylinder metric $|dw|^2/|w|^2$ of $\C^*$, which is complete too. A metric which dominates a complete metric is complete (a closed bounded set for the larger metric is closed and bounded for the smaller one, hence compact), and the sum of two complete metrics on a product is complete. So $\omega$ is complete.

\smallskip\noindent{\it Step 3 (growth of a map).} Let $f=(f_1,f_2):\C\to Y_q$ be non-constant. A component $f_i$ with values in $\C^*$ lifts as $f_i=e^{h_i}$ (as $\C$ is simply connected), and then $|f_i'|^2_{\omega_{\C^*}}=e^{2(\log|e^{h_i}|)^2}|h_i'|^2=e^{2(\mathrm{Re}\,h_i)^2}|h_i'|^2$; for a component with values in $\C$ we put $h_i=f_i$, and $|f_i'|^2_{\omega_{\C}}=e^{2(\mathrm{Re}\,h_i)^2}|h_i'|^2$. Some $f_i$ is non-constant, hence so is $h_i$, and
\begin{eqnarray*}
|f'|^2_\omega & \geq & e^{2(\mathrm{Re}\,h_i)^2}|h_i'|^2 .
\end{eqnarray*}
By Lemma~\ref{lem:bloch}, $A_f(t)=\int_{D_t}|f'|^2_\omega\,dx\,dy\geq c\,e^{c't^2}$ for $t\geq t_1$ (up to the normalising constant of the area).

\smallskip\noindent{\it Step 4 (condition (ii) fails).} As $A_f$ is non-decreasing, $F(b)=\int_0^bA_f\geq\int_{b-1}^bA_f\geq A_f(b-1)$, so $\log F(b)\geq c'(b-1)^2+\log c$ for $b\geq t_1+1$. Hence for every $C>0$, $b/C-\log F(b)\to-\infty$: condition (ii) fails. So no non-constant map $\C\to Y_q$ has subexponential growth with respect to $\omega$, and, as $n=2$, $(Y_q,\omega)$ is divisorially hyperbolic.

\medskip\noindent{\bf Proof of (a), case $q=4$.} The three curves $C_1,C_2,C_3$ of part (b) are closed complex submanifolds of $Y_4$: each $\Delta_s$ is closed in $\mathbb P^2$ and $C_s=\Delta_s\cap Y_4$. (They may meet each other, which plays no role below.)

\smallskip\noindent{\it Step 1 (a complete reference metric).} Fix a Hermitian metric on $Y_4$. By a theorem of Nomizu and Ozeki [NO61] there is a complete Riemannian metric conformal to it; multiplying a Hermitian metric by a positive function keeps it Hermitian, so this gives a complete Hermitian metric $k$ on $Y_4$.

\smallskip\noindent{\it Step 2 (adapting the metric to each diagonal).} Let $h_s=\iota_{s\star}\omega_{\C^*}$, a Hermitian metric on $C_s$, and write $h_s=\lambda_s\,k|_{C_s}$ with $\lambda_s>0$ smooth (both are Hermitian metrics on the Riemann surface $C_s$, so their ratio is a positive function). Since $C_s$ is a closed submanifold of $Y_4$, the smooth function $\sqrt{\lambda_s}$ extends to a smooth function $u_s$ on $Y_4$ (tubular neighbourhood and partition of unity); the extensions for different $s$ are chosen independently. Put
\begin{eqnarray*}
\omega & = & \Big(1+\sum_su_s^2\Big)k .
\end{eqnarray*}

\smallskip\noindent{\it Step 3 ($\omega$ is complete).} We have $\omega\geq k$ pointwise, so $\omega$-lengths of curves are at least their $k$-lengths and the $\omega$-distance is at least the $k$-distance. Hence an $\omega$-bounded closed set is $k$-bounded and closed, thus compact since $k$ is complete (Hopf--Rinow). So $\omega$ is complete.

\smallskip\noindent{\it Step 4 (growth).} On $C_s$ we have $\omega|_{C_s}\geq u_s^2k|_{C_s}=\lambda_sk|_{C_s}=h_s$. Let $f:\C\to Y_4$ be non-constant. By (b), $f=\iota_s\circ e^h$ for some $s$ and some non-constant $h:\C\to\C$. Then
\begin{eqnarray*}
|f'|^2_\omega & \geq & |f'|^2_{h_s}\;=\;e^{2(\mathrm{Re}\,h)^2}|h'|^2,
\end{eqnarray*}
and the argument of the case $q\leq3$ (Lemma~\ref{lem:bloch} and Step~4 there) shows that condition (ii) fails. So $(Y_4,\omega)$ is divisorially hyperbolic.
\end{proof}

For $n\geq3$ the argument of Theorem~\ref{thm:C} breaks down, because Bloch's theorem has no several-variable analogue: there are holomorphic maps $g:\C^m\to\C^m$ with non-vanishing Jacobian determinant whose image is a proper open subset (Fatou--Bieberbach domains), so $g(B_t)$ need not contain large balls. We circumvent this by using the plurisubharmonicity of the volume density, which gives the result for all maps of finite order.

Write $Y_q\simeq\C^{n+1-q}\times(\C^*)^{q-1}$ for $q\leq n+1$ (Section~\ref{sec:prelim}). The universal cover of $Y_q$ is $\C^n$, with coordinates $\zeta_j=w_j$ on the $\C$ factors and $\zeta_j=\log w_j$ on the $\C^*$ factors. Put $\lambda(x)=\exp(e^{x^2})$ and
$$\omega_\lambda=\sum_{j=1}^n\lambda(\mathrm{Re}\,\zeta_j)\,|d\zeta_j|^2 ,$$
which descends to $Y_q$ because $\mathrm{Re}\,\zeta_j=\log|w_j|$ on the $\C^*$ factors. It is a Hermitian metric, and it is complete, since $\lambda\geq1$ and so $\omega_\lambda$ dominates the product of the flat metrics of $\C$ and of the flat cylinders $|dw|^2/|w|^2$ of $\C^*$, which is complete. A holomorphic map $f:\C^{n-1}\to Y_q$ lifts to $h:\C^{n-1}\to\C^n$ since $\C^{n-1}$ is simply connected. We say that $f$ has {\it finite order} if there are $C,\kappa\geq1$ with $\max_{|z|\leq r}|h(z)|\leq\exp(Cr^\kappa)$ for $r\geq1$.

\begin{The}\label{thm:finiteorder}
Let $n\geq2$ and $1\leq q\leq n+1$. No non-degenerate holomorphic map $f:\C^{n-1}\to Y_q$ of finite order has subexponential growth for $\omega_\lambda$. More precisely, $V(t)\geq\exp(e^{ct^2})$ for large $t$, for some $c>0$ depending on $f$.
\end{The}

\begin{proof}
Put $m=n-1$.

\smallskip\noindent{\it Step 1 (the density is plurisubharmonic).} Let $\Lambda=\mathrm{diag}(\lambda(\mathrm{Re}\,h_j))$ and $G=\partial h$ the $n\times m$ matrix of partial derivatives. The Hermitian matrix of $f^\star\omega_\lambda$ is $G^*\Lambda G$, and by the Cauchy--Binet formula
$$\det(G^*\Lambda G)=\sum_{|J|=m}D_J,\qquad D_J=|\det G_J|^2\prod_{j\in J}\lambda(\mathrm{Re}\,h_j),$$
so the volume density of $f^\star\omega_\lambda/m!$ with respect to Lebesgue measure is, up to a dimensional constant, $D=\sum_JD_J$. Now $\log D_J=\log|\det G_J|^2+\sum_{j\in J}e^{(\mathrm{Re}\,h_j)^2}$ is plurisubharmonic: $\log|\det G_J|^2$ is, and $x\mapsto e^{x^2}$ is convex while $\mathrm{Re}\,h_j$ is pluriharmonic. Hence $D_J=\exp(\log D_J)$ and $D$ are plurisubharmonic, and non-negative. By the sub-mean-value property on balls,
\begin{equation}\label{eq:submean}
D(p)\leq\frac{1}{\mathrm{vol}\,B(p,1)}\int_{B(p,1)}D\qquad\text{for every }p\in\C^m.
\end{equation}

\smallskip\noindent{\it Step 2 (normalisation).} Since $f$ is non-degenerate, there are $J_0$ and $a_0\in\C^m$ with $J(a_0)\neq0$, where $J=\det G_{J_0}$. As $B_t(a_0)\subset B_{t+|a_0|}$ and $V$ is increasing, a lower bound for the volume of the balls centred at $a_0$ gives the same bound for $V$ up to a shift of $t$, which does not affect the statement. So assume $a_0=0$, i.e.\ $J(0)\neq0$. Then every row of $G_{J_0}(0)$ is non-zero; fix $j_0\in J_0$ and put $g=h_{j_0}$. Choose a unit vector $v$ with $\alpha:=|\partial_vg(0)|>0$.

\smallskip\noindent{\it Step 3 (a point with large real part).} Let $r$ be large and $M(r)=\max_{|z|\leq r}|g|$, $A(r)=\max_{|z|\leq r}\mathrm{Re}\,g$. Applying the Cauchy estimate to $s\mapsto g(sv)$ gives $M(r)\geq\alpha r-|g(0)|$. The Borel--Carath\'eodory inequality, applied on the complex line through $0$ and a point where $|g|=M(r)$ on $\bar B_r$, gives $M(r)\leq2A(2r)+3|g(0)|$. Hence, for $r$ large, $A(2r)\geq\alpha r/4$: there is $p$ with $|p|\leq2r$ and $\mathrm{Re}\,g(p)\geq\alpha r/4$.

\smallskip\noindent{\it Step 4 (control near $p$).} By finite order, $M_h(r):=\max_{|z|\leq r}|h|\leq e^{Cr^\kappa}$. By the Cauchy estimates on balls of radius $1$, $g$ is Lipschitz with constant $L\leq C_1e^{C(2r+2)^\kappa}$ on the ball $B_{2r+1}$, which contains the segment $[0,p]$ and $B(p,1)$. Put $\rho=1/(L+1)$. Then $\mathrm{Re}\,g\geq\alpha r/4-1\geq\alpha r/8$ on $B(p,\rho)$. Also $|p|>\rho$, since $|p|\geq(\alpha r/4-|g(0)|)/L>\rho$ for $r$ large. The entries of $G_{J_0}$ are bounded by $C_2M_h(r+1)$ on $B_r$, so $M_J(r):=\max_{|z|\leq r}|J|\leq\exp(C_3r^\kappa)$.

\smallskip\noindent{\it Step 5 (the Jacobian is not too small near $p$).} Let $u=-p/|p|$ and $\varphi(s)=J(p+su)$, holomorphic on $\C$, with $\varphi(|p|)=J(0)\neq0$. Put $r_1=|p|$ and $r_2=6r$, so $\rho<r_1\leq2r<r_2$, and let $M_\varphi(\cdot)$ be the maximum of $|\varphi|$ on discs. Then $M_\varphi(r_1)\geq|J(0)|$ and $M_\varphi(r_2)\leq M_J(8r)\leq e^{C_4r^\kappa}$. Hadamard's three-circles theorem gives, with $\theta=\log(r_1/\rho)/\log(r_2/\rho)$,
$$\log M_\varphi(r_1)\leq(1-\theta)\log M_\varphi(\rho)+\theta\log M_\varphi(r_2).$$
Since $1-\theta=\log(r_2/r_1)/\log(r_2/\rho)\geq\log3/\log(6r/\rho)$, we get
$$\log M_\varphi(\rho)\geq-\frac{|\log|J(0)||+C_4r^\kappa}{1-\theta}\geq-C_5\,r^\kappa\log\frac{6r}{\rho}\geq-C_6\,r^{2\kappa},$$
using $\log(1/\rho)=\log(L+1)\leq C_7r^\kappa$. So there is $p'\in B(p,\rho)$ with $|J(p')|\geq\exp(-C_6r^{2\kappa})$.

\smallskip\noindent{\it Step 6 (conclusion).} Since $\lambda\geq1$, $D(p')\geq D_{J_0}(p')\geq|J(p')|^2\lambda(\mathrm{Re}\,g(p'))\geq e^{-2C_6r^{2\kappa}}\exp\bigl(e^{\alpha^2r^2/64}\bigr)\geq\exp\bigl(e^{\alpha^2r^2/128}\bigr)$ for $r$ large. As $B(p',1)\subset B_{3r}$, \eqref{eq:submean} gives $V(3r)\geq c\,D(p')\geq\exp(e^{c't^2})$ with $t=3r$. Finally $F(b)\geq\int_{b-1}^bV\geq V(b-1)$, so $\log F(b)\geq e^{c'(b-1)^2}$ and, for every $C>0$, $b/C-\log F(b)\to-\infty$: condition (ii) fails.
\end{proof}

\begin{Rem}\label{rem:finiteorder}
(a) Theorem~\ref{thm:finiteorder} covers all non-degenerate maps of finite order, not only the maps into translates of subtori. It contains, as the special case of affine lifts, the maps $f=\exp\circ(c+L\,\cdot)$. (b) For $n=2$ the finite order assumption is not needed, by Theorem~\ref{thm:C}, where Bloch's theorem replaces Steps~3 to~5. (c) The finite order assumption is used only in Steps~4 and~5, to compare the Lipschitz constant of $g$ and the size of the Jacobian with the growth of $\mathrm{Re}\,g$: for $h$ of infinite order these two quantities can be much larger than $\mathrm{Re}\,g(p)$ at the point $p$ chosen in Step~3, and the argument does not close. We do not know whether it can be repaired, for instance by choosing $p$ and the scale $r$ simultaneously, or by another weight $\lambda$.
\end{Rem}

\begin{Question}\label{q:inforder}
Let $n\geq3$ and $q\leq n+1$. Is there a Hermitian metric on $Y_q$ for which $Y_q$ is divisorially hyperbolic, i.e.\ with no non-degenerate map from $\C^{n-1}$ of subexponential growth? By Theorem~\ref{thm:finiteorder}, the metric $\omega_\lambda$ works for all maps of finite order, so the question is whether non-degenerate maps $\C^{n-1}\to Y_q$ of infinite order, and of subexponential growth for $\omega_\lambda$, exist. For $n=2$ the answer is yes by Theorem~\ref{thm:C}.
\end{Question}

\subsection{The level $p=1$ in every dimension}\label{sec:level1}

The dependence on the metric is not special to surfaces. At the level $p=1$ of Definition~\ref{def:pdiv}, that is for entire curves, it holds in every dimension $n\geq2$ and only needs Bloch's theorem in one variable.

\begin{The}\label{thm:level1}
Let $n\geq2$.
\begin{enumerate}[label=(\alph*)]
\item For $1\leq q\leq2n$, $(Y_q,\omega_{FS})$ is not $1$-divisorially hyperbolic; for $q\geq2n+1$ it is $1$-divisorially hyperbolic, since $Y_q$ is then Brody hyperbolic.
\item For every $q\geq1$, $Y_q$ carries a complete Hermitian metric $\omega$ such that $(Y_q,\omega)$ is $1$-divisorially hyperbolic: no non-constant holomorphic map $\C\to Y_q$ has subexponential growth for $\omega$.
\end{enumerate}
Hence for $1\leq q\leq2n$ and every $n\geq2$, $1$-divisorial hyperbolicity of $Y_q$ depends on the metric, and for $q\geq2n+1$ it holds for every metric. For $n=2$ this contains Theorem~\ref{thm:C}(a).
\end{The}

\begin{proof}
(a) {\it Step 1 (a finite-area curve).} For $q\leq n+1$, complete the family to $n+1$ hyperplanes $\{x_i=0\}$ in general position (Section~\ref{sec:prelim}), so that $Y_q\supset Y_{n+1}$, and put $g(w)=[1:w:1:\dots:1]$. Its image is the line $\{x_0=x_2=\dots=x_n\}$, which meets the coordinate hyperplanes only at $w=0$ and $w=\infty$, so $g$ maps $\C^*$ into $Y_{n+1}\subset Y_q$. For $q=n+2$, use the normal form of Lemma~\ref{lem:normal} and put $g(w)=[-1:1:w:\dots:w]$ ($x_2=\dots=x_n=w$); its coordinates are $-1,1,w,\dots,w$ and $x_{n+1}=-(n-1)w$, none of which vanishes for $w\in\C^*$, so $g:\C^*\to Y_{n+2}$. In both cases $g$ is the restriction to $\C^*$ of a linear embedding $\mathbb P^1\to\mathbb P^n$, so $g^\star\omega_{FS}$ is a smooth form on $\mathbb P^1$ and $\int_{\C^*}g^\star\omega_{FS}<\infty$; and $g$ is non-constant.

\smallskip\noindent{\it Step 2.} By Lemma~\ref{lem:finitearea} (at level $p=1$, see the remark after Definition~\ref{def:pdiv}), $g\circ\exp:\C\to Y_q$ is a non-constant entire curve of subexponential growth for $\omega_{FS}$. As $p=1$, non-constant means non-degenerate. This settles the case $q\leq n+2$.

\smallskip\noindent{\it Step 3 (the range $n+3\leq q\leq2n$).} By the second assertion of Theorem~\ref{thm:green} there is a non-constant entire curve in $Y_q$, so $Y_q$ is not Brody hyperbolic. The complement $Y_q$ has the form of Section~\ref{sec:deg}: the coordinate hyperplanes and the linear forms of the other $q-n-1$ hyperplanes, which are not monomials since, by general position, all their coefficients are non-zero. By Theorem~\ref{thm:tori} with $p=1$, $Y_q$ contains a translate $tS$ of a one-dimensional subtorus $S=\{(s^{m_1},\dots,s^{m_n}):s\in\C^*\}$ of $T=(\C^*)^n$, with $m\in\mathbb Z^n\setminus\{0\}$. Let
$$f(z)=[1:a_1e^{m_1z}:\dots:a_ne^{m_nz}],\qquad a_i\neq0,$$
be the parametrisation of $tS$ through $\exp$; it is a non-constant entire curve in $Y_q$. Put $m_0=0$, $a_0=1$, $x=\mathrm{Re}\,z$ and $S(x)=\sum_{i=0}^n|a_i|^2e^{2m_ix}=|\hat f|^2$, where $\hat f$ is the lift. Then $f^\star\omega_{FS}=i\partial\bar\partial\log S=\psi(x)\,dx\,dy$ with $\psi=\frac12(\log S)''$. The function $\log S$ is convex, so $\psi\geq0$, and $(\log S)'=2\sum_im_ip_i$ with $p_i=|a_i|^2e^{2m_ix}/S$ a probability vector, which tends to $2m_{\max}$ as $x\to+\infty$ and to $2m_{\min}$ as $x\to-\infty$. Hence $\int_{\mathbb R}\psi\,dx=m_{\max}-m_{\min}$, which is positive because $m\neq0$ means that $m_0,\dots,m_n$ are not all equal. As in the example of Section~\ref{subsec:strong}, the disc $D_t$ contains $\{|x|<t/2,|y|<\sqrt3t/2\}$ and is contained in $\{|x|<t,|y|<t\}$, so
$$\sqrt3\,t\int_{-t/2}^{t/2}\psi\ \leq\ A_f(t)\ \leq\ 2t\int_{\mathbb R}\psi .$$
Thus $A_f(t)\asymp t$: condition (i) holds, and $F(b)=O(b^2)$, so (ii) holds. So $f$ is a non-constant entire curve of subexponential growth for $\omega_{FS}$.

\smallskip\noindent For $q\geq2n+1$, $Y_q$ is Brody hyperbolic by Theorem~\ref{thm:green}, hence $1$-divisorially hyperbolic for every metric. This proves (a).

\smallskip\noindent(b) {\it Step 1 (a closed embedding in a torus).} We claim that $Y_q$ is isomorphic to a closed complex submanifold of $A=\C^a\times(\C^*)^b$ for suitable $a,b$. For $q\leq n+1$, $Y_q\simeq\C^{n+1-q}\times(\C^*)^{q-1}$ (Section~\ref{sec:prelim}), so $A=Y_q$. For $q\geq n+2$, use the normal form of Lemma~\ref{lem:normal} for the first $n+2$ hyperplanes, with $\ell_j$ the linear forms of the others, $n+3\leq j\leq q$. Since $H_0$ is removed, $x_0\neq0$ on $Y_q$, and
$$\Psi:Y_q\to(\C^*)^{q-1},\qquad y\mapsto\Bigl(\tfrac{x_1}{x_0},\dots,\tfrac{x_{n+1}}{x_0},\tfrac{\ell_{n+3}}{x_0},\dots,\tfrac{\ell_q}{x_0}\Bigr)$$
is a holomorphic embedding with values in $(\C^*)^{q-1}$ (no $\ell_j$ vanishes on $Y_q$). Its image is the zero set in $(\C^*)^{q-1}$ of the holomorphic equations $u_{n+1}=-(1+u_1+\dots+u_n)$ and $u_j=\ell_j(1,u_1,\dots,u_n)$, hence is closed. So $b=q-1$, $a=0$.

\smallskip\noindent{\it Step 2 (the metric).} Let $\zeta_k=w_k$ on the $\C$ factors of $A$ and $\zeta_k=\log w_k$ on the $\C^*$ factors, and put $\omega_A=\sum_k e^{2(\mathrm{Re}\,\zeta_k)^2}|d\zeta_k|^2$; it is well defined on $A$ and complete, since it dominates the flat product metric of $\C^a\times(\C^*)^b$ (with the flat cylinder metric on $\C^*$). Let $\omega$ be its restriction to $Y_q\subset A$. It is complete: an $\omega$-bounded closed subset of $Y_q$ is $\omega_A$-bounded in $A$, because distances for $\omega_A$ are at most those for $\omega$, and closed in $A$ since $Y_q$ is closed in $A$, hence compact.

\smallskip\noindent{\it Step 3 (growth).} Let $f:\C\to Y_q\subset A$ be non-constant. As $\C$ is simply connected, $f$ lifts to $h=(h_k):\C\to\C^{a+b}$ with $w_k\circ f=h_k$ on the $\C$ factors and $w_k\circ f=e^{h_k}$ on the $\C^*$ factors. Some $h_k$ is non-constant, and
$$|f'|^2_\omega\ \geq\ e^{2(\mathrm{Re}\,h_k)^2}|h_k'|^2 .$$
By Lemma~\ref{lem:bloch}, $A_f(t)=\int_{D_t}|f'|^2_\omega\,dx\,dy\geq c\,e^{c't^2}$ for $t$ large. As in Step~4 of the proof of Theorem~\ref{thm:C}, $\log F(b)\geq c'(b-1)^2+\log c$, so condition (ii) fails for every $C>0$, and $f$ does not have subexponential growth. Hence $(Y_q,\omega)$ is $1$-divisorially hyperbolic.
\end{proof}

\begin{Rem}
The same proof applies to every complement $Y$ as in Section~\ref{sec:deg} (the coordinate hyperplanes and further hypersurfaces), which embeds as a closed submanifold of the torus $T\times(\C^*)^k$ (Step~1 of the proof of Theorem~\ref{thm:tori}). It uses Bloch's theorem only in one variable, and this is why it works at level $p=1$ in every dimension, whereas for $p\geq2$ the obstruction of Remark~\ref{rem:finiteorder} remains: Theorem~\ref{thm:finiteorder} treats the level $p=n-1$ for maps of finite order.
\end{Rem}

\section{Hypersurfaces of arbitrary degree}\label{sec:deg}

The proof of Theorem~\ref{thm:A} uses the linear structure of hyperplanes, through Borel's lemma. We now show that for arrangements containing $n+1$ hyperplanes in general position, that is, for divisors of the form $H_0+\dots+H_n+F_1+\dots+F_k$ with the $F_j$ {\it arbitrary} hypersurfaces, the notion of $p$-Brody hyperbolicity can be characterised by tori, through a theorem of Noguchi. Theorem~\ref{thm:A} then becomes a special case, with a different proof.

\subsection{Torus-type arrangements}

Let $H_0,\dots,H_n$ be the coordinate hyperplanes of $\mathbb P^n$, $T=\mathbb P^n\setminus\bigcup H_i\simeq(\C^*)^n$ with coordinates $u_i=x_i/x_0$. Let $F_1,\dots,F_k$, $k\geq1$, be homogeneous polynomials of degrees $d_j$ which are not monomials, and
\begin{eqnarray*}
f_j(u) & = & F_j(1,u)\;=\;\sum_{\alpha\in S_j}c_{j,\alpha}\,u^\alpha,\qquad c_{j,\alpha}\neq0,\ |S_j|\geq2,
\end{eqnarray*}
where $S_j\subset\N^n$ is the {\bf support} of $F_j$. Put
\begin{eqnarray*}
Y & = & \mathbb P^n\setminus\Big(\bigcup_{i=0}^nH_i\cup\bigcup_{j=1}^k\{F_j=0\}\Big)\;=\;\{u\in T:\ f_1(u)\cdots f_k(u)\neq0\}.
\end{eqnarray*}
A {\bf subtorus} of $T$ is a connected algebraic subgroup, and a {\bf translate} of it is a coset $tS$. The $(n-1)$-dimensional subtori are the groups $S_\lambda=\{s\in T:s^\lambda=1\}$ with $\lambda\in\Z^n$ primitive, and their translates are the sets $C_{\lambda,c}=\{u\in T:u^\lambda=c\}$, $c\in\C^*$.

We use the following theorem for entire curves in semi-abelian varieties; we only need the case of algebraic tori $A=(\C^*)^N$, where a semi-abelian subvariety is a subtorus, i.e.\ a connected algebraic subgroup.

\begin{The}[Noguchi {[Nog81]}, see also {[NWY02]}, {[NW14]}]\label{thm:Nog}
Let $A$ be a semi-abelian variety and $f:\C\to A$ a holomorphic map. Then the Zariski closure of $f(\C)$ in $A$ is a translate of a semi-abelian subvariety of $A$.
\end{The}

This is a statement about maps defined on $\C$ only. We need it for maps from $\C^m$, which we deduce from it. The deduction uses the following fact.

\begin{Fact}\label{fact:baire}
The projective space $\mathbb P^{m-1}$ is not a countable union of proper algebraic subsets.
\end{Fact}

\begin{proof}
Irreducibility alone does not give this, since it only concerns {\it finite} unions. We use the Baire category theorem instead.

\smallskip\noindent{\it Step 1.} Let $E\subsetneq\mathbb P^{m-1}$ be a proper algebraic subset. It is the common zero set of homogeneous polynomials, not all of which vanish identically on $\mathbb P^{m-1}$ (otherwise $E=\mathbb P^{m-1}$). So $E$ is contained in the zero set of a non-zero homogeneous polynomial $P$.

\smallskip\noindent{\it Step 2.} $E$ is closed for the Euclidean topology, and has empty interior: if $E$ contained a non-empty open set, then $P$ would vanish on a non-empty open subset of $\C^m$ (the cone over it), hence identically, a contradiction.

\smallskip\noindent{\it Step 3.} Since $\mathbb P^{m-1}$ is compact Hausdorff, it is a Baire space: a countable union of closed sets with empty interior has empty interior. As $\mathbb P^{m-1}$ itself has non-empty interior, it is not a countable union of proper algebraic subsets.
\end{proof}

\begin{Lem}\label{lem:Cm}
Let $A=(\C^*)^N$ and $f:\C^m\to A$ holomorphic. Then, for any $a\in\C^m$, the Zariski closure of $f(\C^m)$ in $A$ is a translate $f(a)\cdot S_0$ of a subtorus $S_0$ of $A$.
\end{Lem}

\begin{proof}
For $m=1$ this is Theorem~\ref{thm:Nog} (a translate of a subtorus containing $f(a)$ is $f(a)\cdot S$), so let $m\geq2$ and fix $a\in\C^m$.

\medskip\noindent{\it Step 1 (restriction to lines).} For a line $L=\{a+tv:t\in\C\}$ through $a$, Theorem~\ref{thm:Nog} applied to $t\mapsto f(a+tv)$ says that the Zariski closure of $f(L)$ is a translate of a subtorus and contains $f(a)$; i.e.\ it equals $f(a)\cdot S_L$ for a subtorus $S_L$ of $A$.

\medskip\noindent{\it Step 2 (countably many tori).} The subtori of $A=(\C^*)^N$ correspond to the saturated sublattices of $\Z^N$, so there are countably many of them. For each subtorus $S$ let
\begin{eqnarray*}
E_S & = & \{[v]\in\mathbb P^{m-1}:\ f(a+tv)\in f(a)\cdot S\ \text{ for all }t\in\C\}.
\end{eqnarray*}

\medskip\noindent{\it Step 3 ($E_S$ is algebraic).} Let $\psi$ be a polynomial vanishing on the closed set $f(a)\cdot S$. The Taylor expansion of $\psi\circ f$ at $a$ is $\sum_{r\geq0}Q_r^\psi$ with $Q_r^\psi$ homogeneous of degree $r$, and therefore $\psi(f(a+tv))=\sum_rQ_r^\psi(v)\,t^r$. This vanishes for all $t$ if and only if $Q_r^\psi(v)=0$ for all $r$. A point of $A$ lies in $f(a)\cdot S$ if and only if all such $\psi$ vanish at it. Hence $E_S$ is the intersection, over all such $\psi$ and all $r$, of the algebraic sets $\{Q_r^\psi=0\}$, so it is an algebraic subset of $\mathbb P^{m-1}$.

\medskip\noindent{\it Step 4 (one torus contains everything).} Every $[v]$ lies in $E_{S_L}$ for the line $L$ it defines, so $\mathbb P^{m-1}=\bigcup_SE_S$, a countable union of algebraic subsets. By Fact~\ref{fact:baire}, $E_S=\mathbb P^{m-1}$ for some $S$. This means that every line through $a$ is mapped into $f(a)\cdot S$, i.e.\ $f(\C^m)\subset f(a)\cdot S$.

\medskip\noindent{\it Step 5 (minimal torus).} Let $S_0$ be a subtorus of minimal dimension with $f(\C^m)\subset f(a)\cdot S_0$. For a subtorus $S\subsetneq S_0$ we have $\dim S<\dim S_0$, so $E_S\neq\mathbb P^{m-1}$ by minimality: $E_S$ is a proper algebraic subset. By Fact~\ref{fact:baire} again, the countable union of the $E_S$, $S\subsetneq S_0$, is not all of $\mathbb P^{m-1}$: there is a direction $[v]\notin\bigcup_{S\subsetneq S_0}E_S$. Let $L$ be the corresponding line.

\medskip\noindent{\it Step 6 (conclusion).} Since $f(L)\subset f(a)\cdot S_0$ and $f(a)\cdot S_0$ is Zariski closed, $f(a)\cdot S_L\subset f(a)\cdot S_0$, i.e.\ $S_L\subset S_0$. Also $[v]\in E_{S_L}$. The choice of $[v]$ excludes $S_L\subsetneq S_0$, so $S_L=S_0$. Thus $f(a)\cdot S_0$ is the Zariski closure of $f(L)$, hence is contained in the Zariski closure of $f(\C^m)$, which is itself contained in $f(a)\cdot S_0$ by Step~5.
\end{proof}

\begin{The}\label{thm:tori}
In the setting above, for every $1\leq p\leq n$, $Y$ is $p$-Brody hyperbolic if and only if $Y$ contains no translate of a subtorus of $T$ of dimension $p$.
\end{The}

\begin{proof}
\noindent{\it ($\Leftarrow$)} If $tS\subset Y$ with $S$ a subtorus of dimension $p$, then $f(z)=t\cdot\exp(\ell(z))$, with $\ell:\C^p\to\mathrm{Lie}(S)$ a linear isomorphism and $\exp:\mathrm{Lie}(S)\to S$ the exponential map, is a non-degenerate map $\C^p\to Y$ (its differential at $z$ is injective because $\exp$ is a local biholomorphism onto $S$).

\medskip\noindent{\it ($\Rightarrow$)} Let $f:\C^p\to Y$ be non-degenerate.

\smallskip\noindent{\it Step 1 (embedding in a torus).} Embed $Y$ as the closed subvariety
\begin{eqnarray*}
\{(u,w)\in T\times(\C^*)^k:\ w_jf_j(u)=1\ \text{ for all }j\}
\end{eqnarray*}
of the torus $A=T\times(\C^*)^k$, through $u\mapsto(u,1/f_1(u),\dots,1/f_k(u))$; it is well defined since $f_j$ does not vanish on $Y$. Let $\tilde f:\C^p\to A$ be the corresponding map and $\mathrm{pr}:A\to T$ the projection, so $\mathrm{pr}\circ\tilde f=f$.

\smallskip\noindent{\it Step 2 (Zariski closure).} By Lemma~\ref{lem:Cm} (which is where Noguchi's theorem enters, through its extension to maps from $\C^p$), the Zariski closure $Z$ of $\tilde f(\C^p)$ is a translate $z\cdot S'$ of a subtorus $S'$ of $A$. Since the embedded copy of $Y$ is Zariski closed in $A$ and contains $\tilde f(\C^p)$, we have $Z\subset Y$ (embedded).

\smallskip\noindent{\it Step 3 ($\dim Z\geq p$).} Let $x\in\C^p$ with $\rk df_x=p$. Since $f=\mathrm{pr}\circ\tilde f$, also $\rk d\tilde f_x=p$, so $\tilde f$ is an immersion near $x$ and $M=\tilde f(U)$, for a small neighbourhood $U$ of $x$, is a complex submanifold of $A$ of dimension $p$. It is contained in the algebraic variety $Z$, and a complex submanifold of dimension $p$ contained in an algebraic variety forces $\dim Z\geq p$.

\smallskip\noindent{\it Step 4 (back to $T$).} The projection $\mathrm{pr}:A\to T$ is a group homomorphism and is injective on the embedded copy of $Y$ (the point $(u,w)$ is determined by $u$). If $s,s'\in S'$ have the same image, then $zs$ and $zs'$ lie in $Z\subset Y$ (embedded) and have the same image, so $zs=zs'$ and $s=s'$: $\mathrm{pr}$ is injective on $S'$. Hence $S=\mathrm{pr}(S')$ is a subtorus of $T$ with $\dim S=\dim S'=\dim Z\geq p$, and $\mathrm{pr}(Z)=\mathrm{pr}(z)\cdot S=:tS$ is a translate of $S$. As $\mathrm{pr}$ maps the embedded copy of $Y$ onto $Y$, $tS\subset Y$.

\smallskip\noindent{\it Step 5.} Any subtorus of dimension $\geq p$ contains a subtorus of dimension $p$ (choose a primitive sublattice of rank $p$ in the lattice of $S$), and a translate of it lies in $tS\subset Y$. So $Y$ contains a translate of a $p$-dimensional subtorus.
\end{proof}

For $p=1$ this is the classical criterion: $Y$ is Brody hyperbolic if and only if it contains no translate of a one-dimensional subtorus ($\simeq\C^*$). For $p=n-1$ it gives an explicit criterion. For $\lambda\in\Z^n$ primitive and $1\leq j\leq k$, the {\bf $\lambda$-classes} of $S_j$ are the classes of the relation $\alpha\sim\alpha'\Leftrightarrow\alpha-\alpha'\in\Z\lambda$ on $S_j$, and a class is a {\bf singleton} if it has one element.

\begin{Prop}\label{prop:supports}
(a) The coset $C_{\lambda,c}$ is contained in $Y$ if and only if, for every $j$, exactly one $\lambda$-class $K$ of $S_j$ has total $\tau_{j,K}(c)=\sum_{\alpha\in K}c_{j,\alpha}c^{m(\alpha)}\neq0$, where $\alpha=\alpha_K+m(\alpha)\lambda$ for a fixed $\alpha_K\in K$. 

(b) $Y$ is $(n-1)$-Brody hyperbolic if and only if no coset $C_{\lambda,c}$ is contained in $Y$. In particular this holds if, for every primitive $\lambda$, there is some $j$ such that $S_j$ has at least two singleton $\lambda$-classes.
\end{Prop}

\begin{proof}
{\bf (a)} \emph{Step 1 (restriction of $f_j$).} Let $\alpha\in K$ with $\alpha=\alpha_K+m(\alpha)\lambda$. On $C_{\lambda,c}=\{u^\lambda=c\}$ one has $u^\alpha=u^{\alpha_K}(u^\lambda)^{m(\alpha)}=c^{m(\alpha)}u^{\alpha_K}$, so
\begin{eqnarray*}
f_j|_{C_{\lambda,c}} & = & \sum_K\tau_{j,K}(c)\,u^{\alpha_K}.
\end{eqnarray*}

\smallskip\noindent\emph{Step 2 (characters).} Since $\lambda$ is primitive, $S_\lambda$ is connected, hence a torus of dimension $n-1$, whose character group is $\Z^n/\Z\lambda\simeq\Z^{n-1}$. The coset $C_{\lambda,c}=u_0S_\lambda$ (with $u_0^\lambda=c$) is parametrised by $S_\lambda$, and on it $u^{\alpha_K}=u_0^{\alpha_K}s^{\alpha_K}$ is a non-zero constant times a character of $S_\lambda$. Distinct classes give distinct characters, because $\alpha_K-\alpha_{K'}\notin\Z\lambda$. So $f_j|_{C_{\lambda,c}}$ is a Laurent polynomial on the torus $S_\lambda\simeq(\C^*)^{n-1}$ whose monomials are indexed by the classes $K$, with coefficients $\tau_{j,K}(c)\,u_0^{\alpha_K}$, non-zero if and only if $\tau_{j,K}(c)\neq0$.

\smallskip\noindent\emph{Step 3 (an elementary fact).} {\it A Laurent polynomial $P=\sum_{\beta\in B}a_\beta s^\beta$ on $(\C^*)^{n-1}$, with $B\subset\Z^{n-1}$ finite, $|B|\geq2$ and all $a_\beta\neq0$, has a zero.}
\begin{enumerate}[label=(\arabic*), itemsep=1pt]
\item Choose $v\in\Z^{n-1}$ outside the finitely many hyperplanes $\{\langle\beta-\beta',v\rangle=0\}$, $\beta\neq\beta'$ in $B$. Then the integers $\langle\beta,v\rangle$ are pairwise distinct.
\item Restrict $P$ to the one-parameter subgroup $t\mapsto(t^{v_1},\dots,t^{v_{n-1}})$: $p(t)=\sum_\beta a_\beta t^{\langle\beta,v\rangle}$ has at least two non-zero terms, with no cancellation.
\item Multiplying by a power of $t$ gives a polynomial of degree $\geq1$ with non-zero constant term. By the fundamental theorem of algebra it has a root $t_0\neq0$.
\item Then $(t_0^{v_1},\dots,t_0^{v_{n-1}})$ is a zero of $P$.
\end{enumerate}

\smallskip\noindent\emph{Step 4 (conclusion of (a)).} If exactly one total $\tau_{j,K}(c)$ is non-zero, then $f_j|_{C_{\lambda,c}}=\tau_{j,K}(c)u^{\alpha_K}$ has no zero. If two or more totals are non-zero, $f_j|_{C_{\lambda,c}}$ is a Laurent polynomial with at least two monomials and non-zero coefficients, so it has a zero by Step~3. If no total is non-zero, $f_j\equiv0$ on $C_{\lambda,c}$. So $f_j$ has no zero on $C_{\lambda,c}$ if and only if exactly one total is non-zero. Since $C_{\lambda,c}\subset Y$ means precisely that no $f_j$ vanishes on it, (a) follows.

\medskip\noindent{\bf (b)} The equivalence is Theorem~\ref{thm:tori} for $p=n-1$, as the $(n-1)$-dimensional subtori are the $S_\lambda$ and their translates are the $C_{\lambda,c}$. If $S_j$ has two singleton classes, their totals are coefficients $c_{j,\alpha}\neq0$ (for a singleton, $m(\alpha)=0$ and the total does not depend on $c$), so two totals are non-zero for every $c$, and by (a) $f_j$ has a zero on every $C_{\lambda,c}$. If this holds for every primitive $\lambda$ (with a $j$ depending on $\lambda$), no coset is contained in $Y$.
\end{proof}

\begin{Cor}\label{cor:linear}
Let $n\geq3$ and let $F_1$ be a hypersurface whose support contains $0,a_1e_1,\dots,a_ne_n$ with $a_i\geq1$ and no other exponent. Then $\mathbb P^n\setminus(H_0\cup\dots\cup H_n\cup\{F_1=0\})$ is $(n-1)$-Brody hyperbolic. In particular this holds for $F_1$ a hyperplane ($a_i=1$) and for $F_1=\sum_{i=0}^nc_ix_i^d$ ($a_i=d$), the case $q=n+2$ of Theorem~\ref{thm:A}.
\end{Cor}

\begin{proof}
The support is $\{0,a_1e_1,\dots,a_ne_n\}$, with $n+1$ elements. By Proposition~\ref{prop:supports}(b) it suffices to show that, for every primitive $\lambda$, at least two of these exponents are singleton $\lambda$-classes.

\smallskip\noindent{\it Step 1 (the differences).} Two exponents lie in the same $\lambda$-class if and only if their difference is a multiple of $\lambda$. The differences of pairs are $a_ie_i$ (pair $\{0,a_ie_i\}$) and $a_ie_i-a_je_j$ (pair $\{a_ie_i,a_je_j\}$). The supports (sets of non-zero coordinates) of these vectors are $\{i\}$ and $\{i,j\}$, and different pairs give different supports; so the difference vectors of two different pairs are never proportional.

\smallskip\noindent{\it Step 2 (counting).} If two different pairs of exponents were in common classes for the same $\lambda$, both differences would be multiples of $\lambda$, hence proportional, contradicting Step~1. So for a given $\lambda$ at most one pair is in a common class; that is, at most one class has two elements, and all the others are singletons (a class with three elements would contain three pairs). At least $n+1-2=n-1\geq2$ exponents are therefore singleton classes, since $n\geq3$. \qedhere
\end{proof}

The proof of the case $q=n+2$ of Theorem~\ref{thm:A} given here is independent of Borel's lemma. Adding more hypersurfaces only shrinks $Y$: a holomorphic map into the smaller complement is also a holomorphic map into the larger one, with the same rank at every point, so $p$-Brody hyperbolicity of the larger complement implies that of the smaller one. Hence Corollary~\ref{cor:linear} covers all $q\geq n+2$ hyperplanes, and arbitrary further hypersurfaces.

For coefficients in general position the criterion becomes purely combinatorial. Say that a primitive $\lambda\in\Z^n$ is {\bf bad} for the supports $(S_1,\dots,S_k)$ if (i) every $S_j$ has at most two $\lambda$-classes, i.e.\ lies on at most two lines parallel to $\lambda$; (ii) at most one $S_j$ has exactly two $\lambda$-classes; and (iii) this $S_j$, if it exists, has at least three elements. Only finitely many $\lambda$ can be bad, namely those parallel to a difference of two elements of some $S_j$: for any other $\lambda$ all classes are singletons, so every $S_j$ has $|S_j|\geq2$ classes and, if $|S_j|=2$, condition (iii) fails.

\begin{Prop}\label{prop:generic}
There is a proper Zariski closed subset $Z$ of the space of coefficients $\prod_j(\C^*)^{S_j}$ such that, for coefficients outside $Z$, some coset $C_{\lambda,c}$ is contained in $Y$ if and only if some primitive $\lambda$ is bad. Hence, for such coefficients, $Y$ is $(n-1)$-Brody hyperbolic if and only if no primitive $\lambda$ is bad for $(S_1,\dots,S_k)$.
\end{Prop}

\begin{proof}
Write $N_j=N_j(\lambda)$ for the number of $\lambda$-classes of $S_j$, and $\mathcal P=\prod_j(\C^*)^{S_j}$ for the parameter space of the coefficients; it is a Zariski open subset of an affine space, hence irreducible.

\medskip\noindent{\it Step 1 (only finitely many $\lambda$ matter).} Let $\Lambda$ be the finite set of primitive $\lambda$ parallel to a difference of two elements of some $S_j$. For $\lambda\notin\Lambda$ all $\lambda$-classes of all $S_j$ are singletons, so each $S_j$ has $|S_j|\geq2$ classes, all with non-zero constant total (the coefficient $c_{j,\alpha}$). By Proposition~\ref{prop:supports}(a) no $C_{\lambda,c}$ lies in $Y$ (each $f_j$ has at least two non-zero totals), and, as shown before the statement, such a $\lambda$ is not bad. So both sides of the equivalence are false for $\lambda\notin\Lambda$, and only $\lambda\in\Lambda$ matter. Fix $\lambda\in\Lambda$.

\medskip\noindent{\it Step 2 (the totals are polynomials).} For a $\lambda$-class $K$ of $S_j$ choose $\alpha_K\in K$ with $m(\alpha_K)=0$ and $m(\alpha)\geq0$ on $K$ (the smallest element along $\lambda$). Then $\tau_{j,K}(c)=\sum_{\alpha\in K}c_{j,\alpha}c^{m(\alpha)}$ is an ordinary polynomial in $c$. Its constant term and its leading coefficient are coefficients $c_{j,\alpha}\neq0$, and its degree $\deg_K$ is determined by $K$ alone, not by the coefficients. For a singleton class it is the non-zero constant $c_{j,\alpha}$; for a non-singleton class distinct elements have distinct $m(\alpha)$, so $\deg_K\geq1$, and as it has no root at $c=0$ it has roots in $\C^*$. Call $(j,K)$ a {\it non-singleton total} if $K$ is not a singleton. (A class $K=S_j$ of a set $S_j$ with a single $\lambda$-class is a non-singleton total, since $|S_j|\geq2$.)

\medskip\noindent{\it Step 3 (the exceptional set).} For two distinct non-singleton totals $(j,K)\neq(j',K')$ (same $j$ and $K\neq K'$, or $j\neq j'$) the polynomials $\tau_{j,K},\tau_{j',K'}$ involve disjoint sets of coefficients. Let $\mathrm{Res}_{(j,K),(j',K')}$ be their Sylvester resultant, a polynomial in these coefficients. Because the degrees and leading coefficients are fixed and non-zero on $\mathcal P$, $\mathrm{Res}\neq0$ at a point of $\mathcal P$ if and only if $\tau_{j,K}$ and $\tau_{j',K'}$ have no common root. Let $Z_{\lambda;(j,K),(j',K')}$ be the zero set of $\mathrm{Res}$ in $\mathcal P$, and let $Z$ be the union of these sets over the finitely many $\lambda\in\Lambda$ and the finitely many pairs of distinct non-singleton totals.

\medskip\noindent{\it Step 4 ($Z$ is a proper closed subset).} Each $Z_{\lambda;\dots}$ is Zariski closed. It is proper: as $\mathcal P$ is irreducible, it suffices to exhibit one point of $\mathcal P$ outside it.
\begin{enumerate}[label=(\arabic*), itemsep=1pt]
\item Choose the coefficients of $\tau_{j,K}$ arbitrarily (non-zero). It has a finite non-empty set $R\subset\C^*$ of roots.
\item For $r\in R$, the condition $\tau_{j',K'}(r)=0$ is an affine hyperplane in the coefficients of $\tau_{j',K'}$, non-trivial because the coefficient of $c^0$ is multiplied by $r^0=1\neq0$.
\item Finitely many hyperplanes do not cover $(\C^*)^{K'}$: choose the coefficients of $\tau_{j',K'}$ outside them; the other coefficients are arbitrary.
\item At this point $\tau_{j,K}$ and $\tau_{j',K'}$ have no common root.
\end{enumerate}
A finite union of proper closed subsets of an irreducible space is proper, so $Z$ is proper. From now on take coefficients outside $Z$: two distinct non-singleton totals never have a common root.

\medskip\noindent{\it Step 5 (if some $C_{\lambda,c}\subset Y$, then $\lambda$ is bad).} Suppose $C_{\lambda,c}\subset Y$ for some $\lambda\in\Lambda$ and $c\in\C^*$. By Proposition~\ref{prop:supports}(a), for each $j$ exactly one total of $S_j$ is non-zero at $c$, so $N_j-1$ totals vanish at $c$; these classes are non-singleton, since singleton totals are non-zero constants.
\begin{itemize}
\item If $N_j\geq3$, two distinct non-singleton totals of $S_j$ would vanish at $c$, a common root: excluded outside $Z$.
\item If $N_j=N_{j'}=2$ for some $j\neq j'$, the vanishing totals of $S_j$ and $S_{j'}$ would have the common root $c$: excluded outside $Z$.
\item If $N_j=2$, the vanishing class is non-singleton, so $|S_j|\geq3$.
\end{itemize}
So all $N_j\leq2$, at most one $N_j$ equals $2$, and it has $|S_j|\geq3$: $\lambda$ is bad.

\medskip\noindent{\it Step 6 (if $\lambda$ is bad, then some $C_{\lambda,c}\subset Y$).} Let $\lambda$ be bad. For $j$ with $N_j=1$, the total $\tau_j$ (of the whole $S_j$) is a non-constant polynomial with finitely many roots.
\begin{itemize}
\item {\it No $j$ has $N_j=2$.} Choose $c\in\C^*$ outside the roots of all these $\tau_j$. Then each $f_j$ has exactly one total, non-zero at $c$.
\item {\it One index $j_0$ has $N_{j_0}=2$,} with classes $K,K'$.
 \begin{enumerate}[label=(\arabic*), itemsep=0pt]
 \item As $|S_{j_0}|\geq3$, one class, say $K$, is non-singleton. Let $c_0\in\C^*$ be a root of $\tau_{j_0,K}$.
 \item $\tau_{j_0,K'}(c_0)\neq0$: $\tau_{j_0,K'}$ is a non-zero constant, or a non-singleton total with no common root with $\tau_{j_0,K}$ outside $Z$.
 \item For $j\neq j_0$ (so $N_j=1$), $\tau_j(c_0)\neq0$ for the same reason: the pair $(j_0,K),(j,S_j)$ avoids $Z$.
 \end{enumerate}
 So at $c=c_0$ every $f_j$ has exactly one non-zero total.
\end{itemize}
In both cases $C_{\lambda,c}\subset Y$ by Proposition~\ref{prop:supports}(a).

\medskip\noindent{\it Step 7 (conclusion).} Steps~5 and~6 show that, outside $Z$, some coset $C_{\lambda,c}$ lies in $Y$ if and only if some primitive $\lambda$ is bad. By Proposition~\ref{prop:supports}(b), $Y$ is $(n-1)$-Brody hyperbolic if and only if no coset lies in $Y$, which gives the last assertion.
\end{proof}

\begin{Cor}\label{cor:dim3}
Let $n\geq3$ and suppose that the affine span of the support $S_1$ of $F_1$ has dimension at least $3$ (for instance, $F_1$ is a hypersurface of any degree $d\geq1$ whose monomials include $x_0^d,x_0^{d-1}x_1,x_0^{d-1}x_2,x_0^{d-1}x_3$). Then, for coefficients outside a proper Zariski closed set, $\mathbb P^n\setminus(H_0\cup\dots\cup H_n\cup\{F_1=0\})$ is $(n-1)$-Brody hyperbolic. In particular this holds for a general hypersurface $F_1$ of any degree $d\geq1$.
\end{Cor}

\begin{proof}
Since the affine span of $S_1$ has dimension at least $3$, there are four affinely independent points $p_1,\dots,p_4\in S_1$ (for the example, $0,e_1,e_2,e_3$, which are the exponents of $x_0^d,x_0^{d-1}x_1,x_0^{d-1}x_2,x_0^{d-1}x_3$ in the coordinates $u_i=x_i/x_0$). Let $\lambda$ be primitive and suppose that $S_1$ has at most two $\lambda$-classes. Distribute the four points among the (at most two) classes: the possible distributions are $4$, $3+1$ or $2+2$ points.
\begin{itemize}
\item If some class contains at least three of the points, these three points are collinear (their differences are multiples of $\lambda$).
\item If the distribution is $2+2$, the two pairs span two lines parallel to $\lambda$, so the four points are coplanar.
\end{itemize}
Both contradict affine independence. So $S_1$ has at least three $\lambda$-classes for every $\lambda$; no $\lambda$ is bad (a bad $\lambda$ needs at most two classes for every $S_j$), and Proposition~\ref{prop:generic} applies: outside a proper Zariski closed set of coefficients, $Y$ is $(n-1)$-Brody hyperbolic. For a general hypersurface of degree $d\geq1$ the monomials $x_0^d,x_0^{d-1}x_i$ ($i\leq3$) occur, so the hypothesis holds. \qedhere
\end{proof}

\begin{Ex}
For $n=2$, let $F_1$ be a general conic ($d=2$): the support is the set of the six lattice points of the triangle with vertices $(0,0),(2,0),(0,2)$:
$$S_1=\{(0,0),(1,0),(2,0),(0,1),(1,1),(0,2)\}.$$ A line contains at most three of these points, and the only lines containing three of them are the three sides of the triangle, which are pairwise non-parallel. So two parallel lines contain at most $3+2=5<6$ of the points: $S_1$ has at least three $\lambda$-classes for every $\lambda$, no $\lambda$ is bad, and the complement of the three coordinate lines and a general conic is $1$-Brody, i.e.\ Brody, hyperbolic.

For a general line ($d=1$), $S_1=\{(0,0),(1,0),(0,1)\}$ has two $\lambda$-classes (one of two points and one singleton) for $\lambda=e_1,e_2,e_1-e_2$, and $k=1$, $|S_1|=3$: these $\lambda$ are bad, so the complement of four lines is not Brody hyperbolic, in accordance with Theorem~\ref{thm:A}.
\end{Ex}

\subsection{Fermat-type arrangements}

Fermat-type arrangements are the case of Corollary~\ref{cor:linear} where the further hypersurfaces are obtained from hyperplanes by a Kummer covering, for which a shorter argument is available. Let $L_j=\{\sum_{i=0}^na_{ji}x_i=0\}$, $1\leq j\leq k$, be hyperplanes such that $H_0,\dots,H_n,L_1,\dots,L_k$ are $q=n+1+k$ hyperplanes in general position (then all $a_{ji}\neq0$: otherwise $L_j$ and $n$ of the coordinate hyperplanes would violate general position). For $d\geq1$ put $F_j=\sum_ia_{ji}x_i^d$ and
\begin{eqnarray*}
D_d & = & H_0+\dots+H_n+F_1+\dots+F_k .
\end{eqnarray*}

\begin{The}\label{thm:D}
For every $d\geq1$, the complement $\mathbb P^n\setminus D_d$ is a finite \'etale cover of $Y_q$, and for every $m\geq1$ the holomorphic maps $\C^m\to\mathbb P^n\setminus D_d$ and $\C^m\to Y_q$ correspond through the lift, with the same rank at each point. Consequently $\mathbb P^n\setminus D_d$ is $(n-1)$-Brody hyperbolic, hence divisorially hyperbolic for every Hermitian metric, if and only if $k\geq1$ when $n\geq3$ and $k\geq2$ when $n=2$; it is Brody hyperbolic if and only if $k\geq n$. The rank of a holomorphic map $\C^m\to\mathbb P^n\setminus D_d$ is at most $\lfloor n/(k+1)\rfloor$.
\end{The}

Let $\pi_d:\mathbb P^n\to\mathbb P^n$, $[z_0:\dots:z_n]\mapsto[z_0^d:\dots:z_n^d]$; it is a finite morphism of degree $d^n$. We describe it over the torus and check how it acts on the divisors.

\smallskip\noindent{\it Over the torus.} Let $U=\{x_0\cdots x_n\neq0\}$. Then $\pi_d^{-1}(U)=U$, and in the affine coordinates $u_i=x_i/x_0$ the map $\pi_d$ is $(u_1,\dots,u_n)\mapsto(u_1^d,\dots,u_n^d)$ of $(\C^*)^n$ to itself. Its Jacobian determinant is $d^n\prod_iu_i^{d-1}\neq0$, so it is a local biholomorphism. It is also a surjective group homomorphism with finite kernel $\mu_d^n$ (the $n$-tuples of $d$-th roots of unity; in homogeneous terms $\mu_d^{n+1}/\mu_d$), hence a Galois covering with group $\mu_d^n$: a finite \'etale covering.

\smallskip\noindent{\it On the divisors.} We have $\pi_d^{-1}(H_i)=H_i$ as sets. For $L_j=\{\sum_ia_{ji}x_i=0\}$, a point $z$ satisfies $\pi_d(z)\in L_j$ if and only if $\sum_ia_{ji}z_i^d=0$, i.e.\ $F_j(z)=0$; so $\pi_d^{-1}(L_j)=\{F_j=0\}$. Hence $\pi_d^{-1}(|A|)=|D_d|$, where $A=H_0+\dots+H_n+L_1+\dots+L_k$, and, taking complements,
\begin{eqnarray*}
\mathbb P^n\setminus D_d & = & \pi_d^{-1}(Y_q),\qquad Y_q\subset U .
\end{eqnarray*}

\begin{Lem}\label{lem:kummer}
The restriction $\pi_d:\mathbb P^n\setminus D_d\to Y_q$ is a finite \'etale covering. Every holomorphic map $f:\C^m\to Y_q$ lifts to $\tilde f:\C^m\to\mathbb P^n\setminus D_d$, and $\rk d\tilde f_x=\rk df_x$ for all $x$. Conversely, if $\tilde f:\C^m\to\mathbb P^n\setminus D_d$ is holomorphic then $\pi_d\circ\tilde f$ has the same rank as $\tilde f$ at each point.
\end{Lem}

\begin{proof}
\noindent{\it Covering.} By the discussion above, $\pi_d:U\to U$ is a finite \'etale covering. The restriction of a covering to the preimage of an open subset of the base is again a covering; applying this to the open subset $Y_q\subset U$ and using $\pi_d^{-1}(Y_q)=\mathbb P^n\setminus D_d$, we get that $\pi_d:\mathbb P^n\setminus D_d\to Y_q$ is a finite \'etale covering.

\smallskip\noindent{\it Lifting.} Let $f:\C^m\to Y_q$ be holomorphic. As $\C^m$ is simply connected and locally path connected, the lifting criterion for coverings gives a continuous lift $\tilde f:\C^m\to\mathbb P^n\setminus D_d$ with $\pi_d\circ\tilde f=f$; it is holomorphic because $\pi_d$ is a local biholomorphism.

\smallskip\noindent{\it Ranks.} Since $\pi_d$ is a local biholomorphism on $\pi_d^{-1}(U)=U\supset\mathbb P^n\setminus D_d$, $d\pi_d$ is an isomorphism at every point of $\mathbb P^n\setminus D_d$. From $f=\pi_d\circ\tilde f$ we get $df_x=d\pi_d\circ d\tilde f_x$, so $\rk df_x=\rk d\tilde f_x$ for all $x$. Conversely, for any holomorphic $\tilde f:\C^m\to\mathbb P^n\setminus D_d$, the map $\pi_d\circ\tilde f$ takes values in $Y_q$ and has the same rank as $\tilde f$ at each point, by the same formula.
\end{proof}

\begin{proof}[Proof of Theorem~\ref{thm:D}]
\noindent{\it Step 1 (transfer).} By Lemma~\ref{lem:kummer}, a non-degenerate map $\C^{n-1}\to\mathbb P^n\setminus D_d$ exists if and only if one exists into $Y_q$: a map into $\mathbb P^n\setminus D_d$ composes with $\pi_d$, a map into $Y_q$ lifts, and the ranks agree. The same holds for non-constant maps from $\C$ (the case $m=1$, where non-constant means rank $1$ at some point).

\smallskip\noindent{\it Step 2 ($(n-1)$-Brody hyperbolicity).} Here $q=n+1+k$. By Step~1 and Theorem~\ref{thm:A}, $\mathbb P^n\setminus D_d$ is $(n-1)$-Brody hyperbolic if and only if $q\geq n+2$ for $n\geq3$, i.e.\ $k\geq1$, and $q\geq5$ for $n=2$, i.e.\ $k=q-3\geq2$.

\smallskip\noindent{\it Step 3 (Brody hyperbolicity).} By Step~1 with maps from $\C$ and Green's theorem, $\mathbb P^n\setminus D_d$ is Brody hyperbolic if and only if $Y_q$ is, i.e.\ if and only if $q\geq2n+1$, i.e.\ $k\geq n$.

\smallskip\noindent{\it Step 4 (rank bound).} Let $\tilde f:\C^m\to\mathbb P^n\setminus D_d$ be holomorphic. Then $f=\pi_d\circ\tilde f:\C^m\to Y_q$, and by Theorem~\ref{thm:green} with $q-n=k+1$ its image lies in a linear subspace of dimension at most $\lfloor n/(k+1)\rfloor$, so $\rk df_x\leq\lfloor n/(k+1)\rfloor$ for all $x$ by (F2) in the proof of Theorem~\ref{thm:A}. By Lemma~\ref{lem:kummer}, $\rk d\tilde f_x=\rk df_x$.
\end{proof}

\begin{Cor}\label{cor:fermatprofile}
For every $d\geq1$ and $p\geq1$: if $p>\lfloor n/(k+1)\rfloor$ then $\mathbb P^n\setminus D_d$ is $p$-Brody hyperbolic; and for $k=1$ it is $p$-Brody hyperbolic if and only if $p\geq\lfloor n/2\rfloor+1$.
\end{Cor}

\begin{proof}
By Lemma~\ref{lem:kummer}, a non-degenerate map $\C^p\to\mathbb P^n\setminus D_d$ exists if and only if one exists into $Y_q$, $q=n+1+k$ (maps lift and project with the same rank at each point). So $\mathbb P^n\setminus D_d$ is $p$-Brody hyperbolic if and only if $Y_q$ is. Theorem~\ref{thm:profile}(a), applied with $q-n=k+1$ in place of $k$, shows that $Y_q$ is $p$-Brody hyperbolic as soon as $p>\lfloor n/(k+1)\rfloor$. For $k=1$ we have $q=n+2$, and Theorem~\ref{thm:profile}(c) says that $Y_{n+2}$ is $p$-Brody hyperbolic if and only if $p\geq\lfloor n/2\rfloor+1$, i.e.\ $p>\lfloor n/(k+1)\rfloor$.
\end{proof}

\begin{Rem}
(a) The pull-back $\pi_d^\star\omega_{FS}$ degenerates along the coordinate hyperplanes, so $\pi_d$ is not a uniform equivalence between $\omega_{FS}$ on $\mathbb P^n\setminus D_d$ and on $Y_q$. Thus neither Theorem~\ref{thm:D} nor Theorem~\ref{thm:tori} says anything about divisorial hyperbolicity for the Fubini--Study metric below the threshold, that is, the analogue of Theorem~\ref{thm:B}.

(b) For a {\it general} hypersurface $D$ of degree $d$, the complement is known to be Kobayashi hyperbolic when $d$ is large enough (Brotbek--Deng [BD19]), hence divisorially hyperbolic. Theorem~\ref{thm:tori} does not apply to divisors which do not contain $n+1$ hyperplanes in general position, because the complement is then not a closed subvariety of a torus in an obvious way.
\end{Rem}

\subsection{Open questions}

The following two questions are the natural next steps; the second is where the techniques of this paper stop.

\begin{Question}
Let $D=F_1+\dots+F_q$ be a divisor of $\mathbb P^n$, $n\geq3$, with simple normal crossings and components of degrees $d_j$ such that $\sum_jd_j\geq n+2$, that is, $K_{\mathbb P^n}+D$ is ample. Is $\mathbb P^n\setminus D$ $(n-1)$-Brody hyperbolic? For hyperplanes this is Theorem~\ref{thm:A}, and for the torus-type arrangements it holds when the supports satisfy the condition of Proposition~\ref{prop:supports}(b), in particular for the coordinate hyperplanes and one general hypersurface of any degree (Corollary~\ref{cor:dim3}). A first case is a general surface of degree $d\geq5$ in $\mathbb P^3$: has its complement non-degenerate maps $\C^2\to\mathbb P^3\setminus S$?
\end{Question}

\begin{Question}
For a general hypersurface $D\subset\mathbb P^n$ of degree $d$, what is the smallest $d$ such that $\mathbb P^n\setminus D$ is $(n-1)$-Brody hyperbolic? Kobayashi's conjecture [Kob70], [Kob98] predicts that the complement of a general hypersurface of degree $d\geq2n+1$ is Kobayashi hyperbolic (known for $d$ large enough [BD19]), hence Brody hyperbolic, in analogy with Theorem~\ref{thm:green}. The threshold $2n+1$ is also suggested by the following heuristic dimension count, which we do not use and do not claim as a proof: the lines of $\mathbb P^n$ form a family of dimension $2(n-1)$, and the restrictions of a degree-$d$ form with at most two distinct roots have codimension $d-2$ among binary forms of degree $d$, so one expects a family of dimension $2n-d$ of lines meeting $D$ in at most two points when $d\leq2n$; the complement of such a line minus these points is $\C$ or $\C^*$. By analogy with Theorem~\ref{thm:A}, one may ask whether $(n-1)$-Brody hyperbolicity already holds for $d\geq n+2$ when $n\geq3$. The proof of Theorem~\ref{thm:tori} would have to be replaced by a several-variable second main theorem for hypersurfaces.
\end{Question}

\section{K\"ahler-type hyperbolicity of the complements}\label{sec:other}

Kobayashi hyperbolicity of $Y_q$ for $q\geq2n+1$ raises the question whether $Y_q$ is hyperbolic in the sense of Gromov, or in one of the related senses of [Mar24], [MP22] and [Mar26b]. We use the definitions of [Mar26b, Definition~2.3]. For a Hermitian metric $\omega$ on $X$ (of full bounded geometry in [Mar26b], in particular complete and of finite volume), with $\tilde\omega$ its lift to the universal cover $\tilde X$, $\omega$ is called:
\begin{itemize}
\item {\it K\"ahler hyperbolic} if $d\omega=0$ and $\tilde\omega=d\tilde\eta$ with $\tilde\eta$ bounded;
\item {\it SKT hyperbolic} if $\partial\bar\partial\omega=0$ and $\tilde\omega=\partial\tilde\alpha+\bar\partial\tilde\beta$ with $\tilde\alpha,\tilde\beta$ bounded;
\item {\it balanced hyperbolic} if $d\omega^{n-1}=0$ and $\tilde\omega^{n-1}=d\tilde\gamma$ with $\tilde\gamma$ bounded;
\item {\it Gauduchon hyperbolic} if $\partial\bar\partial\omega^{n-1}=0$ and $\tilde\omega^{n-1}=\partial\tilde a+\bar\partial\tilde b$ with $\tilde a,\tilde b$ bounded;
\item {\it degenerate balanced} if $d\omega^{n-1}=0$ and $\omega^{n-1}=d\beta$ on $X$ itself, with $\beta$ bounded.
\end{itemize}
Boundedness is with respect to $\omega$. The next result says that none of these properties can hold on $Y_q$ for a K\"ahler metric, in particular for the metric $\omega_{FS}|_{Y_q}$, which is incomplete and so lies outside the framework of [Mar26b], but for which the conditions make formal sense.

\begin{The}\label{thm:notK}
Let $n\geq2$, $q\geq1$, and let $\omega$ be a K\"ahler metric on $Y_q$ such that either (A) $\omega=\omega_{FS}|_{Y_q}$, or (B) $\omega$ is complete and has finite volume (for instance $\omega$ has full bounded geometry). Then $\omega$ is not K\"ahler hyperbolic, SKT hyperbolic, balanced hyperbolic, Gauduchon hyperbolic, nor degenerate balanced. For $q\geq2n+1$ this gives a Kobayashi hyperbolic manifold, hyperbolically embedded in $\mathbb P^n$, which carries no K\"ahler hyperbolic metric of these two kinds.
\end{The}

\begin{proof}
The strategy is the following: each property produces a bounded primitive of the volume form $\tilde\omega^n$ on the universal cover (Step~0); the amenability of $\pi_1(Y_q)$ lets us push it down to $Y_q$ (Steps~1 and~2); and cut-off functions with small gradient contradict the positivity of the volume (Steps~3 and~4).

\medskip\noindent{\it Step 0: reduction.} We show that each property gives a bounded $(2n-1)$-form $\tilde\Omega$ on $\tilde Y_q$ with $d\tilde\Omega=\tilde\omega^n$. We use three facts: $d\omega=0$; the bidegree components of a bounded form are bounded ([Mar26b, Lemma~2.4(a)]); wedging a bounded form with a power of $\tilde\omega$ keeps it bounded.
\begin{itemize}
\item {\it K\"ahler hyperbolic} ($\tilde\omega=d\tilde\eta$): take $\tilde\Omega=\tilde\eta\wedge\tilde\omega^{n-1}$. Then $d\tilde\Omega=d\tilde\eta\wedge\tilde\omega^{n-1}=\tilde\omega^n$.
\item {\it Balanced hyperbolic} ($\tilde\omega^{n-1}=d\tilde\gamma$): take $\tilde\Omega=\tilde\omega\wedge\tilde\gamma$. Then $d\tilde\Omega=\tilde\omega\wedge d\tilde\gamma=\tilde\omega^n$.
\item {\it SKT hyperbolic} ($\tilde\omega=\partial\tilde\alpha+\bar\partial\tilde\beta$):
 \begin{enumerate}[label=(\arabic*), itemsep=0pt]
 \item By types, $\tilde\omega=\partial\tilde\alpha'+\bar\partial\tilde\beta'$ with $\tilde\alpha'=\tilde\alpha^{0,1}$, $\tilde\beta'=\tilde\beta^{1,0}$, bounded.
 \item As $\partial\tilde\omega=\bar\partial\tilde\omega=0$: $\tilde\omega^n=\partial(\tilde\omega^{n-1}\wedge\tilde\alpha')+\bar\partial(\tilde\omega^{n-1}\wedge\tilde\beta')$.
 \item These two forms have types $(n-1,n)$ and $(n,n-1)$, so $\bar\partial$ of the first and $\partial$ of the second vanish.
 \item Hence $\tilde\omega^n=d\tilde\Omega$ with $\tilde\Omega=\tilde\omega^{n-1}\wedge(\tilde\alpha'+\tilde\beta')$.
 \end{enumerate}
\item {\it Gauduchon hyperbolic} ($\tilde\omega^{n-1}=\partial\tilde a+\bar\partial\tilde b$): same argument with $\tilde a'=\tilde a^{n-2,n-1}$, $\tilde b'=\tilde b^{n-1,n-2}$, giving $\tilde\Omega=\tilde\omega\wedge(\tilde a'+\tilde b')$.
\item {\it Degenerate balanced} ($\omega^{n-1}=d\beta$ on $Y_q$): $\Omega=\omega\wedge\beta$ is bounded on $Y_q$ with $d\Omega=\omega^n$. Steps 1 and 2 are not needed; go to Step~3.
\end{itemize}
So assume $\tilde\omega^n=d\tilde\Omega$ with $|\tilde\Omega|\leq M$.

\medskip\noindent{\it Step 1: amenability of $\pi_1(Y_q)$.} Put $\Gamma=\pi_1(Y_q)$. By a theorem of Hattori [Hat75], $\Gamma\simeq\Z^{q-1}$ for $n\geq2$ (send one of the hyperplanes to infinity: the others are $q-1$ affine hyperplanes in general position). In particular $\Gamma$ is abelian, hence amenable: there are finite sets $S_N\subset\Gamma$ with $|gS_N\,\Delta\,S_N|/|S_N|\to0$ for every $g\in\Gamma$ (for instance boxes in $\Z^{q-1}$). Here $\Gamma$ acts on $\tilde Y_q$ by deck transformations, which are isometries of $\tilde\omega$.

\medskip\noindent{\it Step 2: an invariant bounded primitive.} Put $\tilde\Omega_N=\frac1{|S_N|}\sum_{g\in S_N}g^\star\tilde\Omega$.
\begin{enumerate}[label=(\roman*), itemsep=1pt]
\item $d\tilde\Omega_N=\tilde\omega^n$, since $\tilde\omega$ is $\Gamma$-invariant; and $|\tilde\Omega_N|\leq M$, since each $g$ is an isometry.
\item For $h\in\Gamma$, only the terms indexed by the symmetric difference survive:
\begin{eqnarray*}
\|h^\star\tilde\Omega_N-\tilde\Omega_N\|_\infty & \leq & 2M\,\frac{|hS_N\,\Delta\,S_N|}{|S_N|}\;\longrightarrow\;0 .
\end{eqnarray*}
\item Bounded forms are the dual of an $L^1$ space on a separable space, so by Banach--Alaoglu a subsequence converges weak-$*$ to a bounded measurable form $\tilde\Omega_\infty$, $|\tilde\Omega_\infty|\leq M$.
\item $d\tilde\Omega_\infty=\tilde\omega^n$ as currents, and $\tilde\Omega_\infty$ is $\Gamma$-invariant by (ii).
\item So $\tilde\Omega_\infty$ descends to a bounded measurable form $\Omega$ on $Y_q$ with $d\Omega=\omega^n$ as currents (check on evenly covered open sets, with a partition of unity).
\end{enumerate}

\medskip\noindent{\it Step 3: cut-off functions.} We need Lipschitz functions $\chi$ with compact support in $Y_q$, with $0\leq\chi\leq1$, $\chi\to1$ pointwise, and $\int|d\chi|\,dV\to0$.

\smallskip\noindent{\it Case (A).} Let $D=\bigcup_jH_j$, $d(\cdot,D)$ the Fubini--Study distance on $\mathbb P^n$, and $\chi_\varepsilon=\varphi(d(\cdot,D)/\varepsilon)$ with $\varphi=0$ on $[0,1]$, $\varphi=1$ on $[2,\infty)$ and linear in between. Then $\chi_\varepsilon$ is Lipschitz and vanishes within distance $\varepsilon$ of $D$, so its support is a closed subset of $\mathbb P^n$ not meeting $D$, hence compact in $Y_q$. We have $|d\chi_\varepsilon|\leq1/\varepsilon$ on $\{\varepsilon<d(\cdot,D)<2\varepsilon\}$ and $d\chi_\varepsilon=0$ elsewhere. The volume of this set is at most $C\varepsilon^2$, because $D$ is a finite union of real submanifolds of codimension $2$. Hence $\int|d\chi_\varepsilon|\,dV\leq C\varepsilon$.

\smallskip\noindent{\it Case (B).} Take $\chi_R=\varphi(d_\omega(x_0,\cdot)/R)$ with $\varphi=1$ on $[0,1]$, $0$ on $[2,\infty)$ and linear in between. It has compact support because $\omega$ is complete (Hopf--Rinow: closed balls are compact), $|d\chi_R|\leq1/R$, and $\int|d\chi_R|\,dV\leq\mathrm{Vol}(Y_q,\omega)/R\to0$.

\medskip\noindent{\it Step 4: conclusion.} Since $d\Omega=\omega^n$ as currents and $\chi$ is Lipschitz with compact support,
\begin{eqnarray*}
\int_{Y_q}\chi\,\omega^n & = & \int\chi\,d\Omega\;=\;-\int_{Y_q}d\chi\wedge\Omega\;\leq\;c_nM\int_{Y_q}|d\chi|\,dV,
\end{eqnarray*}
where $c_n$ only depends on $n$ (the pointwise norm of $d\chi\wedge\Omega$ is at most $c_n|d\chi||\Omega|$). Letting $\varepsilon\to0$ (case A) or $R\to\infty$ (case B), the right-hand side tends to $0$ while, by monotone convergence, the left-hand side tends to $\int_{Y_q}\omega^n$ (at least $\int_{\{\chi=1\}}\omega^n$, which increases to the volume). This gives $\int_{Y_q}\omega^n\leq0$, which is absurd since this integral is the positive volume of $(Y_q,\omega)$.
\end{proof}

\begin{Rem}\label{rem:complete}
(a) The proof uses two facts only: $\pi_1(Y_q)$ is amenable, and the cut-off functions of Step~3 exist, which is the case for the restriction of a smooth metric of $\mathbb P^n$ and for complete metrics of finite volume. For the K\"ahler hyperbolic, balanced hyperbolic and degenerate balanced cases only the closedness of $\omega$ and of $\omega^{n-1}$ is used; the SKT and Gauduchon cases use that $\omega$ itself is closed. For non-K\"ahler metrics see Theorem~\ref{thm:nonK}, where the idea is to pair the metric with a K\"ahler form.

(b) The group $\pi_1(Y_q)$ is amenable for $n\geq2$ but not for $n=1$, $q\geq3$, where $Y_q$ is a punctured sphere with free fundamental group and the Poincar\'e metric is K\"ahler hyperbolic. This is why the dimension $n\geq2$ is needed.
\end{Rem}

\begin{The}\label{thm:nonK}
Let $n\geq2$, $q\geq1$, and let $\omega$ be a Hermitian metric on $Y_q$, complete and of finite volume, not necessarily K\"ahler. Let $\omega_K$ be a K\"ahler form on $Y_q$ (for instance $\omega_{FS}|_{Y_q}$). Assume
\begin{eqnarray*}
\int_{Y_q}\omega_K\wedge\omega^{n-1}<\infty&&\text{if $\omega$ is balanced or Gauduchon hyperbolic},\\
\int_{Y_q}\omega_K^{n-1}\wedge\omega<\infty&&\text{if $\omega$ is SKT hyperbolic}.
\end{eqnarray*}
Then $\omega$ is not balanced, Gauduchon, nor SKT hyperbolic. The finiteness assumption holds in particular if $\omega_K\leq C\omega$ for some constant $C$, for instance if $\omega\geq c\,\omega_{FS}|_{Y_q}$.
\end{The}

\begin{proof}
The scheme is the same as for Theorem~\ref{thm:notK}, with the volume form replaced by the positive form $\Theta$ obtained by pairing $\omega$ with the K\"ahler form $\omega_K$. Put $\Theta=\omega_K\wedge\omega^{n-1}$ in the balanced and Gauduchon cases and $\Theta=\omega_K^{n-1}\wedge\omega$ in the SKT case. It is a positive $(n,n)$-form on $Y_q$ with $\int\Theta<\infty$ by hypothesis. Write $\Theta=\theta\,dV_\omega$ with $\theta>0$.

\medskip\noindent{\it Step 0 (pointwise bound).} At a point, choose an $\omega$-orthonormal basis of $(1,0)$-covectors diagonalising $\omega_K$, and let $\mu_1,\dots,\mu_n>0$ be the eigenvalues of $\omega_K$ with respect to $\omega$. Then, up to dimensional constants,
\begin{eqnarray*}
\omega_K\wedge\omega^{n-1}=c\Big(\sum_i\mu_i\Big)dV_\omega,&&\omega_K^{n-1}\wedge\omega=c\,e_{n-1}(\mu)\,dV_\omega,
\end{eqnarray*}
so $\theta$ is a positive multiple of $\sum_i\mu_i$ (balanced, Gauduchon), respectively of the $(n-1)$-st elementary symmetric function $e_{n-1}(\mu)$ (SKT). On the other hand the $\omega$-norm of $\omega_K$ is $(\sum_i\mu_i^2)^{1/2}\leq\sum_i\mu_i$, and that of $\omega_K^{n-1}$ is at most a constant times $e_{n-1}(\mu)$, since its coefficients are the non-negative numbers $\prod_{i\in I}\mu_i$, $|I|=n-1$. Hence these norms are bounded by $c\,\theta$.

\medskip\noindent{\it Step 1: invariant bounded primitives.} Let $\Gamma=\pi_1(Y_q)\simeq\Z^{q-1}$ [Hat75], with F\o lner sets $S_N$ as in Theorem~\ref{thm:notK}. We average the primitive itself, not $\tilde\omega_K\wedge\tilde\gamma$. Averaging over $S_N$ keeps the bound $M$ (deck transformations are isometries), and, exactly as in Step~2 of Theorem~\ref{thm:notK}, a weak-$*$ limit is bounded and $\Gamma$-invariant and descends to $Y_q$, with the same equation in the sense of currents.
\begin{itemize}
\item {\it Balanced:} $\tilde\omega^{n-1}=d\tilde\gamma$ gives a bounded $\gamma$ on $Y_q$ with $d\gamma=\omega^{n-1}$.
\item {\it Gauduchon:} $\tilde\omega^{n-1}=\partial\tilde a'+\bar\partial\tilde b'$, with $\tilde a',\tilde b'$ bounded of bidegrees $(n-2,n-1)$, $(n-1,n-2)$, gives bounded $a',b'$ on $Y_q$ with $\omega^{n-1}=\partial a'+\bar\partial b'$.
\item {\it SKT:} $\tilde\omega=\partial\tilde\alpha'+\bar\partial\tilde\beta'$, with $\tilde\alpha',\tilde\beta'$ bounded of bidegrees $(0,1)$, $(1,0)$, gives bounded $\alpha',\beta'$ on $Y_q$ with $\omega=\partial\alpha'+\bar\partial\beta'$.
\end{itemize}

\medskip\noindent{\it Step 2: a primitive of $\Theta$.} The form $\omega_K$ is closed. In the balanced case, $\Theta=\omega_K\wedge d\gamma=d(\omega_K\wedge\gamma)$. In the Gauduchon case, $\Theta=\partial(\omega_K\wedge a')+\bar\partial(\omega_K\wedge b')=d(\omega_K\wedge(a'+b'))$, because $\omega_K\wedge a'$ has type $(n-1,n)$ and $\omega_K\wedge b'$ type $(n,n-1)$, so the missing derivatives vanish for degree reasons. In the SKT case, in the same way, $\Theta=\omega_K^{n-1}\wedge(\partial\alpha'+\bar\partial\beta')=d\big(\omega_K^{n-1}\wedge(\alpha'+\beta')\big)$. In all cases $\Theta=d\Omega$ as currents, with $|\Omega|\leq c\,M\,\theta$ by Step~0.

\medskip\noindent{\it Step 3: conclusion.} Let $\chi_R=\varphi(d_\omega(x_0,\cdot)/R)$ be the cut-off of Theorem~\ref{thm:notK}(B), supported in $B(x_0,2R)$ and equal to $1$ on $B(x_0,R)$, with $|d\chi_R|\leq1/R$; it has compact support because $\omega$ is complete. Then
\begin{eqnarray*}
\int_{B(x_0,R)}\Theta\ \leq\ \int\chi_R\,\Theta\ =\ -\int d\chi_R\wedge\Omega\ \leq\ \frac{c'M}R\int_{Y_q}\theta\,dV_\omega\ =\ \frac{c'M}R\int_{Y_q}\Theta\ \xrightarrow[R\to\infty]{}\ 0,
\end{eqnarray*}
where we used $|\Omega|\leq cM\theta$ and the finiteness of $\int\Theta$. The left-hand side increases to $\int_{Y_q}\Theta>0$ as $R\to\infty$. This is absurd.
\end{proof}

\begin{Question}\label{q:kahler}
Let $q\geq2n+1$, so that $Y_q$ is Kobayashi hyperbolic. By Theorems~\ref{thm:notK} and~\ref{thm:nonK}, there is no K\"ahler, balanced, Gauduchon or SKT hyperbolic metric on $Y_q$ among the K\"ahler metrics that are complete of finite volume (or restrictions from $\mathbb P^n$), and among the complete finite volume Hermitian metrics for which the pairing integrals with a K\"ahler form are finite. Does $Y_q$ carry a Hermitian metric of full bounded geometry that is SKT, Gauduchon or balanced hyperbolic, necessarily not comparable in this sense with any K\"ahler form? The same question can be asked for $n\geq3$ and $n+2\leq q\leq2n$, where $Y_q$ is $(n-1)$-Brody hyperbolic but not Brody hyperbolic.
\end{Question}

\section{Infinite-dimensional analogues}\label{sec:inf}

In this section $E$ is an infinite-dimensional complex Banach space (for instance $E=\ell^2$) and $\mathbb P(E)=(E\setminus\{0\})/\C^*$ is its projective space, a complex Banach manifold. For $\ell\in E^\star\setminus\{0\}$ put $H_\ell=\{[z]:\ell(z)=0\}$, a closed hyperplane, and for a family $\Lambda\subset E^\star\setminus\{0\}$ put $X_\Lambda=\mathbb P(E)\setminus\bigcup_{\ell\in\Lambda}H_\ell$. Two features of the finite-dimensional theory disappear. First, $\mathbb P(E)$ is never compact, so Brody's reparametrisation lemma is not available. Second, divisorial hyperbolicity needs a finite dimension $n$ (the exponent $n-1$). We therefore use $p$-Brody hyperbolicity (Section~\ref{sec:prelim}), which involves only the complex structure and makes sense in any dimension: a map $\C^p\to X$ is non-degenerate at $x$ if $df_x$ is injective. We also use the Kobayashi pseudo-distance, defined for an arbitrary subset $X\subset\mathbb P(E)$ by
\begin{eqnarray*}
k_X(x,y) & = & \inf\sum_{i=1}^m\rho(\zeta_i,\zeta_i'),
\end{eqnarray*}
over all chains of holomorphic maps $f_i:\mathbb D\to\mathbb P(E)$ with $f_i(\mathbb D)\subset X$, $f_1(\zeta_1)=x$, $f_i(\zeta_i')=f_{i+1}(\zeta_{i+1})$, $f_m(\zeta_m')=y$ (the infimum of the empty set being $+\infty$). For open $X$ this is the Kobayashi pseudo-distance of the Banach manifold $X$ (see [FV80]). We say that $X$ is Kobayashi hyperbolic if $k_X(x,y)>0$ for $x\neq y$. Then $X$ is Brody hyperbolic: if $f:\C\to X$ is holomorphic, then for $z,z'\in\C$ and $R>0$ the disc map $\zeta\mapsto f(R\zeta)$ is a one-element chain, so $k_X(f(z),f(z'))\leq\rho(z/R,z'/R)\to0$ as $R\to\infty$, and $f(z)=f(z')$.

\begin{Lem}\label{lem:infdecrease}
Let $X\subset\mathbb P(E)$, let $V\supset X$ be open and $g:V\to\C\setminus\{a,b\}$ holomorphic ($a\neq b$). Then $\rho_{a,b}(g(x),g(y))\leq k_X(x,y)$ for $x,y\in X$, where $\rho_{a,b}$ is the Kobayashi distance of $\C\setminus\{a,b\}$, which is a genuine distance.
\end{Lem}

\begin{proof}
If $f_1,\dots,f_m$ is a chain from $x$ to $y$ with images in $X$, then $g\circ f_i:\mathbb D\to\C\setminus\{a,b\}$ is holomorphic, hence does not increase the Poincar\'e/Kobayashi distance: $\rho_{a,b}(g(f_i(\zeta_i)),g(f_i(\zeta_i')))\leq\rho(\zeta_i,\zeta_i')$. Adding along the chain and using the triangle inequality gives $\rho_{a,b}(g(x),g(y))\leq\sum_i\rho(\zeta_i,\zeta_i')$; take the infimum over chains. That $\rho_{a,b}$ is a distance is Picard's theorem: the universal cover of $\C\setminus\{a,b\}$ is the disc, so $\C\setminus\{a,b\}$ is Kobayashi hyperbolic.
\end{proof}

\begin{The}\label{thm:infA}
Let $p\geq1$.
\begin{enumerate}[label=(\alph*)]
\item Let $\Lambda\subset E^\star\setminus\{0\}$ be countable and suppose that $K=\bigcap_{\ell\in\Lambda}\ker\ell$ has dimension $\geq p$. Then there is a non-degenerate holomorphic map $\C^p\to X_\Lambda$; in particular $X_\Lambda$ is not $p$-Brody hyperbolic. This applies to every finite $\Lambda$ and every $p$, since $K$ then has finite codimension.
\item The same holds for the complement of a finite union of {\it cylindrical} hypersurfaces $\{Q_i(\ell_1,\dots,\ell_N)=0\}$, with $\ell_k\in E^\star$ and $Q_i$ non-zero homogeneous polynomials of degree $\geq1$.
\end{enumerate}
\end{The}

So, in contrast with $\mathbb P^n$, where finitely many hyperplanes (at least $n+2$, resp.\ $2n+1$) already make the complement $(n-1)$-Brody, resp.\ Brody hyperbolic (Theorem~\ref{thm:A}), in infinite dimension no finite family does, and a countable family can only work if $\bigcap\ker\ell=\{0\}$.

\begin{proof}
(a) {\it Step 1.} Choose linearly independent $p_1,\dots,p_p\in K$.

\smallskip\noindent{\it Step 2 (Baire).} Each $\ker\ell$, $\ell\in\Lambda$, is a proper closed subspace of $E$, hence nowhere dense. By Baire's theorem the countable union $\bigcup_{\ell\in\Lambda}\ker\ell$ has empty interior, so there is $q\in E$ with $\ell(q)\neq0$ for all $\ell\in\Lambda$. (For finite $\Lambda$ no Baire theorem is needed: a finite union of proper subspaces is not $E$.)

\smallskip\noindent{\it Step 3 (the map).} Put $F(\zeta)=q+\sum_i\zeta_ip_i$ for $\zeta\in\C^p$ and $f=[F]$. For $\ell\in\Lambda$, $\ell(F(\zeta))=\ell(q)\neq0$, so $F$ takes values in $E\setminus\{0\}$ and $f$ takes values in $X_\Lambda$.

\smallskip\noindent{\it Step 4 (non-degeneracy).} The vectors $q,p_1,\dots,p_p$ are linearly independent: if $q\in\mathrm{span}(p_i)\subset K$ then $\ell(q)=0$, a contradiction. The differential of $f=[F]$ at $\zeta$ sends $v\in\C^p$ to the class of $\sum_iv_ip_i$ in $E/\C F(\zeta)$. It vanishes only if $\sum_iv_ip_i=c\,(q+\sum_i\zeta_ip_i)$ for some $c$; the independence of $q,p_1,\dots,p_p$ forces $c=0$ and then $v=0$. So $df_\zeta$ is injective for every $\zeta$.

(b) We may take $\ell_1,\dots,\ell_N$ linearly independent, so $\ell=(\ell_1,\dots,\ell_N):E\to\C^N$ is surjective and $P_i=Q_i\circ\ell$ is a non-zero polynomial function on $E$. The set $\{P_i=0\}$ is the preimage of a proper algebraic hypersurface by a surjective linear map, hence closed and nowhere dense; a finite union of such sets is nowhere dense, so there is $q$ with $P_i(q)\neq0$ for all $i$. Choose independent $p_1,\dots,p_p\in\bigcap_k\ker\ell_k$ (possible since this space has finite codimension). Put $F(\zeta)=q+\sum_j\zeta_jp_j$. Since $\ell_k(F(\zeta))=\ell_k(q)$, we get $P_i(F(\zeta))=P_i(q)\neq0$ for all $\zeta$ and $i$; in particular $F(\zeta)\neq0$ (as $P_i(0)=0$), and $f=[F]$ takes values in the complement of the hypersurfaces. Moreover $q\notin\mathrm{span}(p_1,\dots,p_p)$: otherwise $\ell_k(q)=0$ for all $k$, so $P_i(q)=Q_i(0)=0$, a contradiction. Hence $q,p_1,\dots,p_p$ are independent and, exactly as in Step~4 of (a), $df_\zeta$ is injective for every $\zeta$.
\end{proof}

\begin{The}\label{thm:infB}
Let $a\neq b$ be non-zero complex numbers and
\begin{eqnarray*}
U_{a,b} & = & \{w=(w_j)_{j\geq1}\in\ell^2:\ w_j\notin\{a,b\}\ \text{for all }j\}.
\end{eqnarray*}
\begin{enumerate}[label=(\arabic*)]
\item $U_{a,b}$ is open and non-empty in $\ell^2$; in the affine chart $\{z_0\neq0\}$ of $\mathbb P(\C\oplus\ell^2)$ it is the complement of the countable union of hyperplanes $\{z_0=0\}$, $\{z_j=az_0\}$, $\{z_j=bz_0\}$ ($j\geq1$).
\item $U_{a,b}$ is Kobayashi hyperbolic: $k_{U_{a,b}}(w,w')\geq\sup_j\rho_{a,b}(w_j,w_j')$.
\item $U_{a,b}$ is Brody hyperbolic, and $p$-Brody hyperbolic for every $p\geq1$.
\end{enumerate}
\end{The}

For $E$ truncated to $n$ coordinates this is the classical example $(\C\setminus\{a,b\})^n=\mathbb P^n\setminus(2n+1\text{ hyperplanes})$, which is Kobayashi hyperbolic but whose hyperplanes are not in general position.

\begin{proof}
(1) {\it Openness.} Suppose $w^{(n)}\to w$ in $\ell^2$ with $w^{(n)}_{j_n}=a$ (or $=b$). Then $|w_{j_n}-a|\leq\|w-w^{(n)}\|\to0$. If $(j_n)$ has a bounded subsequence, a constant value $j$ is taken infinitely often and $w_j=a$. Otherwise $j_n\to\infty$ and $w_{j_n}\to0$ (as $w\in\ell^2$), so $a=0$, a contradiction. Hence the union of the hyperplanes $\{w_j=a\}$, $\{w_j=b\}$ is closed in $\ell^2$ and $U_{a,b}$ is open. It is non-empty: it contains the ball of radius $\min(|a|,|b|)$ about $0$. The chart $\{z_0\neq0\}$ of $\mathbb P(\C\oplus\ell^2)$ is identified with $\ell^2$ by $w_j=z_j/z_0$, and $\{w_j=a\}$ corresponds to $\{z_j=az_0\}$.

(2) For each $j$ the coordinate $w\mapsto w_j$ is a bounded linear functional, hence a holomorphic map $U_{a,b}\to\C\setminus\{a,b\}$. By Lemma~\ref{lem:infdecrease}, $k_U(w,w')\geq\sup_j\rho_{a,b}(w_j,w_j')$, which is positive if $w\neq w'$, since some coordinate differs.

(3) Brody hyperbolicity follows from (2) as explained above (or from Picard's theorem applied to each coordinate $w_j\circ f$). If $g:\C^p\to U_{a,b}$ were non-degenerate at $x$, then for any $v\neq0$ the entire curve $t\mapsto g(x+tv)$ would have non-zero derivative $dg_x(v)$ at $0$, hence be non-constant. So $U_{a,b}$ is $p$-Brody hyperbolic for all $p$.
\end{proof}

\begin{Rem}
(i) The assumption $a,b\neq0$ is essential for openness: for $a=0$ the union of the hyperplanes $\{w_j=0\}$ is dense in $\ell^2$ and the complement is not open. (ii) The proof works with $a_j,b_j$ depending on $j$, provided $a_j\neq b_j$, the sequences are bounded and $\inf_j\min(|a_j|,|b_j|)>0$, and for $E=\ell^p$ ($p<\infty$) or $c_0$; it fails for $\ell^\infty$. (iii) The family of hyperplanes in Theorem~\ref{thm:infB} is total, in accordance with Theorem~\ref{thm:infA}(a).
\end{Rem}

\subsection{Gromov-type notions on Hilbert manifolds}\label{subsec:gromovinf}

The notions of Section~\ref{sec:other} (K\"ahler, SKT, balanced and Gauduchon hyperbolicity) and the divisorial hyperbolicity of Section~\ref{sec:prelim} were introduced for manifolds of finite dimension $n$, and two features of the definitions use it: the exponent $n-1$ (balanced and Gauduchon metrics are defined through $\omega^{n-1}$, divisors have dimension $n-1$), and the volume form $\omega^n$ (used in the proof of Theorem~\ref{thm:notK}). We now state the analogues in infinite dimension, keeping the dimension $p$ of the relevant objects as a free parameter, and compare them with the finite-dimensional notions.

\medskip\noindent{\bf Norms of forms.} Let $X$ be a complex Hilbert manifold (modelled on a complex Hilbert space, for instance $\ell^2$), with a Hermitian metric $h$ and fundamental form $\omega$. A Hermitian metric requires an inner product on the tangent spaces, which is why we work with Hilbert and not with Banach manifolds here. For a complex-valued $k$-form $\alpha$ (a continuous alternating real $k$-linear form on each tangent space) put
\begin{eqnarray*}
|\alpha|_x & = & \sup\{|\alpha_x(v_1,\dots,v_k)|:\ |v_i|_h\leq1\},
\end{eqnarray*}
and call $\alpha$ {\it bounded} if $\sup_x|\alpha|_x<\infty$. (In finite dimension all reasonable norms on forms are equivalent, with constants depending only on $n$; in infinite dimension we fix this operator norm.) One has $|\alpha\wedge\beta|\leq C_{k,l}|\alpha||\beta|$, and $|\omega^p|\leq C_p$ for every $p$. Let $\tilde X$ be the universal cover of $X$ and $\tilde\omega$ the lift of $\omega$; deck transformations are isometries, so bounded forms on $\tilde X$ make sense and are preserved by them.

\begin{Lem}\label{lem:infbideg}
If $\alpha$ is a bounded $k$-form on $\tilde X$, its components $\alpha^{r,s}$, $r+s=k$, are bounded: $|\alpha^{r,s}|\leq|\alpha|$.
\end{Lem}

\begin{proof}
Let $R_\theta$ be multiplication by $e^{i\theta}$ in the tangent spaces; it is a $h$-isometry. Then $R_\theta^\star\alpha^{r,s}=e^{i(r-s)\theta}\alpha^{r,s}$ (a $(r,s)$-form is multilinear of weight $r$ in the $\C$-linear and $s$ in the $\C$-antilinear arguments), and, since $r+s=k$ is fixed, $r-s$ determines $(r,s)$. So $\alpha^{r,s}=\frac1{2\pi}\int_0^{2\pi}e^{-i(r-s)\theta}R_\theta^\star\alpha\,d\theta$ (the other components integrate to zero), and the operator norm of the integrand is $\leq|\alpha|$ because $R_\theta$ is an isometry.
\end{proof}

\begin{Def}\label{def:infhyp}
Let $(X,\omega)$ be a Hermitian Hilbert manifold and $p\geq1$.
\begin{enumerate}[label=(\arabic*)]
\item $\omega$ is {\bf K\"ahler hyperbolic} if $d\omega=0$ and $\tilde\omega=d\tilde\eta$ with $\tilde\eta$ bounded.
\item $\omega$ is {\bf $p$-balanced hyperbolic} if $d\omega^p=0$ and $\tilde\omega^p=d\tilde\gamma$ with $\tilde\gamma$ bounded.
\item $\omega$ is {\bf SKT hyperbolic} if $\partial\bar\partial\omega=0$ and $\tilde\omega=\partial\tilde\alpha+\bar\partial\tilde\beta$ with $\tilde\alpha,\tilde\beta$ bounded.
\item $\omega$ is {\bf $p$-Gauduchon hyperbolic} if $\partial\bar\partial\omega^p=0$ and $\tilde\omega^p=\partial\tilde a+\bar\partial\tilde b$ with $\tilde a,\tilde b$ bounded.
\end{enumerate}
\end{Def}

Thus K\"ahler hyperbolicity is $1$-balanced hyperbolicity and SKT hyperbolicity is $1$-Gauduchon hyperbolicity. In finite dimension $n$, the notions of Section~\ref{sec:other} are the cases $p=1$ (K\"ahler, SKT) and $p=n-1$ (balanced, Gauduchon); in infinite dimension there is no top degree, so the whole family $p\geq1$ is kept. The definitions are the same as in finite dimension, except that [Mar26b] works with metrics of bounded geometry and we do not impose any such condition here.

\begin{Lem}\label{lem:infhier}
K\"ahler hyperbolic $\Rightarrow$ $p$-balanced hyperbolic for every $p\geq1$ $\Rightarrow$ $p$-Gauduchon hyperbolic. In particular K\"ahler hyperbolic implies SKT hyperbolic.
\end{Lem}

\begin{proof}
If $d\omega=0$ and $\tilde\omega=d\tilde\eta$, then $d\omega^p=0$ and $\tilde\omega^p=d(\tilde\eta\wedge\tilde\omega^{p-1})$, which is a bounded primitive. If $d\omega^p=0$ and $\tilde\omega^p=d\tilde\gamma$, then $\partial\omega^p=\bar\partial\omega^p=0$, so $\partial\bar\partial\omega^p=0$; and comparing types, $\tilde\omega^p=\partial\tilde\gamma^{p-1,p}+\bar\partial\tilde\gamma^{p,p-1}$ with bounded components by Lemma~\ref{lem:infbideg}.
\end{proof}

\noindent{\bf Divisorial hyperbolicity.} Definition~\ref{def:pdiv} only involves the source $\C^p$ and the form $f^\star\omega^p/p!$, not the dimension of the target, so it makes sense verbatim for a map $f:\C^p\to X$ into a Hermitian Hilbert manifold. We use the notions of subexponential growth and of $p$-divisorial hyperbolicity defined there. If $\dim X=n<\infty$, divisorial hyperbolicity is $(n-1)$-divisorial hyperbolicity.

\begin{Prop}\label{prop:infdiv}
Let $(X,\omega)$ be a Hermitian Hilbert manifold and $p\geq1$.
\begin{enumerate}[label=(\arabic*)]
\item If $X$ is $p$-Brody hyperbolic, then it is $p$-divisorially hyperbolic for every Hermitian metric.
\item If $\omega$ is $p$-Gauduchon hyperbolic, in particular if it is $p$-balanced hyperbolic, or K\"ahler hyperbolic, then $(X,\omega)$ is $p$-divisorially hyperbolic.
\end{enumerate}
\end{Prop}

\begin{proof}
(1) is as in Section~\ref{sec:prelim}: if there is no non-degenerate map $\C^p\to X$, there is none of subexponential growth.

(2) By Lemma~\ref{lem:infhier} it suffices to treat $p$-Gauduchon hyperbolic metrics. Suppose that $\tilde\omega^p=\partial\tilde a+\bar\partial\tilde b$ with $\tilde a,\tilde b$ bounded, and that $f:\C^p\to X$ is non-degenerate with subexponential growth; we derive a contradiction. As $\C^p$ is simply connected, $f$ lifts to $\tilde X$, with the same pull-back $g=f^\star\omega$; we assume that $f$ takes values in $\tilde X$. Put $\omega_p=\omega^p/p!$, and $V$, $F$, $\tau$, $S_t$, $d\sigma$ as in Definition~\ref{def:growth} (with $n-1$ replaced by $p$).

\smallskip\noindent{\it Step 1 (a bounded real primitive on $\C^p$).} We construct a bounded real $(2p-1)$-form $\gamma$ on $\tilde X$ with $f^\star\tilde\omega^p=d(f^\star\gamma)$.
\begin{enumerate}[label=(\alph*), itemsep=1pt]
\item {\it Types.} $\tilde\omega^p$ has type $(p,p)$, so $\tilde\omega^p=\partial a'+\bar\partial b'$ with $a'=\tilde a^{p-1,p}$, $b'=\tilde b^{p,p-1}$, bounded by Lemma~\ref{lem:infbideg}.
\item {\it Reality.} $\tilde\omega^p$ is real, so also $\tilde\omega^p=\bar\partial\bar a'+\partial\bar b'$ (conjugation preserves the operator norm). Averaging,
\begin{eqnarray*}
\tilde\omega^p & = & \partial c+\bar\partial\bar c,\qquad c=\tfrac12(a'+\bar b'),
\end{eqnarray*}
with $c$ of type $(p-1,p)$ and bounded.
\item {\it Pull-back.} $f$ preserves types and commutes with $\partial,\bar\partial$. On $\C^p$ there are no forms of type $(p-1,p+1)$ or $(p+1,p-1)$, so $\bar\partial f^\star c=0$ and $\partial f^\star\bar c=0$. Hence $\partial f^\star c=d(f^\star c)$ and $\bar\partial f^\star\bar c=d(f^\star\bar c)$.
\item {\it Conclusion.} $f^\star\tilde\omega^p=d(f^\star\gamma)$ with $\gamma=c+\bar c$, bounded and real.
\end{enumerate}
Only this is used below; the condition $\partial\bar\partial\omega^p=0$ is not needed.

\smallskip\noindent{\it Step 2 (Stokes).} By Step~1 and Stokes' theorem on the ball $B_t\subset\C^p$,
\begin{eqnarray*}
V(t) & = & \int_{B_t}f^\star\omega_p\;=\;\frac1{p!}\int_{S_t}f^\star\gamma .
\end{eqnarray*}
If $e_1,\dots,e_{2p-1}$ is a $g$-orthonormal frame of $TS_t$, then $|df(e_i)|_\omega=|e_i|_g=1$, so $|f^\star\gamma(e_1,\dots,e_{2p-1})|\leq|\gamma|\leq C_0$ (this is where the operator norm is used). Hence $V(t)\leq C\,A(t)$, with $C=C_0/p!$ and $A(t)$ the $g$-area of $S_t$.

\smallskip\noindent{\it Step 3 (Cauchy--Schwarz and condition (i)).} Writing $1=\|d\tau\|_g^{1/2}\|d\tau\|_g^{-1/2}$,
\begin{eqnarray*}
A(t)^2 & \leq & \int_{S_t}\|d\tau\|_g\,d\sigma\cdot\int_{S_t}\frac{d\sigma}{\|d\tau\|_g}.
\end{eqnarray*}
By Step~2, $A(t)\geq V(t)/C$, and by condition (i), $\int_{S_t}\|d\tau\|_g\,d\sigma\leq C_1tV(t)$ for $t>r_0$. So
\begin{eqnarray*}
\int_{S_t}\frac{d\sigma}{\|d\tau\|_g} & \geq & \frac{V(t)}{C^2C_1\,t}\qquad(t>r_0).
\end{eqnarray*}

\smallskip\noindent{\it Step 4 (coarea).} By the coarea formula for $\tau=|z|^2$ (so that $ds=2t\,dt$), $V(r)=\int_0^r\big(\int_{S_t}\frac{d\sigma}{\|d\tau\|_g}\big)2t\,dt\geq c_0G(r)$ for $r>r_0$, with $c_0=2/(C^2C_1)$ and $G(r)=\int_{r_0}^rV(t)\,dt$.

\smallskip\noindent{\it Step 5 (exponential growth and contradiction).} Then $G'=V\geq c_0G$, so $(e^{-c_0r}G)'\geq0$. Since $f$ is non-degenerate at some point, $V(t)>0$ for $t$ large, hence $G(r_1)>0$ for some $r_1>r_0$ and $G(r)\geq G(r_1)e^{c_0(r-r_1)}$ for $r\geq r_1$. As $F(b)\geq G(b)$, we get $F(b)\geq c\,e^{c_0b}$ with $c>0$. Taking $C=1/c_0$ in (\ref{eq:ii}), $\frac bC-\log F(b)\leq-\log c$ for large $b$, so the $\limsup$ is not $+\infty$: this contradicts condition (ii).
\end{proof}

\begin{Rem}
(a) The key point is Step~1: on the source $\C^p$ of the maps considered, the $\partial\bar\partial$-type primitive of Gauduchon hyperbolicity becomes a genuine $d$-primitive, because the obstruction terms have bidegree $(p-1,p+1)$ or $(p+1,p-1)$ and vanish for dimension reasons. This is why $p$-divisorial hyperbolicity is the natural notion attached to both $p$-balanced and $p$-Gauduchon hyperbolicity. (b) If $\dim X=n<\infty$ and $p=n-1$, we recover in this way that Gauduchon hyperbolic manifolds are divisorially hyperbolic (the implication recalled in Section~\ref{sec:prelim} from [Mar24]); the argument above is written to make no use of the dimension of $X$.
\end{Rem}

\noindent{\bf Dictionary.} The following table summarises the correspondence with the finite-dimensional notions ($\dim X=n$).
\begin{center}
\footnotesize
\begin{tabular}{|p{0.30\linewidth}|p{0.30\linewidth}|p{0.30\linewidth}|}
\hline
& finite dimension $n$ & infinite dimension\\
\hline
$p$-Brody hyperbolic & $(n-1)$-Brody & $p$-Brody, $p\geq1$\\
\hline
divisorial & $(n-1)$-divisorial & $p$-divisorial, $p\geq1$\\
\hline
K\"ahler hyperbolic & $d\omega=0$, $\tilde\omega=d\tilde\eta$ & same ($1$-balanced)\\
\hline
SKT hyperbolic & $\partial\bar\partial\omega=0$, $\tilde\omega=\partial\tilde\alpha+\bar\partial\tilde\beta$ & same ($1$-Gauduchon)\\
\hline
balanced hyperbolic & $(n-1)$-balanced, via $\omega^{n-1}$ & $p$-balanced, $p\geq1$\\
\hline
Gauduchon hyperbolic & $(n-1)$-Gauduchon & $p$-Gauduchon, $p\geq1$\\
\hline
obstruction for $Y_q\subset\mathbb P^n$ & amenable $\pi_1$ and volume $\omega^n$ (Theorem~\ref{thm:notK}) & no volume form; compact submanifolds (Proposition~\ref{prop:infC})\\
\hline
\end{tabular}
\end{center}

\begin{Prop}\label{prop:infC}
Let $X$ be a simply connected complex Hilbert manifold, $\omega$ any Hermitian metric on $X$, and suppose that $X$ contains a compact complex submanifold $M$ of dimension $p$. Then there are no complex forms $a,b$ on $X$, bounded or not, with $\omega^p=\partial a+\bar\partial b$. In particular $\omega$ is not $p$-Gauduchon hyperbolic, nor $p$-balanced hyperbolic; for $p=1$ it is neither SKT hyperbolic nor K\"ahler hyperbolic. This applies to $X=\mathbb P(\ell^2)$, which is simply connected and contains $\mathbb P^p$ for every $p\geq1$: $\mathbb P(\ell^2)$ carries no $p$-Gauduchon hyperbolic metric for any $p\geq1$, hence no K\"ahler, SKT or $p$-balanced hyperbolic metric.
\end{Prop}

\begin{proof}
Suppose $\omega^p=\partial a+\bar\partial b$, and let $\iota:M\to X$ be the inclusion.

\smallskip\noindent{\it Step 1 (types).} $\omega^p=\partial a'+\bar\partial b'$ with $a'=a^{p-1,p}$ and $b'=b^{p,p-1}$.

\smallskip\noindent{\it Step 2 (pull-back to $M$).} The map $\iota$ is holomorphic, so $\iota^\star$ commutes with $\partial,\bar\partial$. On the $p$-dimensional manifold $M$, $\bar\partial\iota^\star a'$ has type $(p-1,p+1)$ and $\partial\iota^\star b'$ has type $(p+1,p-1)$: both vanish. Hence $\iota^\star\omega^p=d(\iota^\star a'+\iota^\star b')$.

\smallskip\noindent{\it Step 3 (Stokes).} $\int_M\omega^p=0$ since $M$ is compact without boundary. But $\omega^p|_M=p!\,dV_{\omega|_M}$, so $\int_M\omega^p>0$: a contradiction.

\smallskip\noindent{\it The supplements.}
\begin{itemize}
\item If $\omega$ is $p$-Gauduchon hyperbolic, then $\omega^p=\partial a+\bar\partial b$ on $\tilde X=X$. $p$-balanced hyperbolic implies $p$-Gauduchon hyperbolic (Lemma~\ref{lem:infhier}); the case $p=1$ is Definition~\ref{def:infhyp}.
\item $\pi_1(\mathbb P(\ell^2))=0$: use the exact sequence of $\C^*\to\ell^2\setminus\{0\}\to\mathbb P(\ell^2)$, and the simple connectedness of $\ell^2\setminus\{0\}$ (a Hilbert space of real dimension $\geq3$ minus a point).
\item Every $(p+1)$-dimensional complex subspace of $\ell^2$ gives a projective subspace $\mathbb P^p\subset\mathbb P(\ell^2)$.
\end{itemize}
\end{proof}

\begin{Rem}
(a) The proof tests the primitive on a compact submanifold and uses no boundedness, completeness or volume. In particular, in infinite dimension the obstruction of Theorem~\ref{thm:notK} has no counterpart (there is no volume form $\omega^n$), and it is replaced by this one, which concerns compact subvarieties. Conversely, the Proposition says nothing about $Y_q$ or $U_{a,b}$, which contain no compact complex submanifold of positive dimension.

(b) Open subsets of $\mathbb P(\ell^2)$ without compact subvarieties can therefore have a chance. In finite dimension, $(\C\setminus\{a,b\})^n=\mathbb P^n\setminus(2n+1\text{ hyperplanes})$ with the product of the Poincar\'e metrics is complete, of finite volume and K\"ahler hyperbolic: on the universal cover $\mathbb D^n$ the form is $d(\sum_j\eta_j)$ with $\eta_j$ bounded. This does not contradict Theorem~\ref{thm:notK}, which concerns hyperplanes in general position, whose complement has abelian fundamental group (Hattori), whereas here $\pi_1$ is a product of $n$ free groups of rank $2$, which is not amenable. Its infinite-dimensional analogue is $U_{a,b}$, which is Kobayashi hyperbolic (Theorem~\ref{thm:infB}); whether it carries a hyperbolic structure in the sense of Definition~\ref{def:infhyp} is the question below.

(c) In finite dimension, Gromov's theorem says that a compact K\"ahler hyperbolic manifold is Kobayashi hyperbolic [Gro91]. We do not know any analogue in infinite dimension, where compactness is lost; the relations between Definition~\ref{def:infhyp} and Kobayashi or Brody hyperbolicity of $X$ are open.
\end{Rem}

\begin{Question}
Does $U_{a,b}\subset\ell^2$ carry a complete Hermitian metric which is K\"ahler hyperbolic, SKT hyperbolic, or $p$-balanced or $p$-Gauduchon hyperbolic for some $p$ (Definition~\ref{def:infhyp}), and which then is $p$-divisorially hyperbolic (Proposition~\ref{prop:infdiv})? By Lemma~\ref{lem:infhier} K\"ahler hyperbolicity is the strongest of these. For the product of the Poincar\'e metrics, the naive primitive $\sum_j\eta_j$ has infinite norm as a covector on $\ell^2$, because each $\eta_j$ has norm $\simeq1$.
\end{Question}

\begin{Question}
Is there a characterisation, in $\mathbb P(E)$, of the countable families $\Lambda$ with Brody hyperbolic complement, in the spirit of the finite-dimensional criterion of Green, Ru and Zaidenberg? By Theorem~\ref{thm:infA}(a) totality of $\Lambda$ is necessary. A natural sufficient condition is that $\Lambda$ be total and ``triangle-connected'': any two forms of $\Lambda$ are joined by a chain in which consecutive forms $\ell,\ell'$ are adjacent, i.e.\ some $\ell''=\alpha\ell+\beta\ell'\in\Lambda$ is proportional to neither. For adjacent $\ell,\ell'$ the ratio $\beta\ell'/(\alpha\ell)$ takes values in $\C\setminus\{0,-1\}$ on $X_\Lambda$, so by Lemma~\ref{lem:infdecrease} $k_{X_\Lambda}(x,y)=0$ forces $\ell'(\tilde x)/\ell(\tilde x)=\ell'(\tilde y)/\ell(\tilde y)$ for lifts $\tilde x,\tilde y$; along a chain, after normalising one form, this gives $\ell(\tilde x)=\ell(\tilde y)$ for all $\ell\in\Lambda$, hence $x=y$ by totality. This is the case of the family of Theorem~\ref{thm:infB}; whether one can do better is the question.
\end{Question}

\appendix
\section{Maps into the complement of $n+2$ hyperplanes}\label{sec:app}

For completeness, we reprove Green's bound for $q=n+2$, through a structure theorem based on Borel's lemma.

\begin{Lem}[Normal form]\label{lem:normal}
Let $H_0,\dots,H_{n+1}\subset\mathbb P^n$ be in general position. After a projective change of coordinates, $H_i=\{x_i=0\}$ for $0\leq i\leq n$ and $H_{n+1}=\{x_0+\dots+x_n=0\}$. Moreover, any permutation of the $n+2$ hyperplanes is induced by a projective transformation.
\end{Lem}

\begin{proof}
\noindent{\it Step 1 (coordinates).} The forms $\ell_0,\dots,\ell_n$ are linearly independent (general position), so they form a basis of the dual space, and $\ell_{n+1}=\sum_{i=0}^na_i\ell_i$ for some $a_i\in\C$.

\smallskip\noindent{\it Step 2 (all $a_i\neq0$).} If some $a_i$ were zero, then $\ell_{n+1}$ and the $\ell_j$, $j\neq i$, would be $n+1$ linearly dependent forms ($\ell_{n+1}$ would lie in the span of the $n$ forms $\ell_j$, $j\neq i$), contradicting general position.

\smallskip\noindent{\it Step 3 (normal form).} Put $x_i=a_i\ell_i$ for $0\leq i\leq n$; these are coordinates, and $H_i=\{x_i=0\}$. Then $\ell_{n+1}=\sum_ix_i$, so $H_{n+1}=\{x_0+\dots+x_n=0\}$. Put $x_{n+1}:=-(x_0+\dots+x_n)$, so that the configuration is the vanishing of the $n+2$ forms $x_0,\dots,x_{n+1}$, which satisfy $\sum_{i=0}^{n+1}x_i=0$.

\smallskip\noindent{\it Step 4 (permutations).} Let $\sigma$ be a permutation of $\{0,\dots,n+1\}$. Any $n+1$ of the forms $x_0,\dots,x_{n+1}$ are independent: omitting $x_i$ with $i\leq n$ and keeping $x_{n+1}=-\sum_lx_l$, the coefficient of $x_i$ is non-zero. So $y_i=x_{\sigma(i)}$, $0\leq i\leq n$, are new coordinates, and $y_{n+1}:=x_{\sigma(n+1)}=-(y_0+\dots+y_n)$ because the relation $\sum_ix_i=0$ is symmetric in the indices. The linear change of coordinates $x\mapsto y$ therefore maps the configuration to itself with the hyperplanes permuted by $\sigma$.
\end{proof}

In this normal form write $Y_{n+2}=\{[x]:x_i\neq0,\ 0\leq i\leq n+1\}$ with $x_{n+1}=-\sum_{i\leq n}x_i$.

\begin{Lem}[Borel {[Bor97]}]\label{lem:borel}
Let $g_0,\dots,g_k$ ($k\geq1$) be nowhere vanishing entire functions on $\C^m$ with $g_0+\dots+g_k=0$. Then $\{0,\dots,k\}$ is a disjoint union of classes, each with at least two elements, such that $g_i/g_j$ is constant whenever $i,j$ lie in the same class.
\end{Lem}

\begin{proof}
\noindent{\it Step 1 ($m=1$).} This is Borel's classical lemma [Bor97]: the indices split into classes such that $g_i/g_j$ is constant within a class and the sum of the $g_i$ over each class vanishes. A class with a single element is impossible: it would give $g_i=0$ for that $i$, while $g_i$ has no zero.

\smallskip\noindent{\it Step 2 ($m\geq2$, the setting).} Let $h_{ij}=g_i/g_j$, holomorphic on $\C^m$ since $g_j$ has no zero. For $v\neq0$ expand $h_{ij}(tv)=\sum_{r\geq0}h_{ij,r}(v)\,t^r$, where $h_{ij,r}$ is homogeneous of degree $r$. Then $h_{ij}$ is constant on the line $\C v$ if and only if $h_{ij,r}(v)=0$ for all $r\geq1$.

\smallskip\noindent{\it Step 3 (the sets $T_{\mathcal P}$).} For a partition $\mathcal P$ of $\{0,\dots,k\}$ into classes with at least two elements, let
\begin{eqnarray*}
T_{\mathcal P} & = & \{[v]\in\mathbb P^{m-1}:\ h_{ij}\text{ is constant on }\C v\text{ for all }i,j\text{ in a common class}\}.
\end{eqnarray*}
It is an algebraic subset of $\mathbb P^{m-1}$: the common zero set of the polynomials $h_{ij,r}$, $r\geq1$.

\smallskip\noindent{\it Step 4 (covering).}
\begin{itemize}
\item For each $v\neq0$, the functions $t\mapsto g_i(tv)$ are nowhere vanishing with sum $0$. Step~1 gives a partition $\mathcal P$ with $[v]\in T_{\mathcal P}$. So $\bigcup_{\mathcal P}T_{\mathcal P}=\mathbb P^{m-1}$.
\item There are finitely many partitions, so this is a {\it finite} cover by closed algebraic subsets. As $\mathbb P^{m-1}$ is irreducible, $T_{\mathcal P}=\mathbb P^{m-1}$ for some $\mathcal P$.
\item (A finite union suffices here. For the countable union in Lemma~\ref{lem:Cm}, irreducibility is not enough and Fact~\ref{fact:baire} is used.)
\end{itemize}

\smallskip\noindent{\it Step 5 (conclusion).} Since $T_{\mathcal P}=\mathbb P^{m-1}$, each $h_{ij}$ with $i,j$ in a common class is constant on every line through $0$, hence equal to $h_{ij}(0)\neq0$ everywhere. Thus $g_i=h_{ij}(0)\,g_j$ for $i,j$ in a common class, which is the assertion.
\end{proof}

\begin{The}[Structure of the maps into $Y_{n+2}$]\label{thm:struct}
Let $n\geq1$ and $f:\C^m\to Y_{n+2}$ holomorphic. Lift $f$ to $\C^{n+1}\setminus\{0\}$ and put $g_i=x_i\circ f$ for $0\leq i\leq n+1$. Then there is a partition $\{0,\dots,n+1\}=C_1\sqcup\dots\sqcup C_r$ into classes with at least two elements, hence $r\leq\lfloor(n+2)/2\rfloor$, and non-zero constants $c_i$ such that $g_i=c_iu_k$ for $i\in C_k$, where $u_k$ is a nowhere vanishing holomorphic function on $\C^m$. Consequently $f=A\circ[u_1:\dots:u_r]$ with $A:\C^r\to\C^{n+1}$ an injective linear map, so $f(\C^m)$ lies in a linear subspace of dimension $r-1\leq\lfloor n/2\rfloor$, and $\rk df_x\leq\lfloor n/2\rfloor$ for all $x$.
\end{The}

\begin{proof}
\noindent{\it Step 1 (the lift).} Every holomorphic line bundle on $\C^m$ is trivial: from the exponential sequence, $H^1(\C^m,\Oc^*)$ sits between $H^1(\C^m,\Oc)=0$ and $H^2(\C^m,\Z)=0$. So the pull-back of the tautological bundle $\Oc(-1)$ has a nowhere vanishing section, which is a lift $\tilde f:\C^m\to\C^{n+1}\setminus\{0\}$ of $f$. Put $g_i=x_i\circ\tilde f$ for $0\leq i\leq n$ and $g_{n+1}=-\sum_{i\leq n}g_i$.

\smallskip\noindent{\it Step 2 (Borel).} The functions $g_0,\dots,g_{n+1}$ do not vanish, since $f$ omits the hyperplanes, and they sum to zero. Take the partition $\{0,\dots,n+1\}=C_1\sqcup\dots\sqcup C_r$ given by Lemma~\ref{lem:borel}: each class has at least two elements, so $2r\leq n+2$, i.e.\ $r\leq\lfloor(n+2)/2\rfloor$. Fix $j_k\in C_k$ and put $u_k=g_{j_k}$ and $c_i=g_i/g_{j_k}$ for $i\in C_k$; the $c_i$ are non-zero constants, and $g_i=c_iu_k$.

\smallskip\noindent{\it Step 3 (the linear map).} Each class has at least two elements, so it contains an index $\leq n$ (only the index $n+1$ is excluded). Let $A:\C^r\to\C^{n+1}$ be the linear map whose $k$-th column has the entries $c_i$ for $i\in C_k$, $i\leq n$, and $0$ elsewhere. The columns have disjoint, non-empty supports, hence are linearly independent: $A$ is injective. Then $(g_0,\dots,g_n)=A(u_1,\dots,u_r)$, so $f=[g_0:\dots:g_n]=A\circ[u_1:\dots:u_r]$, where $A$ also denotes the induced projective embedding $\mathbb P^{r-1}\to\mathbb P^n$.

\smallskip\noindent{\it Step 4 (the rank).} The image of $f$ lies in the projectivisation of $A(\C^r)$, a linear subspace of dimension $r-1\leq\lfloor n/2\rfloor$. By (F2) of the proof of Theorem~\ref{thm:A}, $\rk df_x\leq r-1\leq\lfloor(n+2)/2\rfloor-1=\lfloor n/2\rfloor$ for all $x$.
\end{proof}

The partition in Theorem~\ref{thm:struct} is not unique, and it does not record the relation $\sum g_i=0$. Normalising it gives a complete description of the maps into $Y_{n+2}$.

\begin{Prop}[Classification of the maps into $Y_{n+2}$]\label{prop:classif}
Let $n\geq1$ and $m\geq1$.
\begin{enumerate}[label=(\alph*)]
\item In Theorem~\ref{thm:struct} the partition $C_1\sqcup\dots\sqcup C_r$, the constants $c_i$ and the functions $u_k$ can be chosen so that the $u_k$ are pairwise non-proportional (that is, $u_k/u_l$ is non-constant for $k\neq l$). Then $\sum_{i\in C_k}c_i=0$ for every $k$, the sum being taken over the whole class, including the index $n+1$ if it belongs to $C_k$.
\item Conversely, let $\{0,\dots,n+1\}=C_1\sqcup\dots\sqcup C_r$ be a partition into classes with at least two elements, let $c_i\neq0$ be constants with $\sum_{i\in C_k}c_i=0$ for every $k$, and let $u_1,\dots,u_r$ be nowhere vanishing holomorphic functions on $\C^m$. Then $f=[g_0:\dots:g_n]$ with $g_i=c_iu_k$ for $i\in C_k$ is a holomorphic map $\C^m\to Y_{n+2}$.
\item Every holomorphic map $\C^m\to Y_{n+2}$ takes values in a translate of a subtorus of $(\C^*)^n\simeq\mathbb P^n\setminus(H_0\cup\dots\cup H_n)$, of dimension $r-1\leq\lfloor n/2\rfloor$, which is contained in $Y_{n+2}$. The value $r=\lfloor(n+2)/2\rfloor$ is attained, by a partition into pairs (and one triple if $n$ is odd).
\end{enumerate}
\end{Prop}

\begin{proof}
\noindent{\it (a) Step 1 (merging).} Start from the partition of Theorem~\ref{thm:struct}, with $g_i=c_iu_k$ for $i\in C_k$. Put $k\sim l$ if $u_k/u_l$ is constant; this is an equivalence relation on $\{1,\dots,r\}$. For each equivalence class $E$ fix $k_0\in E$, replace the classes $C_k$, $k\in E$, by their union $C_E$, put $u_E=u_{k_0}$ and, for $i\in C_k$ with $k\in E$, replace $c_i$ by $c_iu_k/u_{k_0}$ (a non-zero constant). We still have $g_i=c_iu_E$ for $i\in C_E$, the classes have at least two elements, and the functions $u_E$ are pairwise non-proportional.

\smallskip\noindent{\it Step 2 (the sums vanish).} Put $s_E=\sum_{i\in C_E}c_i$. Since $\sum_{i=0}^{n+1}g_i=0$, we get $\sum_Es_Eu_E=0$. Let $J=\{E:s_E\neq0\}$ and suppose $J\neq\emptyset$. The functions $s_Eu_E$, $E\in J$, have no zero and sum to $0$. If $|J|=1$ this gives $s_Eu_E=0$, which is absurd. If $|J|\geq2$, Lemma~\ref{lem:borel} gives two distinct $E,E'\in J$ with $u_E/u_{E'}$ constant, which contradicts Step~1. Hence $J=\emptyset$.

\smallskip\noindent{\it (b)} Each $g_i$ has no zero. Since $\sum_{i=0}^{n+1}g_i=\sum_ku_k\sum_{i\in C_k}c_i=0$, we have $g_{n+1}=-\sum_{i\leq n}g_i$, which does not vanish. So $f$ takes values in $\{x_0\cdots x_n\neq0,\ x_{n+1}\neq0\}=Y_{n+2}$.

\smallskip\noindent{\it (c)} By Theorem~\ref{thm:struct} and (a), $f=[g_0:\dots:g_n]$ with $g_i=c_iu_{k(i)}$, where $k(i)$ is the class of $i$. Let $\varphi:(\C^*)^r\to(\C^*)^{n+1}$, $\varphi(w)=(w_{k(i)})_{i\leq n}$, a homomorphism, and let $\bar\varphi:(\C^*)^r/\C^*\to(\C^*)^{n+1}/\C^*=(\C^*)^n$ be the induced homomorphism. It is injective: if $w_{k(i)}=\lambda$ for all $i\leq n$, then, as each class contains an index $\leq n$, all $w_k$ equal $\lambda$. So its image $S$ is a subtorus of dimension $r-1$, and $f$ takes values in $a\cdot S$, where $a=[c_i]_{i\leq n}$. By (b) applied to the functions $w_k$, every point of $a\cdot S$ lies in $Y_{n+2}$, so $a\cdot S\subset Y_{n+2}$. Finally $r\leq\lfloor(n+2)/2\rfloor$ because each class has at least two elements, and the partition used in Theorem~\ref{thm:profile}(c) realises equality.
\end{proof}

\begin{Rem}\label{rem:arith}
(a) Part (c) shows directly that, for the arrangement of $n+2$ hyperplanes, the conclusion of Noguchi's Theorem~\ref{thm:Nog} holds with an explicit description of the translated subtori, and that the maximal dimension of a non-degenerate holomorphic image in $Y_{n+2}$ is $\lfloor n/2\rfloor$, as in Theorem~\ref{thm:profile}(c). For $n=2$ the three subtori of dimension $1$ are the three diagonals of Theorem~\ref{thm:C}(b); for $n=3$, the curve $f(z)=[e^z:-e^z:1:1]$ of the example in Theorem~\ref{thm:profile} takes values in the translate $\{x_0+x_1=0,\ x_2=x_3\}\cap Y_5$ (here $r=2$, $C_1=\{0,1\}$, $C_2=\{2,3,4\}$).

(b) \emph{Arithmetic analogue.} The degeneracy phenomenon in Theorem~\ref{thm:struct} has an exact arithmetic counterpart. Let $\Gamma\subset\C^*$ be a finitely generated multiplicative group and $a_1,\dots,a_m\in\C^*$. A solution $(x_1,\dots,x_m)\in\Gamma^m$ of $a_1x_1+\dots+a_mx_m=0$ is called {\it degenerate} if some proper non-empty subsum vanishes. By the theorem of Evertse, Schlickewei and Schmidt [ESS02], the equation has only finitely many non-degenerate solutions up to a common scalar. The $S$-integral points of $Y_{n+2}$ correspond, after clearing denominators, to the solutions of $x_0+\dots+x_{n+1}=0$ in $S$-units (that is, $m=n+2$ and all $a_i=1$), and a degenerate solution is one for which the index set splits into classes with vanishing partial sums, which is the arithmetic form of the partitions of Theorem~\ref{thm:struct} and of Proposition~\ref{prop:classif}(a). Thus, in both settings, the complement of $n+2$ hyperplanes in general position is degenerate: its entire curves lie in the linear subspaces given by such partitions, and its $S$-integral points lie in a finite union of proper linear subspaces (the latter is a consequence of Schmidt's subspace theorem; see [Voj87], [Lan86]). We do not use this analogy in the proofs.
\end{Rem}

\vspace{2ex}
\noindent{\bf Acknowledgments and use of AI.} An AI assistant (Claude, Anthropic) was used during the preparation of this text for computations, drafting and typesetting. The authors are responsible for all statements and proofs.

\vspace{4ex}

\noindent $^{1}$ Institut Sup\'erieur des \'Etudes Appliqu\'ees en Humanit\'es de Sbe\"\i tla, Universit\'e de Kairouan, Tunisie. Email: marouanisamir20@gmail.com

\vspace{1ex}

\noindent $^{2}$ IPEIM, Monastir, Tunisia. Email: fathi.haggui@gmail.com

\vspace{1ex}

\noindent $^{3}$ University of Monastir, Tunisia. Email: jalled.abdessami90@gmail.com

\vspace{1ex}

\noindent $^{4}$ ISET Kasserine, Tunisia. Email: mhamdimed7@gmail.com

\vspace{1ex}

\noindent $^{5}$ Laboratoire Analyse G\'eom\'etrie et Applications LR18ES16 (common affiliation of all authors).
\end{document}